\documentclass[11pt]{article}
\usepackage[T1]{fontenc}
\usepackage{lmodern,amsmath,amssymb,amsthm,mathtools,array,geometry}
\usepackage{booktabs,caption,dcolumn,graphicx,placeins}
\DeclareMathVersion{tablecm}
\SetSymbolFont{operators}{tablecm}{OT1}{cmr}{m}{n}
\SetSymbolFont{letters}{tablecm}{OML}{cmm}{m}{it}
\SetSymbolFont{symbols}{tablecm}{OMS}{cmsy}{m}{n}
\newlength{\papertablewidth}
\newcommand{\tablebodyfont}{\usefont{OT1}{cmr}{m}{n}\fontsize{10}{12}\selectfont}
\DeclareCaptionFont{siamtable}{\usefont{OT1}{cmr}{m}{n}\fontsize{10}{12}\selectfont}
\DeclareCaptionFormat{tableabove}{\makebox[\linewidth][c]{#1}\par\noindent#3}
\usepackage[colorlinks,allcolors=black,citecolor=blue]{hyperref}
\newtheorem{theorem}{Theorem}[section]
\newtheorem{proposition}[theorem]{Proposition}
\newtheorem{lemma}[theorem]{Lemma}
\newtheorem{corollary}[theorem]{Corollary}
\theoremstyle{definition}
\newtheorem{assumption}{Assumption}
\theoremstyle{remark}
\newtheorem{remark}[theorem]{Remark}
\numberwithin{equation}{section}
\newcommand{\W}{\mathcal W}
\newcommand{\OO}{\mathcal O}
\newcommand{\R}{\mathbb R}
\newcommand{\E}{\mathbb E}
\newcommand{\diag}{\operatorname{diag}}
\newcommand{\rms}[1]{\left\lVert #1\right\rVert_{L^2}}
\newcommand{\tr}{\operatorname{tr}}
\newcommand{\nblock}{N_{\mathrm{block}}}
\newcommand{\e}{\mathrm e}
\title{Quantitative Convergence and Uniform Error Bounds for Third-Order Langevin Samplers\thanks{The code for the numerical experiments is available under the MIT License at
\url{https://github.com/gagawjbytw/third-order-langevin-error-analysis}.}}
\author{
Yahui Wang\thanks{School of Mathematics, Shanghai University of Finance and Economics, Shanghai, People's Republic of China; \texttt{wyh09230923@163.com}}
\and
Yingli Wang\thanks{Corresponding Author. School of Mathematical Sciences, Fudan University, Shanghai, People's Republic of China; \texttt{yingliwang@fudan.edu.cn}.}%
\and
Yinhao Wu\thanks{School of Mathematics, Shanghai University of Finance and Economics, Shanghai, People's Republic of China; \texttt{yinhaowu@stu.sufe.edu.cn}.}
}
\date{\today}
\begin{document}
\maketitle
\begin{abstract}
Third-order Langevin samplers use an auxiliary variable to give the velocity a finite
memory. For smooth, strongly convex potentials, we quantify how quickly the samplers
forget their initial state and how accurately they sample the target distribution.
When the effective friction is fixed at a sufficiently large value, four symmetric
splitting methods can keep the same step size as the memory time shortens. Explicit
Euler--Maruyama requires progressively smaller steps even for Gaussian targets.
Under additional smoothness, all four splittings retain their accuracy for the joint
distribution of position and velocity at equilibrium. Their accuracy can differ when
the auxiliary variable is included. At a fixed admissible step size, the long-run
distribution of position and velocity approaches that of the corresponding underdamped
splitting as the memory time tends to zero. In a Bayesian logistic regression
benchmark, two of the splittings gave more accurate estimates of posterior predictive
probabilities than the tuned overdamped and underdamped baselines at the same small
gradient budget.
\end{abstract}

\section{Introduction}
We consider the problem of sampling a position $x\in\R^d$ from a density proportional to
$\exp(-U(x))$, a standard task in Bayesian inference~\cite{ADFJ}.
In physical time $t$, the overdamped Langevin diffusion~\cite[Section~2]{RobertsTweedie}
evolves the position directly,
\[
 \mathrm{d}X_t
 =-\nabla U(X_t)\,\mathrm{d}t+\sqrt{2}\,\mathrm{d}W_t .
\]
The underdamped Langevin diffusion~\cite[Eq.~(1)]{CCBJ} introduces a velocity
and applies friction and noise to that velocity,
\[
 \begin{aligned}
  \mathrm{d}X_t &= V_t\,\mathrm{d}t,\\
  \mathrm{d}V_t &=
   \left(-\nabla U(X_t)-\gamma V_t\right)
   \,\mathrm{d}t+\sqrt{2\gamma}\,\mathrm{d}W_t .
 \end{aligned}
\]
Here $W$ denotes a standard $d$-dimensional Brownian motion in each model and
$\gamma>0$ is the friction of the underdamped diffusion. The overdamped diffusion preserves
the target density. The underdamped diffusion preserves the joint density
proportional to $\exp(-U(x)-|v|^2/2)$, with the same position marginal.

The third-order Langevin diffusion of Mou et al.~\cite[Section~2.4]{Mou} couples
the velocity $V$ to an auxiliary variable $Z$ and drives $Z$ with Brownian noise.
Let $0<m\le L$ be the Hessian bounds $mI_d\preceq\nabla^2 U(x)\preceq LI_d$ of
Assumption~\ref{ass:potential}, and let $\kappa=L/m$ and $g=L^{-1}\nabla U$.
The third-order dynamics in normalized time $t$ are
\begin{equation}\label{eq:sde}
 \begin{aligned}
  \mathrm{d}X_t &= V_t\,\mathrm{d}t,\\
  \mathrm{d}V_t &= (-g(X_t)+\gamma Z_t)\,\mathrm{d}t,\\
  \mathrm{d}Z_t &= (-\gamma V_t-\xi Z_t)\,\mathrm{d}t+\sigma\,\mathrm{d}B_t,
 \end{aligned}
 \qquad \sigma=\sqrt{\frac{2\xi}{L}}.
\end{equation}
Here $(B_t)_{t\ge0}$ is a standard $d$-dimensional Brownian motion,
$\gamma>0$ is the coupling and $\xi>0$ is the memory decay rate.
Eliminating $Z$ gives an equation for $V$ with memory kernel $\gamma^2\exp(-\xi t)$.
Thus $1/\xi$ is the memory time, and $a=\gamma^2/\xi$ is the total mass of the kernel,
which we call the effective friction.
Its invariant Gibbs law \eqref{eq:gibbs}, proportional to
$\exp(-U(x)-\frac L2(|v|^2+|z|^2))$, has the target position marginal.

A numerical method must approximate this marginal over many steps. Two errors then matter.
The chain takes time to forget its initial state, and its own invariant law generally differs
from that of \eqref{eq:sde}. We study both errors in the Wasserstein distance $\W_2$.
The first determines how many steps to take at a given step size $h$. The second determines
how large $h$ may be for a prescribed accuracy. We use $h$ for the step in the normalized
time $t$ of \eqref{eq:sde}. An interval of length $t$ in these units has physical
duration $t/\sqrt L$. The corresponding velocities and step are
\[
 (V_{\rm phys},Z_{\rm phys})=\sqrt L\,(V,Z),
 \qquad \Delta=\frac{h}{\sqrt L}.
\]
In physical units the force is $-\nabla U$, the coupling is $\sqrt L\,\gamma$ and
the memory decays at rate $\sqrt L\,\xi$. The effective friction is the integral of the
physical memory kernel,
\begin{equation}\label{eq:physicalrates}
 \int_0^\infty L\gamma^2\e^{-\sqrt L\,\xi u}\,\mathrm{d}u
 =\sqrt L\,\frac{\gamma^2}{\xi}.
\end{equation}
Equation \eqref{eq:physicalrates} gives the friction in physical time of the
limiting underdamped diffusion in Section~\ref{sec:limit}.

Leimkuhler and Sachs~\cite[Section~2 and Algorithm~1]{LS} split the generalized
Langevin equation into exact substeps for position drift ($\mathsf A$), the
force kick ($\mathsf B$) and a linear thermostat ($\mathsf O$). We study the
BAOAB and OBABO orderings for \eqref{eq:sde}, along with BUB and UBU, which
alternate the kick with the exact joint drift and thermostat flow
($\mathsf U$). The corresponding underdamped BUB and UBU splittings are
described by Sanz-Serna and Zygalakis~\cite[Section~7.3]{SZ}.

\paragraph{Main contributions.}
We quantify how the contraction and stationary bias of these splittings depend on
the memory time $1/\xi$. The contraction and bias bounds for strongly convex
potentials use $4\le a\le\xi$.
\begin{enumerate}
\item \emph{Contraction.} At fixed $a$, the four splittings admit a step size
independent of $\xi$, with a one-period squared-distance gap of order
$(m/L)h/a$ throughout the step range of Theorem~\ref{th:param}. Lemma~\ref{th:end}
obtains contraction for nonlinear potentials by interpolating between two
curvature tests. For explicit Euler the sufficient step scale is $\xi^{-1}$,
and stability on quadratic targets requires $h<6/\xi$.
\item \emph{Sampling error.} Theorem~\ref{th:bias} separates the transient error from
the stationary bias. With a Lipschitz Hessian, all four splittings have a
second-order bias bound on $(X,V)$, uniformly in $\xi$ at fixed $a$. On the full
state $(X,V,Z)$, the uniform order is two for BAOAB and OBABO and $3/2$ for BUB
and UBU. For a chain started at $(x_*,0,0)$, where $x_*$ minimizes $U$,
Corollary~\ref{th:cost} gives a second-order gradient cost with dimension
factor $d^{1/2}$ in general and $d^{1/4}$ under separability
or the third-derivative Hilbert--Schmidt condition \eqref{eq:refined}.
\item \emph{White-noise limit.} At a fixed admissible step, Theorem~\ref{th:limit}
gives the rate of convergence of the invariant $(X,V)$ law to that of the
corresponding underdamped splitting as $\xi\to\infty$.
\item \emph{Gaussian targets.} Proposition~\ref{th:gaussian} gives an exact stability
test through a cubic polynomial, and Theorem~\ref{th:verlet} gives the stability
interval and invariant covariances for BAOAB and OBABO. Theorem~\ref{th:obstruction}
proves sharpness of the full-state order $3/2$ for BUB and UBU.
Propositions~\ref{th:rate} and~\ref{th:acc} give spectral rates for fixed and
condition-number-dependent thermostat parameters, respectively.
\end{enumerate}

\paragraph{Step size and memory time.}
With a Lipschitz Hessian, letting $h\downarrow0$ at fixed admissible $(\gamma,\xi)$
gives a second-order full-state bias bound for all four splittings.
With $a$ and an admissible $h$ held fixed, letting $\xi\to\infty$ gives the
invariant $(X,V)$ law of the corresponding underdamped splitting.
The joint limit $h\downarrow0$ with $h\xi\to b\in(0,\infty)$ at fixed $a\ge4$
gives matching $h^{3/2}$ bounds for the full-state bias of BUB and UBU on
positive definite quadratic targets.

\paragraph{Related work.}
\emph{Generalized and third-order Langevin discretizations.}
Mou et al.~\cite[Algorithm~1 and Section~3.4]{Mou} discretize \eqref{eq:sde} by
first freezing the velocity at its initial value $v$ to predict the position
$x+sv$ and the auxiliary path over $0\le s\le h$. The velocity update adds
the contribution from this auxiliary path to the force increment
$h\bar f_h(x,v)$, where
\[
 \bar f_h(x,v)=-\frac1h\int_0^h g(x+sv)\,\mathrm{d}s .
\]
The final position and auxiliary updates use a velocity predictor that
treats $\bar f_h(x,v)$ as a constant force throughout the step. Both auxiliary
evolutions use the same Brownian path. The integral defining $\bar f_h(x,v)$
can be computed in closed form for ridge-separable potentials or approximated
by Lagrange interpolation of point gradients~\cite[Sections~3.2--3.3]{Mou}.

Leimkuhler and Sachs gave sufficient conditions for geometric ergodicity and a central
limit theorem for generalized Langevin splittings. For BAOAB they computed the harmonic
invariant law and identified the underdamped limit of the update
\cite[Proposition 2.1, Corollary 3.2 and Theorems 3.1, 3.4 and 4.1]{LS}.
The relation between fixed-step limits and uniform error estimates also arises
in asymptotic-preserving discretization~\cite{AP}.
Duong and Shang computed harmonic averages for related methods with positive Prony kernels
\cite{DS}. For underdamped Langevin dynamics, Leimkuhler and Matthews studied the
configurational accuracy of BAOAB \cite{LMRational,LMRobust}, and Leimkuhler, Matthews
and Stoltz derived expansions for invariant averages of smooth observables \cite{LMS}.

\emph{Convergence rates for overdamped and underdamped Langevin dynamics.}
For strongly convex potentials, the curvature criterion of Bakry and
\'Emery gives exponential decay of relative entropy along the overdamped
diffusion~\cite[Proposition~5 and Corollary~2]{BakryEmery}.
Roberts and Tweedie studied exponential convergence of the overdamped diffusion
and geometric ergodicity of the unadjusted and Metropolis-adjusted Langevin
algorithms~\cite[Sections~2--4]{RobertsTweedie}. For smooth strongly log-concave
targets, Dalalyan gave nonasymptotic total variation bounds for the unadjusted
algorithm~\cite[Theorem~2]{Dalalyan17}. Durmus and Moulines gave nonasymptotic
$\W_2$ bounds and showed that, at fixed dimension, the stationary bias at a
sufficiently small constant step $\eta$ is $\OO(\eta^{1/2})$. Their bound
improves to $\OO(\eta)$ when $U\in C^3$ has a Lipschitz
Hessian~\cite[Theorems~5 and~8 and Corollaries~7 and~9]{DurmusMoulines19}.

Horowitz linked guided Monte Carlo to second-order Langevin dynamics~\cite{Horowitz}.
For a class of dissipative stochastic Hamiltonian
systems, Talay proved that expectations of smooth observables approach their
equilibrium averages exponentially and derived a step-size expansion for
the bias in invariant averages of an implicit Euler
scheme~\cite[Theorems~3.1 and~5.1]{Talay02}.
For smooth strongly log-concave targets, Cheng et al.\ obtained a nonasymptotic
$\W_2$ sampling bound for an underdamped scheme that freezes the force at the
start of each step~\cite[Section~2.1 and Theorem~1]{CCBJ}. Dalalyan and Riou-Durand
obtained Wasserstein convergence bounds for kinetic Langevin diffusions
and their discretizations on strongly log-concave targets~\cite{DRD}.
Eberle, Guillin and Zimmer combined reflection and synchronous coupling for the
diffusion~\cite{EGZ}. Durmus et al.\ established bounds in total variation and weighted
norms for numerical schemes using drift and minorization~\cite{DEMS}.

For the kinetic Fokker--Planck equation, Villani obtained exponential relaxation
in a weighted $H^1$ norm~\cite[Theorem~35]{VillaniHypocoercivity}. Dolbeault, Mouhot
and Schmeiser proved exponential relaxation in a weighted $L^2$ norm~\cite[Theorem~10]{DMS}.
Albritton et al.~\cite{AAMN} developed a variational framework for kinetic
Fokker--Planck equations. For continuous-time underdamped Langevin dynamics, Cao, Lu and
Wang obtained explicit $L^2$ convergence rates using a space--time Poincar\'e
inequality~\cite{CLW}. Fan, Li and Lu derived explicit rates using a modified $L^2$
functional~\cite{FLL}.

\emph{Synchronous coupling, splitting bounds, and higher-order integrators.}
We follow the synchronous coupling argument of Leimkuhler, Paulin and Whalley
for kinetic Langevin splittings \cite[Sections~4--6]{LPW}.
In the third-order difference equation the common noise cancels in $Z$, whereas
the force is evaluated at $X$. Monmarch\'e obtained contraction criteria for generalized
Langevin diffusions \cite{Mon} and discrete contraction and bias bounds for underdamped
OBABO \cite[Theorem 1 and Proposition 12]{OB}. In the latter setting a Lipschitz Hessian
gives a gradient cost of order $d^{1/2}\varepsilon^{-1/2}$ up to logarithms and fixed scales,
improving to $d^{1/4}\varepsilon^{-1/2}$ for separable targets. For underdamped UBU,
Sanz-Serna and Zygalakis related local errors to Wasserstein bias via contractivity \cite{SZ}.
Paulin and Whalley identified the Hessian regularity required for the improved dimension
dependence \cite{PW}. In our bounds, the corresponding dependence comes from a Gaussian
velocity moment contracted with the third derivative of $U$.

A finer approximation of the force integral is also used in underdamped sampling.
Shen and Lee introduced a randomized midpoint method, and Foster, Lyons and Oberhauser
used a shifted ordinary differential equation \cite{ShenLee,FLO}.
Zhang et al.\ gave Kullback--Leibler and R\'enyi divergence bounds for underdamped
discretizations \cite{ZCLBE}.

For the third-order diffusion with $(\gamma,\xi)=(\kappa,2\kappa)$, Mou et al.\
obtain squared-distance decay $\exp[-t/(5\kappa^2+50)]$
\cite[Proposition 3]{Mou}. For ridge-separable potentials, exact line integration gives
dimension and accuracy factors $d^{1/4}\varepsilon^{-1/2}$ up to logarithms. With a
point-gradient oracle, their interpolation procedure introduces a further
$d^{1/2}\varepsilon^{-1/(p-1)}$ term for smoothness of order $p$
\cite[Theorems 1--2]{Mou}. Mahajan et al.~\cite[Theorem~1]{Mah2} combine parallel
Picard iteration with blockwise Lagrange interpolation. For fixed $K\ge3$ and uniform
tensor spectral norm bounds on derivatives of $U$ of orders $2$ through $K$, their
method achieves $\W_2$ error $\varepsilon$ in the position marginal with
\[
 \widetilde{\mathcal O}\!\left(d^{1/2}\varepsilon^{-1/(K-1)}\right)
\]
gradient evaluations and polylogarithmic sequential depth. Dang et al.\ combine
splitting and multistage force integration to obtain Wasserstein guarantees for Langevin
samplers of order three and higher \cite{Dang}. The splittings studied here require one
new point gradient per step after initialization.

\emph{Lifting, metastability, and related Langevin settings.}
Yao et al.\ established a large deviation principle for the empirical measure of the
continuous third-order diffusion and compared its rate function with that of a lifted
overdamped process on a class of measures \cite[Theorem~2.7 and Proposition~3.3]{YaoLDP}.
Eberle and L\"orler introduced nonreversible lifts of reversible diffusions and bounded
the improvement in relaxation time achievable by lifting~\cite{EL}.
Eberle et al.\ used a flow Poincar\'e inequality to quantify convergence of nonreversible
Markov processes~\cite{EGHLM}. Li and Lu extended the lifting framework to quantum
Markov semigroups~\cite{LL}.
He et al.\ constructed weak equilibrium measures and related capacities to hitting
distributions for the third-order diffusion \cite{HLWZ}, and
Wang and Zhu studied low-temperature metastable transitions through an
Eyring--Kramers law \cite{WZEK} and analyzed logarithmic cooling and decreasing-step
discretizations for nonconvex optimization by simulated annealing \cite{WZannealing}.
For nonconvex optimization, Gao et al.\ analyzed the behavior of underdamped and
nonreversible overdamped Langevin dynamics near local minima~\cite{GGZ20} and
established finite-time optimization guarantees for stochastic-gradient Hamiltonian
Monte Carlo~\cite{GGZ22}. Hu et al.\ studied nonreversible stochastic-gradient
Langevin dynamics with an antisymmetric perturbation of the overdamped drift~\cite{HWGGZ}.
For constrained sampling, G\"urb\"uzbalaban, Hu and Zhu analyzed penalized overdamped
and underdamped Langevin Monte Carlo~\cite{GHZ}.
We study fixed-step sampling at a fixed temperature and quantify how the discretization
error changes as the memory time decreases.

\paragraph{Organization of the paper.}
Section~\ref{sec:setup} introduces the third-order dynamics, splitting schemes,
and curvature-interpolation framework (Sections~\ref{sec:schemes}--\ref{sec:coupling}).
Section~\ref{sec:main} establishes quantitative contraction rates (Section~\ref{sec:contract})
and nonasymptotic Wasserstein error bounds (Section~\ref{sec:bias}).
Section~\ref{sec:limit} analyzes the fixed-step white-noise limit, and
Section~\ref{sec:gaussian} provides sharp stability and bias results on Gaussian targets.
Section~\ref{sec:numerical} examines short-memory stationary bias on
a Gaussian target, then compares predictive probabilities and classification accuracy in
logistic regression. Section~\ref{sec:conclusion} summarizes the main conclusions.
Appendix~\ref{app:metrics} verifies the curvature inequalities used in the contraction
proof. Appendices~\ref{app:local} and~\ref{app:quad} estimate the errors of the Hamiltonian
and force-free splittings. Appendix~\ref{app:sharp} computes the covariance term responsible
for the $h^{3/2}$ lower bound.

\paragraph{Notation.}
We write $|\cdot|$ for the Euclidean norm, $\|\cdot\|$ for its induced matrix norm,
$\rms X=(\E|X|^2)^{1/2}$, and $\Theta(\cdot)$ for quantities bounded above and below by universal
positive multiples of their argument. For a positive definite $3\times3$ matrix $S$, let
\[
 |y|_S^2=y^\top(S\otimes I_d)y,\qquad
 \W_{2,S}^2(\mu,\nu)=\inf_{(Y,\widetilde Y)}\E|Y-\widetilde Y|_S^2,
\]
where the infimum is over couplings of $\mu$ and $\nu$. We use $\W_2$ for ordinary
quadratic Wasserstein distance, $p_\#\mu$ for the law of $p(Y)$ when $Y\sim\mu$, and
$\mathcal P_2$ for the probability measures with finite second moment.
\section{Third-Order Langevin Dynamics and Contraction Framework}\label{sec:setup}
\subsection{Dynamics and discretization schemes}\label{sec:schemes}
The analysis uses the following regularity and curvature bounds on $U$.
\begin{assumption}[Potential]\label{ass:potential}
The potential $U$ belongs to $C^2(\R^d)$, and there are constants $0<m\le L$
such that
\[
 mI_d\preceq\nabla^2U(x)\preceq LI_d,\qquad x\in\R^d .
\]
\end{assumption}

Write $w=(v,z)$, $y=(x,w)$, $H=Dg$, and $e_1=(1,0)^\top\in\R^2$. Let $e_x,e_v,e_z\in\R^3$ be the three
coordinate vectors. Each scalar matrix acting on $(x,v,z)$ is tensored with $I_d$.
The full invariant law of \eqref{eq:sde} is
\begin{equation}\label{eq:gibbs}
 \begin{aligned}
 \pi(\mathrm{d}y)&=\mathcal Z^{-1}\exp\!\left(-U(x)-\frac L2|w|^2\right)\,\mathrm{d}y,\\
 \mathcal Z&=\int_{\R^{3d}}
 \exp\!\left(-U(x)-\frac L2(|v|^2+|z|^2)\right)
 \,\mathrm{d}x\,\mathrm{d}v\,\mathrm{d}z .
 \end{aligned}
\end{equation}

Solving the last equation in \eqref{eq:sde} gives the memory force and its random component,
\begin{align*}
 \gamma Z_t &= -\int_0^t\gamma^2\e^{-\xi(t-s)}V_s\,\mathrm{d}s+\eta_t,\\
 \eta_t &= \gamma\e^{-\xi t}Z_0+\gamma\sigma\int_0^t\e^{-\xi(t-s)}\,\mathrm{d}B_s .
\end{align*}
If $Z_0\sim \mathcal N(0,I_d/L)$ is independent of $(X_0,V_0)$ and future Brownian increments,
the force noise is stationary with covariance
\[
 \E[\eta_t\eta_s^\top]=L^{-1}\gamma^2\e^{-\xi|t-s|}I_d .
\] This specifies both the memory initialization and the
fluctuation--dissipation relation.

The schemes are compositions of elementary updates: the position drift $\mathsf A_t$,
the force kick $\mathsf B_t$, the thermostat $\mathsf O_t$ (which evolves $w=(v,z)$ with $x$ held fixed),
and the joint force-free flow $\mathsf U_t$ combining drift and thermostat. Specifically,
\[
 \mathsf A_t(x,v,z)=(x+tv,v,z),\qquad
 \mathsf B_t(x,v,z)=(x,v-tg(x),z).
\]
We read each scheme from left to right in chronological order, so that a repeated letter in
a symmetric word denotes a half-step:
\begin{align*}
 \text{BAOAB}&:\ \mathsf B_{h/2}\,\mathsf A_{h/2}\,\mathsf O_h\,\mathsf A_{h/2}\,\mathsf B_{h/2}, &
 \text{OBABO}&:\ \mathsf O_{h/2}\,\mathsf B_{h/2}\,\mathsf A_h\,\mathsf B_{h/2}\,\mathsf O_{h/2},\\
 \text{BUB}&:\ \mathsf B_{h/2}\,\mathsf U_h\,\mathsf B_{h/2}, &
 \text{UBU}&:\ \mathsf U_{h/2}\,\mathsf B_h\,\mathsf U_{h/2}.
\end{align*}
The drift, kick and thermostat have generators
\begin{align*}
 \mathcal A &= v\cdot\nabla_x, \qquad \mathcal B=-g(x)\cdot\nabla_v,\\
 \mathcal O &= \gamma z\cdot\nabla_v-(\gamma v+\xi z)\cdot\nabla_z
               +(\xi/L)\Delta_z .
\end{align*}
The full generator is $\mathcal L=\mathcal A+\mathcal B+\mathcal O$ and the
force-free generator is $\mathcal U=\mathcal A+\mathcal O$.
BUB and UBU integrate drift and thermostat together. To describe both the thermostat
and this joint force-free flow $\mathsf U_t$, let
\begin{equation}
 \begin{aligned}
 K&=\begin{pmatrix}0&\gamma\\-\gamma&-\xi\end{pmatrix},
 & R_t&=\e^{tK},\\
 M&=\begin{pmatrix}0&e_1^\top\\0&K\end{pmatrix},
 & E_t&=\e^{tM}=\begin{pmatrix}1&d_t^\top\\0&R_t\end{pmatrix},
 \end{aligned}
 \qquad d_t^\top=\int_0^t e_1^\top R_s\,\mathrm{d}s .
 \label{eq:free}
\end{equation}
In $\mathsf O_t$ only $w$ changes. Its transition and the transition of $\mathsf U_t$ are
\begin{alignat}{2}
 w' &= R_t w+\zeta, \qquad & \operatorname{Cov}(\zeta)
    &= L^{-1}(I_2-R_tR_t^\top),\label{eq:ou}\\
 y' &= E_t y+\eta, & \eta
    &= \sigma\int_0^t E_{t-s}e_z\,\mathrm{d}B_s,\notag\\
    &               & C_t
    &= \sigma^2\int_0^t E_s e_z e_z^\top E_s^\top\,\mathrm{d}s .\label{eq:covU}
\end{alignat}
These follow by variation of constants and It\^o's isometry. Differentiating $R_sR_s^\top$ gives the OU
covariance integral. For every $u\in\R^2$,
\[
 \frac{\mathrm{d}}{\mathrm{d}s}|R_s u|^2=-2\xi|(R_su)_2|^2 .
\]
Hence $\|R_t\|<1$ for $t>0$, since equality requires $u_2=0$ and then $\gamma u_1=0$.
Both innovation Gramians on their evolving variables are
positive definite. A null vector must be orthogonal to the noise direction and its successive images under the
drift. The columns $e_z,Me_z,M^2e_z$ span $\R^3$ and the analogous two columns span $\R^2$. Distinct stochastic
substeps use independent increments.

Write $P_h$ for any numerical kernel under discussion and $P_t^{\rm ex}$ for the diffusion.
The EM update is
\[
 y'=y+h\left(My-e_vg(x)\right)+\sigma e_z\Delta B .
\]
Table~\ref{tab:contraction} compares EM with the four symmetric splittings BAOAB, OBABO, BUB and UBU.
Two opening or closing half-kicks at the same grid position may share a force evaluation, including when an OU
refresh lies between them.

We verify next that the Gibbs measure \eqref{eq:gibbs} is invariant for the continuous-time
diffusion $P_t^{\rm ex}$; this invariance is used in Section~\ref{sec:bias} to compare one
numerical step started at equilibrium with the exact flow.
\begin{proposition}[Invariance of the Gibbs law]\label{prop:gibbs-inv}
Under Assumption~\ref{ass:potential}, the measure $\pi$ in \eqref{eq:gibbs} satisfies
$\pi P_T^{\rm ex}=\pi$ for every $T\ge0$.
\end{proposition}
\begin{proof}
The $C^1$ Hamiltonian flow $\mathsf H_t$ of $(v,-g(x),0)$ preserves Lebesgue volume and
$U(x)+L|w|^2/2$, while $\mathsf O_t$ preserves $\mathcal N(0,L^{-1}I_{2d})$ on $w$ by
\eqref{eq:ou}. Hence the composition $\widetilde P_t$ applying $\mathsf H_t$ followed by
$\mathsf O_t$ preserves $\pi$, which has finite moments of every order by strong convexity.
Couple the one-step composition $\widetilde Y_t$ and the diffusion $Y_t$ of \eqref{eq:sde}
from the same initial state $Y_0\sim\pi$ using the same Brownian motion $(B_s)_{0\le s\le t}$.
With the drift $b(x,v,z)=(v,-g(x)+\gamma z,-\gamma v-\xi z)$, the $\mathsf O_t$ noise in
\eqref{eq:ou} and the comparison EM step are
\[
 \zeta_t=\sigma\int_0^t R_{t-s}(0,1)^\top\,\mathrm{d}B_s,\qquad
 Y_t^{\rm EM}=Y_0+tb(Y_0)+\sigma e_z B_t .
\]
At fixed parameters and $0<t\le1$, the Lipschitz continuity of $(v,-g(x),0)$ and
$R_t=I+tK+\OO(t^2)$ bound the deterministic part of $\widetilde Y_t-Y_t^{\rm EM}$ by
$\OO(t^2)$ in $L^2$, while It\^o's isometry gives
\[
 \E\left|\sigma\int_0^t(R_{t-s}-I)(0,1)^\top\,\mathrm{d}B_s\right|^2
 =\sigma^2 d\int_0^t|(R_u-I)(0,1)^\top|^2\,\mathrm{d}u=\OO(t^3),
\]
and hence $\rms{\widetilde Y_t-Y_t^{\rm EM}}=\OO(t^{3/2})$. For the diffusion, linear growth
of $b$ and the finite second moment of $\pi$ yield $\rms{Y_u-Y_0}=\OO(\sqrt u)$ for
$0\le u\le t$, so
\[
 \rms{Y_t-Y_t^{\rm EM}}
 =\rms{\int_0^t\left(b(Y_u)-b(Y_0)\right)\,\mathrm{d}u}
 \le\operatorname{Lip}(b)\int_0^t\rms{Y_u-Y_0}\,\mathrm{d}u=\OO(t^{3/2}).
\]
Combining the two bounds gives
\[
 \W_2(\pi\widetilde P_t,\pi P_t^{\rm ex})
 \le \rms{\widetilde Y_t-Y_t^{\rm EM}}+\rms{Y_t-Y_t^{\rm EM}}
 =\OO(t^{3/2}).
\]
Synchronous coupling of \eqref{eq:sde} gives
\[
 \W_2(\mu P_s^{\rm ex},\nu P_s^{\rm ex})
 \le\exp(s\operatorname{Lip}(b))\W_2(\mu,\nu),\qquad 0\le s\le T .
\]
Since $\pi\widetilde P_{T/n}=\pi$, telescoping $n$ steps of length $T/n$ yields
\[
 \W_2(\pi,\pi P_T^{\rm ex})
 \le\sum_{j=0}^{n-1}\W_2\left(\pi\widetilde P_{T/n}P_{jT/n}^{\rm ex},
   \pi P_{(j+1)T/n}^{\rm ex}\right)=\OO_T(n^{-1/2}).
\]
Letting $n\to\infty$ proves $\pi P_T^{\rm ex}=\pi$.
\end{proof}

\subsection{A unified contraction framework}\label{sec:coupling}
Consider two copies of a scheme with different initial states and identical Brownian increments
in each stochastic stage. Additive noise cancels in the difference. The only stage that
depends nonlinearly on the two states is the kick, for which
\begin{equation}
 Q(x,\tilde x)=\int_0^1 H(\tilde x+s(x-\tilde x))\,\mathrm{d}s,\qquad
 g(x)-g(\tilde x)=Q(x,\tilde x)(x-\tilde x).\label{eq:Q}
\end{equation}
By Assumption~\ref{ass:potential}, $\kappa^{-1}I_d\preceq H(x)\preceq I_d$ for every
$x\in\R^d$, so the eigenvalues of $Q(x,\tilde x)$ in \eqref{eq:Q} lie in
$[1/\kappa,1]$. If two solutions of
\eqref{eq:sde} start at different positions with the same $v$ and $z$, their squared
Euclidean separation has derivative zero at time zero. We use a quadratic distance
with cross terms between position, velocity and the auxiliary variable. Write
$F_\lambda=M-\lambda e_v e_x^\top$ for the continuous drift matrix at curvature $\lambda$.

At zero curvature the discrete step preserves a displacement in position alone.
We choose a metric depending on $h$ in which the zero-curvature map is nonexpansive
and the unit-curvature map is contractive. The affine dependence on curvature then gives a rate
on the whole interval $[1/\kappa,1]$.
\begin{lemma}[Contraction by curvature interpolation]\label{th:end}
Suppose a synchronous update uses one matrix $Q$ as in \eqref{eq:Q}, with scalar blocks obtained by substituting
$Q$ for $\lambda$ in $J(\lambda)=J_0+\lambda(J_1-J_0)$. Let $S_h\succ0$ and $0<\delta\le1$. If
\[
 J_0^\top S_h J_0\preceq S_h,\qquad
 J_1^\top S_h J_1\preceq(1-\delta)S_h,
\]
the squared distance contracts by $1-\delta/\kappa$. For a zero-curvature map of the form
\[
 J_0=\begin{pmatrix}1&d^\top\\0&R\end{pmatrix},\qquad
 1\notin\operatorname{spec}(R),
\]
a quadratic metric in which $J_0$ is nonexpansive is
\begin{equation}
 |x+b^\top w|^2+w^\top T w,\qquad b^\top=d^\top(I-R)^{-1},\qquad R^\top T R\preceq T,\quad T\succ0.\label{eq:shear}
\end{equation}
\end{lemma}
\begin{proof}
Let $D=J_1-J_0$. Expanding the square of $J(\lambda)=J_0+\lambda D$ gives
\[
 (1-\lambda)J_0^\top S_hJ_0+\lambda J_1^\top S_hJ_1
       -J(\lambda)^\top S_hJ(\lambda)
 =\lambda(1-\lambda)D^\top S_hD\succeq0 .
\]
The assumed inequalities for $J_0$ and $J_1$ therefore give
\[
 J(\lambda)^\top S_hJ(\lambda)
 \preceq(1-\lambda\delta)S_h
 \preceq(1-\delta/\kappa)S_h,\qquad 1/\kappa\le\lambda\le1.
\]
Diagonalizing $Q$ gives this inequality on each eigenspace. Finally, the relation
$b^\top=d^\top+b^\top R$ means that $J_0$ leaves $x+b^\top w$ fixed.
Its action on the remaining term in \eqref{eq:shear} is nonexpansive because
$R^\top T R\preceq T$.
\end{proof}

Lemma~\ref{th:end} uses one averaged Hessian per period. For EM the matrix on
a curvature eigenspace is $I+hF_\lambda$. In a symmetric scheme with two
distinct force positions, the two averaged Hessians can have different eigenvectors.
We therefore follow the chain from an intermediate stage until it returns to that
stage one step later. For BAOAB, start just after a thermostat step and follow the
updates to the end of the next thermostat step:
\[
 \mathsf A_{h/2}\,
 \underbrace{\mathsf B_{h/2}\ \big|_{\text{grid}}\ \mathsf B_{h/2}}_{\mathsf B_h}\,
 \mathsf A_{h/2}\,\mathsf O_h .
\]
The bar marks the original grid boundary. Both half-kicks act at the same position
because each kick preserves $x$. They merge into a single kick and use one averaged
Hessian in \eqref{eq:Q}. For BAOAB, OBABO, BUB and UBU the resulting periods are,
respectively,
\begin{equation}
 (A_{1/2},B,A_{1/2},O),\qquad (A,B_{1/2},O,B_{1/2}),\qquad
 (B,U),\qquad (U,B),\label{eq:cuts}
\end{equation}
where each tuple lists successive stages and subscripts are fractions of $h$. In the
OBABO period the thermostat preserves the position between the two half-kicks, so
they also use the same averaged Hessian.
For example, in the UBU period the free stage acts first and the kick second,
giving $J(\lambda)=(I-h\lambda e_ve_x^\top)E_h$.
Splitting an OU or free step at the cut is exact in law and under a common Brownian path.
For chronological pieces $L,R$ of a step, the identity
\[
 (LR)^n=L(RL)^{n-1}R
\]
permits the cut and the subsequent merging of consecutive identical letters.
The two exterior pieces have total duration at most one period for each letter.
The one-step estimate applies to the cut period. Composing the complete cut periods
with the two exterior pieces gives the coupling bound at the original grid times.

There is also an exact test within this class of quadratic metrics for any prescribed
$\gamma,\xi>0$ and $h>0$. In the normalized coordinates of \eqref{eq:sde}, set
$\lambda_-=m/L$ and $\lambda_+=1$. A factor $\eta<1$ holds for all admissible potentials
if and only if there exists a positive definite $3\times3$ matrix $S$ satisfying
\begin{equation}\label{eq:actualends}
 J(\lambda_j)^\top S J(\lambda_j)\preceq\eta S,\qquad j\in\{-,+\}.
\end{equation}
For $m<L$, interpolating between $\lambda_-$ and $\lambda_+$ as in
Lemma~\ref{th:end} gives sufficiency. When $m=L$, both bounds equal $1$
and the single inequality at $\lambda=1$ suffices. The quadratic potentials
$U(x)=L\lambda_j|x|^2/2$ give necessity.

\section{Quantitative Contraction and Nonasymptotic Error Bounds}\label{sec:main}
\subsection{Quantitative contraction rates for numerical schemes}\label{sec:contract}
We state the contraction estimate in the normalized time units of \eqref{eq:sde} and list the
corresponding physical steps in Table~\ref{tab:contraction}. Write $1-q$ for the infimum over quadratic metrics $S\otimes I_d$
of the worst-case squared-distance factor of a synchronous period at the given step. The supremum in each
metric runs over admissible potentials and distinct initial states.
The periods for the four symmetric schemes are given in \eqref{eq:cuts}.
The next theorem establishes sharp one-step contraction rates throughout the parameter region $4\le\gamma^2/\xi\le\xi$.
\begin{theorem}\label{th:param}
Suppose $\gamma,\xi>0$ satisfy
\begin{equation}\label{eq:paramregion}
  4\le\frac{\gamma^2}{\xi}\le\xi .
\end{equation}
With universal comparison constants, each scheme in the upper block of Table~\ref{tab:contraction} satisfies
\begin{equation}\label{eq:paramrate}
 q\asymp\frac{m}{L}\frac{\xi}{\gamma^2}\,h,\qquad
 0<h\le
 \begin{cases}
 c/\xi,&\text{EM},\\
 c\,\xi/\gamma^2,&\text{splittings}.
 \end{cases}
\end{equation}
One may take $c=4\cdot10^{-3}$. For EM, the gap estimate in \eqref{eq:paramrate} also holds for
$0<h\le4\cdot10^{-3}\xi/\gamma^2$ if $\xi^2<105\gamma^2$, and for $0<h\le1/(4\xi)$ if
$\xi^2\ge105\gamma^2$. A one-dimensional quadratic of curvature $m$ gives the upper bound on $q$.
\end{theorem}

Table~\ref{tab:contraction} converts \eqref{eq:paramrate} to physical time using
$\Delta=h/\sqrt L$. On a quadratic target, Proposition~\ref{th:rate} gives the
necessary EM stability condition $h<6/\xi$.

\begin{table}[!htb]
\centering\mathversion{tablecm}
\caption{Sufficient physical steps $\Delta=h/\sqrt L$ and one-step gaps for $4\le\gamma^2/\xi\le\xi$.
The upper-block gaps are for squared distances at a fixed small fraction of the indicated
step scale, optimized over the quadratic metrics in Theorem~\ref{th:param} at that step.
For the symmetric schemes the observation periods are given in \eqref{eq:cuts}.
The lower block gives previous results for finite memory (GLE) and the underdamped limit.
The GLE row uses the potential class in \cite[Assumption~3(ii)]{LS}.
A dash denotes an unreported one-step rate.}
\label{tab:contraction}
\tablebodyfont
\begin{tabular*}{\papertablewidth}{@{\extracolsep{\fill}}lcc@{}}
\toprule
\textbf{Algorithm} & \textbf{Sufficient step scale} & \textbf{Sharp gap at that step scale}\\
\midrule
EM            & $\OO(1/(\xi\sqrt L))$ & $\Theta(m/(L\gamma^2))$\\
BAOAB, OBABO  & $\OO(\xi/(\gamma^2\sqrt L))$ & $\Theta(m\xi^2/(L\gamma^4))$\\
BUB, UBU      & $\OO(\xi/(\gamma^2\sqrt L))$ & $\Theta(m\xi^2/(L\gamma^4))$\\
\midrule
\textbf{Algorithm} & \textbf{Previous step restriction} & \textbf{Previous explicit best rate}\\
\midrule
BAOAB, OBABO (GLE)   & $0<\Delta<\Delta_0$ (implicit) & --- \cite[Thm.~3.1]{LS}\\
BAOAB, OBABO (limit) & $\OO(1/\sqrt L)$ & $\OO(m/L)$ \cite[Thms.~5.1--5.2]{LPW}\\
\bottomrule
\end{tabular*}
\end{table}

\paragraph{Canonical coordinates.}
The proof uses a time and velocity rescaling that fixes the effective friction at $4$.
Let $a=\gamma^2/\xi$, let $t$ be the normalized time of \eqref{eq:sde}, and let
$\omega=\sqrt L\,a/4$. The new time is $\tilde t=(a/4)t$, and the state and parameters become
\begin{equation}\label{eq:errorunits}
 \Phi_a(x,v,z)=\left(x,\frac{4v}{a},\frac{4z}{a}\right),\qquad
 (\tilde L,\tilde\kappa,\tilde h,\tilde\gamma,\tilde\xi)=
 \left(\frac{La^2}{16},\,\frac{\kappa a^2}{16},\,
       \frac{ah}{4},\,\frac{4\xi}{\gamma},\,\frac{4\xi}{a}\right).
\end{equation}
In physical units, the new step is $\tilde h=\omega\Delta$ and the new velocities are
$(V_{\rm phys},Z_{\rm phys})/\omega$. The canonical force is $-\nabla U/\tilde L$, so the
curvature range and thermostat parameters satisfy
\begin{equation}\label{eq:thermoscale}
 \frac{m}{\tilde L}\le\lambda\le\frac{L}{\tilde L}\le1,\qquad
 \frac{\tilde\gamma^2}{\tilde\xi}=4,\qquad
 \tilde\xi=\frac{4\xi^2}{\gamma^2}\ge4
\end{equation}
by \eqref{eq:paramregion}. Table~\ref{tab:coords} collects the conversions.

\begin{table}[!htb]
\centering\mathversion{tablecm}
\caption{Summary of the three time and coordinate scalings used in the paper, where
$a=\gamma^2/\xi$ is the normalized effective friction.}
\label{tab:coords}
\tablebodyfont
\begin{tabular*}{\papertablewidth}{@{\extracolsep{\fill}}lcccc@{}}
\toprule
\textbf{Coordinates} & \textbf{State} & \textbf{Step} & \textbf{Thermostat} & \textbf{Eff.\ friction}\\
\midrule
Physical & $(X,\sqrt L\,V,\sqrt L\,Z)$ & $\Delta=h/\sqrt L$ & $(\sqrt L\,\gamma,\sqrt L\,\xi)$ & $\sqrt L\,a$\\
Normalized \eqref{eq:sde} & $(X,V,Z)$ & $h$ & $(\gamma,\xi)$ & $a=\gamma^2/\xi$\\
Canonical \eqref{eq:errorunits} & $(X,4V/a,4Z/a)$ & $\tilde h=ah/4$ & $(\tilde\gamma,\tilde\xi)=(4\xi/\gamma,4\xi/a)$ & $4$\\
\bottomrule
\end{tabular*}
\end{table}

\begin{proof}[Proof of Theorem~\ref{th:param}]
The map $\Phi_a$ in \eqref{eq:errorunits} conjugates each drift, kick, and thermostat stage,
as well as the EM update, to the corresponding canonical update. The one-step
squared-distance factors therefore agree after transforming the metric.

Lemmas~\ref{lem:metrics-short} and~\ref{lem:metrics-var} in Appendix~\ref{app:metrics} construct a metric
in which $J_0$ is nonexpansive and $J_1$ has a relative squared-distance deficit at least $\tilde h/5$.
For $4\le\tilde\xi\le420$ the construction applies for $\tilde h\le10^{-3}$. For
$\tilde\xi\ge420$ (equivalently $\xi^2\ge105\gamma^2$) it applies for $\tilde h\le10^{-3}$
for the splittings and for $\tilde h\tilde\xi\le1/4$ for EM. Under \eqref{eq:errorunits},
$\tilde h=ah/4$ and $\tilde h\tilde\xi=\xi h$, which convert the canonical bounds to the
stated step ranges. For EM, $h\le c/\xi$ gives $\tilde h\le c/4=10^{-3}$ since $a\le\xi$,
and $\tilde h\tilde\xi\le c<1/4$.
Applying the curvature-interpolation inequality in Lemma~\ref{th:end} with lower curvature
$m/\tilde L$ from \eqref{eq:thermoscale} gives
\[
 q\ge\frac{\tilde h}{5}\,\frac{m}{\tilde L}=\frac{4m}{5L}\frac{\xi}{\gamma^2}\,h.
\]
Lemma~\ref{lem:metrics-var} in Appendix~\ref{app:metrics} also shows that the mode $\lambda=m/\tilde L$ satisfies
\[
 1-\rho(J_\lambda)^2\le C\tilde h\lambda
\]
for a universal constant $C$. Every induced matrix norm dominates the spectral radius, so taking
this one-dimensional quadratic potential proves the upper bound in \eqref{eq:paramrate}.
\end{proof}

At finite memory, Leimkuhler and Sachs prove geometric ergodicity in a weighted supremum norm
with an implicit step threshold and decay factor \cite[Theorem~3.1]{LS}. Their potential
assumption is $U(x)=\frac12 x^\top\Omega x+U_2(x)$, where $\Omega$ is symmetric positive
definite and $U_2\in C^\infty(\R^d)$ has bounded derivatives of every order $j\ge1$
\cite[Assumption~3(ii)]{LS}. In the underdamped
limit the physical friction is $\sqrt L\,\gamma^2/\xi$ by \eqref{eq:physicalrates}.
For BAOAB and OBABO, the kinetic bound at the original grid times has factor
$7(1-\delta)^{(n-1)/2}$ in the weighted norm \cite[Theorems~5.1--5.2]{LPW}.
Both methods admit the following sufficient step and gap $\delta$:
\[
 2\sqrt L\,\Delta<1-\exp[-\sqrt L\,(\gamma^2/\xi)\Delta],
 \qquad \delta=\frac{m\Delta^2}{4\left(1-\exp[-\sqrt L\,(\gamma^2/\xi)\Delta]\right)} .
\]
For example, $\Delta=1/(8\sqrt L)$ satisfies the restriction for every $\gamma^2/\xi\ge4$,
since $1-\exp(-1/2)>1/4$. The certified gap then has order $m/L$.
The finite-memory step $c\,\xi/(\gamma^2\sqrt L)$ has the same scale when $\gamma^2/\xi$
is of order one. For large $\gamma^2/\xi$, the kinetic theorem certifies a larger
step scale than the sufficient finite-memory bound in \eqref{eq:paramrate}.

\paragraph{Convergence at the original grid times.}
Let $1-r_h$, with $0<r_h<1$, be a squared-distance contraction factor in a metric $S_h$
for a period of \eqref{eq:cuts}, or for an EM step. Throughout the parameter and
step ranges of Theorem~\ref{th:param}, its proof gives such a metric with
$r_h=(4m/(5L))(\xi/\gamma^2)h$ after transforming back to the coordinates of \eqref{eq:sde}.
For $n\ge1$, synchronous chains observed on the original grid satisfy
\begin{equation}\label{eq:gridcontract}
 |Y_n-\tilde Y_n|\le \e^{2h}\sqrt{\operatorname{cond}(S_h)}\,
 (1-r_h)^{(n-1)/2}|Y_0-\tilde Y_0|.
\end{equation}
Indeed, \eqref{eq:cuts} leaves $n-1$ complete periods between two exterior pieces.
Their total Euclidean Lipschitz factor is at most $\e^{2h}$, since
$\mathsf O_t$ is nonexpansive and $\mathsf A_t$, $\mathsf B_t$ and $E_t$ each
have Lipschitz constant at most $\e^t$. Conversion from the $S_h$ norm gives
the square root of its condition number. For EM all $n$ steps contract in $S_h$.

Taking the infimum over initial couplings gives \eqref{eq:gridcontract} in $\W_2$,
as in the kinetic Langevin argument of \cite[Proposition~2.4]{LPW}.
Linear growth and Gaussian increments ensure that $P_h$ maps $\mathcal P_2$ into itself.
For fixed $h$, a sufficiently high power of $P_h$ is a strict contraction on this complete
space. Its unique fixed point $\pi_h$ (also written $\pi_{h,\xi}$ when emphasizing its dependence on $\xi$) is fixed by $P_h$, since the two kernels commute.
For any stationary probability, couple its initial state with a draw from $\pi_h$.
By \eqref{eq:gridcontract} the two chains approach one another almost surely.
The bounded convergence theorem applied to bounded Lipschitz test functions then gives equality with $\pi_h$.

\paragraph{Continuous-time contraction.}
The EM estimate also gives a contraction bound for the diffusion throughout
\eqref{eq:paramregion}. Fix an admissible EM step and its metric $S_h$ in the
original coordinates. Expanding the squared norm of $I+hF_\lambda$ gives
\[
 F_\lambda^\top S_h+S_hF_\lambda
 \preceq -\frac{r_h}{h}S_h-hF_\lambda^\top S_hF_\lambda
 \preceq -\frac{4m\xi}{5L\gamma^2}S_h,\qquad \lambda\in[m/L,1].
\]
For two solutions driven by the same Brownian motion, diagonalize the averaged
Hessian in \eqref{eq:Q} at each time and apply the inequality on each eigenspace.
Integrating the differential inequality for the squared distance and taking the
infimum over initial couplings gives
\[
 \W_{2,S_h}(\mu P_t^{\rm ex},\nu P_t^{\rm ex})
 \le \exp\!\left(-\frac{2m\xi}{5L\gamma^2}\,t\right)\W_{2,S_h}(\mu,\nu),
 \qquad t\ge0 .
\]

\subsection{Nonasymptotic Wasserstein error bounds}\label{sec:bias}
The error after $n$ steps has two contributions. Contraction makes the effect of the
initial law decay exponentially in $n$. Discretization creates a discrepancy even if
the chain starts at the Gibbs law $\pi$. Theorem~\ref{th:bias} bounds this second
contribution uniformly in $n$ by a power of the step size, which also bounds the
stationary bias. Table~\ref{tab:bias-orders} gives the orders for the full state and
for the projected laws when the Hessian is Lipschitz.

\begin{table}[!htb]
\centering\mathversion{tablecm}
\caption{Stationary Wasserstein bias orders under a Lipschitz Hessian in Theorem~\ref{th:bias},
uniformly in $\xi$ at fixed effective friction $a=\gamma^2/\xi\ge4$.
The parameter ranges F and W are given in \eqref{eq:regimes}.}
\label{tab:bias-orders}
\tablebodyfont
\begin{tabular*}{\papertablewidth}{@{\extracolsep{\fill}}lccc@{}}
\toprule
\textbf{Scheme} & \textbf{Full state in F} & \textbf{Full state in W} & \textbf{$(X,V)$ or $X$ in F and W} \\
\midrule
BAOAB, OBABO & $\OO(\tilde h^2)$ & $\OO(\tilde h^2)$ & $\OO(\tilde h^2)$ \\
BUB, UBU & $\OO(\tilde h^2)$ & $\OO(\tilde h^{3/2})$ & $\OO(\tilde h^2)$ \\
\bottomrule
\end{tabular*}
\end{table}

Both regimes use the canonical step $0<\tilde h=ah/4\le h_*=10^{-3}$ from
Table~\ref{tab:coords}. Regime W has two well-separated real thermostat decay rates,
which enter the full-state bias bound for BUB and UBU. The two parameter ranges are
\begin{equation}\label{eq:regimes}
 \begin{aligned}
  {\rm F}:\quad &1\le \xi^2/\gamma^2<105,\qquad &0<\tilde h\le h_*,\\
  {\rm W}:\quad &\xi^2/\gamma^2\ge105, &0<\tilde h\le h_* .
 \end{aligned}
\end{equation}
At fixed $a$ and $U$, the constants in these bounds are independent of $\xi$. Both
$\tilde h/h=a/4$ and the map $\Phi_a$ are then fixed, so the same orders hold in the
normalized state of \eqref{eq:sde}. Theorem~\ref{th:bias} also provides first-order
bounds for the four splittings under Assumption~\ref{ass:potential} alone and for EM in F.

For the precise bounds, write $\tilde\mu=(\Phi_a)_\#\mu$, $\tilde\pi=(\Phi_a)_\#\pi$,
and $\tilde\pi_{\tilde h,\tilde\xi}=(\Phi_a)_\#\pi_{h,\xi}$. Let $\tilde P_{\tilde h}$ be
the numerical transition kernel in the canonical state $(X,4V/a,4Z/a)$.
The prefactors use the root-mean-square velocity under \eqref{eq:gibbs} and the Hessian
Lipschitz constant $M_3$ for the higher-order bounds, where
$\|\nabla^2U(x)-\nabla^2U(y)\|\le M_3|x-y|$ for all $x,y\in\R^d$.
Let $x_*$ minimize $U$ and define
\begin{equation}
 D=\sqrt{\frac{d}{L}},\qquad
 \tilde D=\sqrt{\frac{d}{\tilde L}},\qquad
 \tilde A=\tilde D+\frac{M_3}{\tilde L^2}\sqrt{d(d+2)} .\label{eq:momscale}
\end{equation}

The next theorem combines contraction with local equilibrium-defect bounds to give
nonasymptotic Wasserstein error estimates and stationary bias bounds across both regimes.
\begin{theorem}\label{th:bias}
Let $U$ satisfy Assumption~\ref{ass:potential} and suppose $4\le a=\gamma^2/\xi\le\xi$ in
\eqref{eq:sde}. Use the canonical coordinates and parameters \eqref{eq:errorunits}
and the regimes F and W in \eqref{eq:regimes}. The four splittings in
Table~\ref{tab:contraction} are admissible in both regimes. EM is also admissible in F.
Take $\mu\in\mathcal P_2(\R^{3d})$ with $\tilde\mu=(\Phi_a)_\#\mu$, and let $p$ be the identity
or the projection onto $(x,v)$ or $x$. Set $\tilde B_1=\tilde D$ and $\tilde B_{3/2}=\tilde B_2=\tilde A$
from \eqref{eq:momscale}.
The following bounds hold with the common prefactor $C_b=2\cdot10^6$.
\begin{enumerate}
\renewcommand{\labelenumi}{(\roman{enumi})}
\item \emph{Nonasymptotic error and invariant bias.}
For every $n\ge0$,
\begin{equation}
 \W_2(p_\#(\tilde\mu \tilde P_{\tilde h}^n),p_\#\tilde\pi)
 \le C_{\mathrm g}\,\e^{-n\tilde h/(\alpha_{\mathrm g}\tilde\kappa)}\W_2(\tilde\mu,\tilde\pi)
     +C_b\tilde\kappa\tilde B_j \tilde h^j .
 \label{eq:bias}
\end{equation}
Here $(C_{\mathrm g},\alpha_{\mathrm g})=(72,10)$ in F and $(28,8)$ in W.
The bound holds with $j=1$ for each admissible method and projection. For $j=1$ in W,
one may take $C_b=2.1\cdot10^4$.
For any admissible exponent $j$, the invariant bias
$\W_2(p_\#\tilde\pi_{\tilde h,\tilde\xi},p_\#\tilde\pi)$ is at most $C_b\tilde\kappa\tilde B_j \tilde h^j$.

\item \emph{Second-order bounds.}
If $\nabla^2 U$ is $M_3$-Lipschitz, BAOAB and OBABO admit $j=2$ for all three
choices of $p$ in both regimes. BUB and UBU admit $j=2$ for all three
projections in F and for the projections onto $(x,v)$ and $x$ in W.

\item \emph{Full-state bias of BUB and UBU in W.}
If $\nabla^2 U$ is $M_3$-Lipschitz, BUB and UBU admit $j=3/2$ for $p=\mathrm{id}$ in W.
Their full-state invariant bias also satisfies
\begin{equation}
 \W_2(\tilde\pi_{\tilde h,\tilde\xi},\tilde\pi)\le C_b\tilde\kappa\tilde A
 \left[\tilde h^2+\min\!\left(\tilde\gamma\tilde h^2,\frac{\tilde\gamma}{s}\tilde h\right)\right],
 \qquad s=\frac{\tilde\xi+\sqrt{\tilde\xi^2-16\tilde\xi}}{2} .
 \label{eq:interpolating}
\end{equation}
\end{enumerate}
\end{theorem}

The difference between the two orders for BUB and UBU in W comes from the fast
thermostat mode. With $s$ as in \eqref{eq:interpolating}, let
$r=\tilde\xi-s$ and $\theta=\tilde\gamma/s$, so that $\theta^2s=r$ and $r\le4.04$
by the estimates in the proof of Lemma~\ref{lem:metrics-short}. The fast term in the blockwise quadrature error
in $Z$ is controlled by $\theta\min(\tilde h,s\tilde h^2)$ in \eqref{eq:fastquadrature}.
When this error propagates into $(X,V)$, Lemma~\ref{lem:fast-filter} gives an additional
factor of $\theta$. The resulting step-size factors satisfy
\[
 \theta\min(\tilde h,s\tilde h^2)\le\sqrt r\,\tilde h^{3/2},\qquad
 \theta^2\min(\tilde h,s\tilde h^2)\le r\tilde h^2 .
\]

\begin{remark}[Parameter regimes]\label{rem:params}
The condition $a=\gamma^2/\xi\ge4$ in \eqref{eq:paramregion} ensures that the rescaled
curvature upper bound satisfies $L/\tilde L=16/a^2\le1$ by \eqref{eq:errorunits}, and
$a\le\xi$ ensures $\tilde\xi=4\xi^2/\gamma^2\ge4$ in \eqref{eq:thermoscale}. The split at $\xi^2/\gamma^2=105$
(equivalently $\tilde\xi=420$) separates regime F from the real-root short-memory regime W,
where the thermostat eigenvalues $-r,-s$ of $K$ in \eqref{eq:diag} (Section~\ref{sec:limit})
satisfy $\theta=\sqrt{r/s}\le 1/10$. In F, the proof of Lemma~\ref{lem:metrics-var}\textup{(i)}
treats the thermostat deficit exactly and estimates the curvature term separately.
\end{remark}

\paragraph{Dimension-dependent prefactors.}
If $U$ is a sum of one-dimensional functions in an orthonormal basis,
$\tilde A_{\rm sep}=\tilde D+M_3\sqrt{3d}/\tilde L^2$ replaces $\tilde A$ in the
higher-order bounds of Theorem~\ref{th:bias}. If $U\in C^3(\R^d)$ satisfies
\begin{equation}
 \sup_{x\in\R^d}\left(2\|\nabla^3 U(x)\|_{\rm HS}^2+|\nabla\Delta U(x)|^2\right)^{1/2}\le M_F\sqrt d,
 \label{eq:refined}
\end{equation}
then $\tilde A_F=\tilde D+M_F\sqrt d/\tilde L^2$ replaces $\tilde A$. The Hilbert--Schmidt
norm in \eqref{eq:refined} sums squares over all three tensor indices.

To pass from a local error to a bound uniform in the number of steps, start one numerical
chain with law $\pi$. Each time interval creates a discrepancy from $\pi$ which the
remaining steps contract. For the free-flow schemes in W, we integrate the rapidly varying
force over a block of $\nblock$ steps so that the force errors can cancel before we take the norm.
The following lemma converts a one-step or blockwise equilibrium defect into a uniform-in-time error bound.
\begin{lemma}[Propagation of a stationary defect]\label{th:transfer}
Suppose $P$ acts on $\mathcal P_2$ and satisfies
\[
 \W_2(\mu P^j,\nu P^j)\le C\rho^j\W_2(\mu,\nu)
 \qquad(j\ge0,\quad \mu,\nu\in\mathcal P_2)
\]
with $C\ge1$ and $0<\rho<1$. For an integer $\nblock\ge1$ and $\pi\in\mathcal P_2$, take $d_0=0$ and
$d_\ell\ge\W_2(\pi P^\ell,\pi)$ for $1\le\ell\le\nblock$. Then for $n=N\nblock+r$ with integers
$N\ge0$ and $0\le r<\nblock$,
\begin{equation}
 \W_2(\pi P^n,\pi)\le d_r+
 C d_{\nblock}\sum_{i=0}^{N-1}\rho^{i\nblock+r} .\label{eq:blocktransfer}
\end{equation}
For $\nblock=1$ this gives $C d_1/(1-\rho)$. A coupling of each defect may also be propagated synchronously and
projected before taking its $L^2$ norm.

In a Hilbert norm, suppose a coupled error with $e_0=0$ obeys
$e_{i+1}=D_i+Z_i+R_i$ for $i\ge0$. Assume that $0\le q<1$ and
\[
 \rms{D_i}\le q\rms{e_i},\qquad \E\langle D_i,Z_i\rangle=0,\qquad
 \rms{Z_i}\le u,\qquad \rms{R_i}\le v \qquad(i\ge0).
\]
Then
\[
 \sup_{i\ge0}\rms{e_i}\le\frac{u}{\sqrt{1-q^2}}+\frac{v}{1-q}.
\]
\end{lemma}
\begin{proof}
The triangle inequality and the common numerical suffix yield
\[
 \W_2(\pi P^n,\pi)\le d_r+
 \sum_{i=0}^{N-1}\W_2\left((\pi P^{\nblock})P^{i\nblock+r},\pi P^{i\nblock+r}\right)
 \le d_r+C d_{\nblock}\sum_{i=0}^{N-1}\rho^{i\nblock+r}.
\]
A coupling propagated through the common suffix also bounds the distance after a
projection by the rms of the projected difference. For the Hilbert estimate, let $a_i=\rms{e_i}$,
$\bar u=u/\sqrt{1-q^2}$, and $\bar v=v/(1-q)$. If $a_i\le \bar u+\bar v$, orthogonality and
the triangle inequality in $\R^2$ give
\begin{align*}
 a_{i+1} &\le \sqrt{q^2a_i^2+u^2}+v\\
         &\le \sqrt{q^2\bar u^2+u^2}+q\bar v+v=\bar u+\bar v .
\end{align*}
Induction proves the estimate.
\end{proof}

\begin{proof}[Proof of Theorem~\ref{th:bias}]
Throughout the proof we work in the canonical coordinates \eqref{eq:errorunits}.
Insert the numerical chain started from $\tilde\pi$ in the triangle inequality,
\[
 \W_2(p_\#(\tilde\mu \tilde P_{\tilde h}^n),p_\#\tilde\pi)
 \le \W_2(\tilde\mu \tilde P_{\tilde h}^n,\tilde\pi \tilde P_{\tilde h}^n)
     +\W_2(p_\#(\tilde\pi \tilde P_{\tilde h}^n),p_\#\tilde\pi).
\]
Here $p$ is $1$-Lipschitz. The contraction bound \eqref{eq:contract} controls the first term
by the transient term in \eqref{eq:bias}.

For the second term, Lemma~\ref{lem:local-bias} in Appendix~\ref{app:local} estimates
$\W_2(\tilde\pi\tilde P_{\tilde h}^n,\tilde\pi)$ for all admissible methods in F and for
BAOAB and OBABO in W, using Hamiltonian Verlet comparisons for BAOAB and OBABO, a centered
noise residual for EM, and one-step force quadrature for BUB and UBU in F.

For BUB and UBU in W, take $\nblock=\lceil1/\tilde h\rceil$ and write
$n=N\nblock+r$ with $0\le r<\nblock$ as in Lemma~\ref{th:transfer}. Then $1\le\nblock\tilde h\le2$.
Lemma~\ref{lem:quad-block} in Appendix~\ref{app:quad} couples a numerical block and an exact
diffusion block from the same equilibrium initial state and bounds their final difference
$\delta Y=(\delta x,\delta v,\delta z)$. Let $\theta=\tilde\gamma/s$, with $s$ as in
\eqref{eq:interpolating}. The grid contraction bound \eqref{eq:contract} in W
gives the geometric sum in \eqref{eq:blocktransfer} the bound
\[
 \sum_{i=0}^{N-1}\e^{-(i\nblock+r)\tilde h/(8\tilde\kappa)}
 \le \left(1-\e^{-\nblock\tilde h/(8\tilde\kappa)}\right)^{-1}
 \le 9\tilde\kappa .
\]
The propagation factor in \eqref{eq:blocktransfer} is thus at most
$1+28\cdot9\tilde\kappa\le253\tilde\kappa$. Applying \eqref{eq:blocktransfer}
to the bounds on $\rms{\delta Y}$ in \eqref{eq:basicblock} and \eqref{eq:weightblock} gives
the full-state bounds with $j=1$ and $j=3/2$, respectively. Applying it to \eqref{eq:fullblock}
with $\theta=\tilde\gamma/s$ gives \eqref{eq:interpolating}. The resulting prefactor is at most
$80\cdot253$ for these full-state bounds. Lemma~\ref{lem:local-bias}(i) gives a prefactor
$3\cdot10^3$ for BAOAB and OBABO. Thus $C_b=2.1\cdot10^4$ suffices for $j=1$ in W.

For the second-order marginal bound, Lemma~\ref{lem:quad-block} (\eqref{eq:weightblock}) gives
\[
 \rms{(\delta x,\delta v)}+\theta\,\rms{\delta z}\le 80\tilde A\tilde h^2.
\]
By Lemma~\ref{lem:fast-filter} in Appendix~\ref{app:quad} (specifically \eqref{eq:fastfilter}),
an initial difference $(0,0,c)$ contributes at most $14\theta|c|$ to the slow-state
difference over a block and to the full-state difference after one complete block, so
Euclidean contraction \eqref{eq:contract} controls propagation over the remaining blocks.
The resulting summation \eqref{eq:projectedblockbias} in Lemma~\ref{lem:fast-filter} gives
the second-order bound for $(x,v)$, and hence also for $x$ by $1$-Lipschitz projection.

The prefactors in the full-state block estimates and \eqref{eq:projectedblockbias} are bounded
by the choice $C_b=2\cdot10^6$ from Lemma~\ref{lem:local-bias}.

Finally, Lemma~\ref{lem:contract-euclid} (\eqref{eq:contract}) gives
$\tilde\mu \tilde P_{\tilde h}^n\to\tilde\pi_{\tilde h,\tilde\xi}$ in $\W_2$.
Taking $n\to\infty$ in \eqref{eq:bias} gives the invariant bias bound.
\end{proof}

Solving separately for the transient and stationary terms in Theorem~\ref{th:bias} gives the
following gradient complexity bound.
\begin{corollary}\label{th:cost}
Under the assumptions of Theorem~\ref{th:bias}, use the canonical units \eqref{eq:errorunits}.
Let $C_b$ be a valid bias prefactor in \eqref{eq:bias} for the chosen scheme,
projection $p$, and exponent $j$, and take $(C_{\mathrm g},\alpha_{\mathrm g})$ from \eqref{eq:sharp-grid-contract}.
\begin{enumerate}
\renewcommand{\labelenumi}{(\roman{enumi})}
\item \emph{Step size and number of iterations.}
For accuracy $\varepsilon>0$, set
\begin{align*}
 \tilde h &= \min\left\{h_*,\left(\frac{\varepsilon}{2C_b\tilde\kappa\tilde B_j}\right)^{1/j}\right\},\\
 n &= \left\lceil\frac{\alpha_{\mathrm g}\tilde\kappa}{\tilde h}
       \log^+\!\left(\frac{2C_{\mathrm g}\W_2(\tilde\mu,\tilde\pi)}{\varepsilon}\right)\right\rceil ,
\end{align*}
where $\log^+(u)=\max(0,\log u)$ for $u>0$ and $\log^+(0)=0$.
Then $\W_2(p_\#(\tilde\mu \tilde P_{\tilde h}^n),p_\#\tilde\pi)\le\varepsilon$.

\item \emph{Gradient evaluations.}
To produce the full grid state at $n\ge1$,
BAOAB, OBABO and BUB use $n+1$ gradient evaluations, and the other methods in the upper
block of Table~\ref{tab:contraction} use $n$. If only $X_n$ is required, $n$ gradients
suffice for all four splittings. In BAOAB and BUB, $X_n$ is available before the closing
half-kick. In OBABO the closing half-kick and thermostat both preserve $X_n$.
For $n=0$ the cost is zero.

\item \emph{Dimension dependence.}
Fix $L,M_3,\kappa,a$ and suppose that the initial laws in canonical units satisfy
$\W_2(\tilde\mu_d,\tilde\pi_d)\le C_0 d^\beta$ for constants $C_0>0$ and $\beta\ge0$
independent of $d$ and $\varepsilon$. Up to logarithmic factors in $d$ and $1/\varepsilon$,
the second-order gradient cost at small tolerance is $\OO(d^{1/2}\varepsilon^{-1/2})$.
For separable potentials, or under \eqref{eq:refined} with $M_F$ independent of $d$,
it is $\OO(d^{1/4}\varepsilon^{-1/2})$.
\end{enumerate}
\end{corollary}
\begin{proof}
With the stated choices of $\tilde h$ and $n$, each of the two terms on the right-hand side of
\eqref{eq:bias} is at most $\varepsilon/2$. For $j=2$, the prefactor of the logarithm is
\[
 \frac{\alpha_{\mathrm g}\tilde\kappa}{\tilde h}
 =\alpha_{\mathrm g}\max\left\{\frac{\tilde\kappa}{h_*},
           \sqrt{2C_b}\,\tilde\kappa^{3/2} \tilde B_2^{1/2}\varepsilon^{-1/2}\right\}.
\]
Under the initialization in (iii), the logarithm in (i) is at most
$\log^+(2C_{\mathrm g} C_0 d^\beta/\varepsilon)$. The prefactors in \eqref{eq:momscale} and the
refinements for separable potentials or potentials satisfying \eqref{eq:refined} give
the stated dimension exponents. The initialization at $(x_*,0,0)$ satisfies (iii)
with $\beta=1/2$. Indeed, Lemma~\ref{lem:gibbs-moments}
in Appendix~\ref{app:local} proves $\E_{\tilde\pi}[(X-x_*)\cdot\nabla U(X)]=d$, so strong
convexity gives $\E_{\tilde\pi}|X-x_*|^2\le d/m$. Each of the two Gaussian factors of $\tilde\pi$
contributes $\tilde D^2$, and hence
\[
 \W_2(\delta_{(x_*,0,0)},\tilde\pi)\le\sqrt{\tilde\kappa+2}\,\tilde D .
\]
For a general initial law $\tilde\mu$, the triangle inequality gives
\[
 \W_2(\tilde\mu,\tilde\pi)
 \le \left(\int_{\R^{3d}}|y-(x_*,0,0)|^2\,\tilde\mu(\mathrm{d}y)\right)^{1/2}
     +\sqrt{\tilde\kappa+2}\,\tilde D . \qedhere
\]
\end{proof}

We also record the direct consequence of the $\W_2$ bias bound for Lipschitz observables,
together with the finite-time weak order of the five schemes at fixed parameters in the
normalized coordinates of \eqref{eq:sde}.
\begin{proposition}[Observable error and finite-time weak order]\label{prop:weak-order}
Work in the normalized coordinates of \eqref{eq:sde} under Assumption~\ref{ass:potential}.
\begin{enumerate}
\renewcommand{\labelenumi}{(\roman{enumi})}
\item Suppose that $P_h$ admits an invariant law $\pi_h\in\mathcal P_2(\R^{3d})$.
For any Lipschitz observable $\varphi:\R^{3d}\to\R$,
\[
 \left|\int_{\R^{3d}}\varphi\,\mathrm{d}\pi_h-
       \int_{\R^{3d}}\varphi\,\mathrm{d}\pi\right|
 \le\operatorname{Lip}(\varphi)\W_2(\pi_h,\pi).
\]
\item Fix $T>0$ and $(L,\gamma,\xi)$, and assume that $g\in C^\infty(\R^d;\R^d)$ has bounded
derivatives of every order $j\ge1$, $\varphi\in C_b^\infty(\R^{3d})$ has bounded derivatives of
all orders, and $Y_0$ has finite polynomial moments of all orders. For $h=T/n$,
\[
 \left|\E[\varphi(Y_n)]-\E[\varphi(Y_T^{\rm ex})]\right|=\OO_T(h^p),
\]
with $p=2$ for BAOAB, OBABO, BUB, and UBU, and $p=1$ for EM.
\end{enumerate}
\end{proposition}
\begin{proof}
For (i), integrating $|\varphi(Y)-\varphi(\tilde Y)|\le\operatorname{Lip}(\varphi)|Y-\tilde Y|$
against an optimal coupling of $\pi_h$ and $\pi$ and applying the Cauchy--Schwarz inequality
yields the bound.

For (ii), let $\psi\in C_b^\infty(\R^{3d})$ have bounded derivatives of all orders and let
$0<h\le1$. The generator decomposition is $\mathcal A+\mathcal B+\mathcal O$ for BAOAB and
OBABO and $\mathcal B+\mathcal U$ for BUB and UBU. In each case every generator acts
for total duration $h$, and reversal pairs each ordered cross term with its
reverse. Applying Dynkin's formula to the substeps and to \eqref{eq:sde} gives
\begin{align*}
 \left|(P_h\psi)(y)-\psi(y)-h(\mathcal L\psi)(y)-\frac12 h^2(\mathcal L^2\psi)(y)\right|
 &\le C_\psi h^3(1+|y|^6),\\
 \left|(P_h^{\rm ex}\psi)(y)-\psi(y)-h(\mathcal L\psi)(y)-\frac12 h^2(\mathcal L^2\psi)(y)\right|
 &\le C_\psi h^3(1+|y|^6),
\end{align*}
whereas fourth-order Taylor expansion of $\psi\left(y+hb(y)+\sigma e_z\Delta B\right)$ using
$\E[(\Delta B)^{\otimes 3}]=0$ gives
\[
 \left|(P_h^{\rm EM}\psi)(y)-\psi(y)-h(\mathcal L\psi)(y)\right|
 \le C_\psi h^2(1+|y|^4).
\]
Let $u(t,y)=(P_{T-t}^{\rm ex}\varphi)(y)$ for $0\le t\le T$. Since $D^j b$ is bounded on
$\R^{3d}$ for every $j\ge1$, differentiating \eqref{eq:sde} with respect to the initial state
and applying Gr\"onwall's inequality bounds $\sup_{0\le t\le T,\,y\in\R^{3d}}|D_y^j u(t,y)|$
for each $j\ge1$. Let $y_*=(x_*,0,0)$, $h=T/n$, and $\ell\ge1$ be an integer.
Expanding $|Y_{m+1}-y_*|^{2\ell}$ across each
deterministic and centered Gaussian stage and applying Young's inequality gives
\[
 \E[|Y_{m+1}-y_*|^{2\ell}\mid Y_m=y]\le(1+C_\ell h)|y-y_*|^{2\ell}+C_\ell h .
\]
Adding one and iterating gives
\[
 \sup_{0\le m\le n}\E|Y_m-y_*|^{2\ell}
 \le \e^{C_\ell T}\left(1+\E|Y_0-y_*|^{2\ell}\right),
\]
which bounds the moments of order $2\ell$ uniformly for $h=T/n$.
Since $P_h^{\rm ex}u((m+1)h,\cdot)=u(mh,\cdot)$,
telescoping over $0\le m<n$ yields
\[
 \left|\E[\varphi(Y_n)]-\E[\varphi(Y_T^{\rm ex})]\right|
 \le\sum_{m=0}^{n-1}\left|\E\left[\left((P_h-P_h^{\rm ex})u((m+1)h,\cdot)\right)(Y_m)\right]\right|
 =\OO_T(h^p),
\]
with $p=2$ for the four splittings and $p=1$ for EM.
\end{proof}

\section{Stationary Laws in the Fixed-Step White-Noise Limit}\label{sec:limit}
Suppose now that the time step is held fixed while the memory time tends to zero.
The effective friction is the integral of the memory kernel, so we keep
$a=\gamma^2/\xi$ fixed. For the exact force-free stages it suffices to follow the two
decay rates of the thermostat. In the real-root regime $\xi>4a$, let
\[
 r=\frac{\xi-\sqrt{\xi^2-4a\xi}}{2},\qquad s=\xi-r,\qquad \theta=\sqrt{r/s}.
\]
Then
\begin{equation}
 \begin{aligned}
 r&=a+\OO(a^2/\xi), & s&=\xi-a+\OO(a^2/\xi),\\
 K&=T\diag(-r,-s)T^{-1}, & T&=\begin{pmatrix}1&-\theta\\-\theta&1\end{pmatrix}.
 \end{aligned}
 \label{eq:diag}
\end{equation}
Indeed $rs=a\xi$, $r=a(1+r/s)$, and $K T=T\diag(-r,-s)$. Thus $\|T-I\|=\theta$ and
$\|T^{-1}-I\|\le\theta/(1-\theta)$. In particular $R_t\to\diag(\e^{-at},0)$ for each $t>0$. The limiting
thermostat performs a velocity OU step of friction $a$ and draws a fresh $\mathcal N(0,I_d/L)$ for $z$. The limiting $\mathsf U$ appends the same independent refresh to the exact solution of
\[
 \mathrm{d}x_t=v_t\,\mathrm{d}t,\qquad \mathrm{d}v_t=-av_t\,\mathrm{d}t+\sqrt{2a/L}\,\mathrm{d}B_t .
\]
Consequently the projected limits of the four splittings are the same chronological words for ordinary underdamped
Langevin dynamics. The continuous limit adds $-g(x_t)\,\mathrm{d}t$ to $\mathrm{d}v_t$. The equation for $Z_t$ gives
\[
 \gamma Z_t\,\mathrm{d}t=-aV_t\,\mathrm{d}t+\sqrt{2a/L}\,\mathrm{d}B_t-\frac{\gamma}{\xi}\,\mathrm{d}Z_t .
\]
Start the full diffusion at $\pi$ and the limiting diffusion at the same $(X_0,V_0)$
with the same Brownian motion. For the rms slow-variable difference $u(t)$, integration gives
\[
 u(t)\le \frac{\gamma}{\xi}\rms{Z_t-Z_0}+(1+a)\int_0^t u(s)\,\mathrm{d}s .
\]
Indeed the limiting drift $(v,-g(x)-av)$ is $(1+a)$-Lipschitz. Stationarity gives
$\rms{Z_t-Z_0}\le2D$ independently of $t$. Hence Gr\"onwall's inequality gives, for each $T<\infty$,
\[
 \sup_{0\le t\le T}u(t)\le 2D\sqrt{a/\xi}\,\e^{(1+a)T}.
\]

We compare the stationary laws by coupling the Gaussian stages of the
finite-memory and limiting updates. The contraction bound of Lemma~\ref{lem:contract-euclid}
(\eqref{eq:contract} in W) sums their one-step discrepancies uniformly in the iteration number.
In the original normalized coordinates of \eqref{eq:sde}, the resulting stationary Wasserstein
bound is $\OO(\xi^{-1/2})$ with effective friction $a$ and admissible step
$h$ held fixed.
\begin{theorem}\label{th:limit}
Let $U$ satisfy Assumption~\ref{ass:potential}. Let $(L,h,\gamma,\xi)$ in \eqref{eq:sde} satisfy $a=\gamma^2/\xi\ge4$,
$\xi^2/\gamma^2\ge105$, and $0<\tilde h=ah/4\le10^{-3}$ (regime W of \eqref{eq:regimes}),
and adopt the canonical parameters $(\tilde L,\tilde\kappa,\tilde h,\tilde\gamma,\tilde\xi)$
and transformed coordinates of \eqref{eq:errorunits}. The limiting $(x,v)$ kernel
$\bar P_{\tilde h}$ of each splitting has a unique invariant law $\bar\pi_{\tilde h}$. Let
\[
 \tilde\Pi_{\tilde h}=\bar\pi_{\tilde h}\otimes \mathcal N(0,I_d/\tilde L),\qquad
 \tilde M_{\tilde h}=\left(\sqrt{\tilde\kappa+2}+2.1\cdot10^4\tilde\kappa\tilde h\right)\tilde D .
\]
Then
\begin{equation}
 \W_2(\tilde\pi_{\tilde h,\tilde\xi},\tilde\Pi_{\tilde h})
 \le \frac{1.25\cdot10^5\tilde\kappa}{\tilde h}(1+\tilde h^{-1/2})
     (\tilde M_{\tilde h}+\tilde h^{-3/2}\tilde D)\tilde\xi^{-1/2}. \label{eq:limitbound}
\end{equation}
By $1$-Lipschitz projection, the same upper bound holds for the $(x,v)$ marginal,
$\W_2(p_\#\tilde\pi_{\tilde h,\tilde\xi},\bar\pi_{\tilde h})$ with $p(x,v,z)=(x,v)$.
Starting the finite-parameter chain in $\tilde\Pi_{\tilde h}$ gives the same bound at every
iteration, uniformly for $\tilde h\in[\eta,h_*]$ with $\eta>0$.
Since $\tilde\xi=4\xi/a$ and $\Phi_a$ is independent of $\xi$ at fixed $a$ and $h$, the
convergence rate in the original coordinates of \eqref{eq:sde} is also $\OO(\xi^{-1/2})$.
\end{theorem}
\begin{proof}
Throughout this proof we work in the canonical coordinates \eqref{eq:errorunits} and omit
tildes from all canonical quantities
$(\tilde L,\tilde\kappa,\tilde h,\tilde\gamma,\tilde\xi,\tilde D,\tilde M_{\tilde h},\tilde\mu,\tilde\pi,\tilde\pi_{\tilde h,\tilde\xi},\tilde\Pi_{\tilde h},\tilde P_{\tilde h})$.
Thus $\xi\ge420$, $\gamma=2\sqrt\xi$, and $0<h\le10^{-3}$. In the limits below, $h,L,\kappa$ are fixed.
Let $\bar R_t=\diag(\e^{-4t},0)$ for $t>0$,
$S_t=\diag(\e^{-rt},\e^{-st})$, and $\beta_h=1+h^{-1/2}$. In regime W,
\eqref{eq:diag} gives $s\ge\xi/2$, $r-4=4\theta^2$, and
$\theta\le1/10$, so $\theta^2=r/s\le8.08/\xi$. For $0<t\le1$,
\begin{align}
 \|R_t-\bar R_t\|
 &\le \|(T-I)S_tT^{-1}+S_t(T^{-1}-I)\|+\|S_t-\bar R_t\| \notag\\
 &\le \frac{2\theta}{1-\theta}+t(r-4)+\e^{-st}
 \le 8(1+t^{-1/2})\xi^{-1/2}. \label{eq:limitR}
\end{align}
Let $\bar d_t^\top=\int_0^t e_1^\top\bar R_u\,\mathrm{d}u$ and
$\bar E_t=\begin{psmallmatrix}1&\bar d_t^\top\\0&\bar R_t\end{psmallmatrix}$.
By \eqref{eq:free} and \eqref{eq:limitR}, $|d_t-\bar d_t|\le8(t+2\sqrt t)\xi^{-1/2}$.
For $t\in\{h/2,h\}$ and $h\le10^{-3}$, this yields
\begin{equation}\label{eq:limitstage}
 \begin{aligned}
 \|R_t-\bar R_t\|&\le 8\sqrt{2}\,\beta_h\xi^{-1/2}\le12\beta_h\xi^{-1/2},\\
 \|E_t-\bar E_t\|&\le |d_t-\bar d_t|+\|R_t-\bar R_t\|\le13\beta_h\xi^{-1/2},
 \end{aligned}
\end{equation}
since $8(t+2\sqrt t)\le0.52$ on this step range.

To estimate the covariance of $\mathsf U_t$, set $X_0=0$ and $w_0\sim \mathcal N(0,I_2/L)$
in one spatial coordinate. For $0\le v\le u\le t$, the thermostat covariance
\eqref{eq:ou} and the conditional mean $R_{u-v}w_v$ give
$L\operatorname{Cov}(w_u,w_v)=R_{u-v}$. Using
$X_t=\int_0^t e_1^\top w_u\,\mathrm{d}u$, define the blocks
\begin{equation}\label{eq:freeblocks}
 m_t=\int_0^t R_u e_1\,\mathrm{d}u,\qquad
 a_t=2\int_0^t(t-u)e_1^\top R_u e_1\,\mathrm{d}u,\qquad
 A_t=\begin{pmatrix}d_t^\top\\ R_t\end{pmatrix}.
\end{equation}
The covariance of $(X_t,w_t)$ is $L^{-1}\begin{psmallmatrix}a_t&m_t^\top\\m_t&I_2\end{psmallmatrix}$.
By \eqref{eq:free}--\eqref{eq:covU}, the contribution of $w_0$ is $L^{-1}A_tA_t^\top$,
so
\begin{equation}\label{eq:limitcovdiff}
 LC_t=\begin{pmatrix}a_t&m_t^\top\\m_t&I_2\end{pmatrix}-A_tA_t^\top .
\end{equation}
For the limiting force-free step the scalar velocity is stationary, and the
independent auxiliary refresh has variance $1/L$ and zero cross covariance.
Thus \eqref{eq:freeblocks}--\eqref{eq:limitcovdiff} apply with $\bar R_t$ and bars on the other coefficients.
Integrating \eqref{eq:limitR} in \eqref{eq:freeblocks}, for $0<t\le10^{-3}$ we have
\begin{align*}
 |m_t-\bar m_t|&\le8(t+2\sqrt t)\xi^{-1/2}\le0.52\xi^{-1/2},\\
 |a_t-\bar a_t|&\le16t(t+2\sqrt t)\xi^{-1/2}\le1.04t\xi^{-1/2}.
\end{align*}
Using $\|A_t-\bar A_t\|=\|E_t-\bar E_t\|$ and $\|A_t\|,\|\bar A_t\|\le\sqrt{1+t^2}$,
equations \eqref{eq:limitcovdiff} and \eqref{eq:limitstage} give, for $t\in\{h/2,h\}$,
\begin{align}
 L\|C_t-\bar C_t\|
 &\le |a_t-\bar a_t|+|m_t-\bar m_t|
      +(\|A_t\|+\|\bar A_t\|)\|A_t-\bar A_t\|
 \le\delta_h,\notag\\
 \|R_tR_t^\top-\bar R_t\bar R_t^\top\|
 &\le 2\|R_t-\bar R_t\|\le\delta_h,\qquad
 \delta_h=27\beta_h\xi^{-1/2}. \label{eq:limitcovbound}
\end{align}
For the first bound, $0.52+1.04t+26\sqrt{1+t^2}<27$ since $t\le10^{-3}$.
The second bound controls the covariance of $\mathsf O_t$ by \eqref{eq:ou}.

In units $1/L$, the limiting $\mathsf U_t$ innovation has auxiliary variance one
and position--velocity covariance
\[
 G_t=8\int_0^t q_u q_u^\top\,\mathrm{d}u,\qquad
 q_u=\begin{pmatrix}(1-\e^{-4u})/4\\ \e^{-4u}\end{pmatrix}.
\]
Writing the determinant of this Gram matrix as a double integral gives
\begin{align*}
 \tr G_t &\le16t,\\
 \det G_t
 &=2\int_0^t\int_0^t(\e^{-4u}-\e^{-4v})^2\,\mathrm{d}u\,\mathrm{d}v\\
 &\ge 32\e^{-8t}\int_0^t\int_0^t(u-v)^2\,\mathrm{d}u\,\mathrm{d}v
 =\frac{16}{3}\e^{-8t}t^4 .
\end{align*}
For $0<t\le h_*=10^{-3}$ this gives
$\lambda_{\min}(G_t)\ge\det G_t/\tr G_t\ge t^3/4$. The corresponding
limiting covariance for $\mathsf O_t$ is $\diag(1-\e^{-8t},1)$ in units $1/L$,
with minimum eigenvalue at least $t$. For either stage length $t\in\{h/2,h\}$,
let $C'$ and $D'$ be the finite and limiting covariances on the evolving
coordinates multiplied by $L$. Then $\lambda_{\min}(D')\ge h^3/32$ and
$\|C'-D'\|\le\delta_h$ by \eqref{eq:limitcovbound}. The matrix
$X=(C')^{1/2}-(D')^{1/2}$ satisfies
$(C')^{1/2}X+X(D')^{1/2}=C'-D'$. Let $\alpha_i,\bar\alpha_j$ be the eigenvalues
of the two square roots and $Q,\bar Q$ their orthogonal eigenvector matrices.
With $\ell=\dim C'\le3$,
\begin{align*}
 \|X\|_{\rm HS}^2
 &=\sum_{i=1}^\ell\sum_{j=1}^\ell
   \frac{|(Q^\top(C'-D')\bar Q)_{ij}|^2}{(\alpha_i+\bar\alpha_j)^2}\\
 &\le 32h^{-3}\|C'-D'\|_{\rm HS}^2\le96\delta_h^2h^{-3}.
\end{align*}
Driving both updates with the same standard Gaussian $G\in\R^{\ell d}$, independent of their
incoming states, gives
the innovation difference $\rms{L^{-1/2}(X\otimes I_d)G}
=D\|X\|_{\rm HS}\le\sqrt{96}\,\delta_h h^{-3/2}D$.

Let $P=P_h$ at the finite parameters, $\bar P$ be the lifted limit on
$\R^{3d}$, and $y_*=(x_*,0,0)$. The drift and kick stages have Lipschitz
constant at most $\e^t$ for duration $t$ by their definitions and
$\|\nabla g\|\le1$. The thermostat means in \eqref{eq:ou} and their limits
are nonexpansive. For the mean of the force-free step,
$\frac{\mathrm{d}}{\mathrm{d}t}|E_ty|^2
=2(X_t\cdot V_t-\xi|Z_t|^2)\le|E_ty|^2$ by \eqref{eq:free}, where
$(X_t,V_t,Z_t)=E_ty$. The limiting mean satisfies
$\frac{\mathrm{d}}{\mathrm{d}t}(|X_t|^2+|V_t|^2)
=2X_t\cdot V_t-8|V_t|^2\le |X_t|^2+|V_t|^2$.
Thus both force-free means have Lipschitz constant at most $\e^t$.
All stage means fix $y_*$, and the product of their Lipschitz constants
over a full update is at most $\e^{2h}$.
The covariance in \eqref{eq:limitcovdiff} is bounded above by the unconditional
covariance, whose trace in units $1/L$ is at most $2+t^2$ by \eqref{eq:freeblocks}.
For $\mathsf O_t$, \eqref{eq:ou} gives a trace at most $2$ in the same units.
Each update has at most two stochastic stages. If $Y_0\sim\nu$ and
$M_\nu=\rms{Y_0-y_*}$, repeated use of the triangle inequality gives, at
each intermediate stage, $\rms{Y-y_*}\le\e^{2h}(M_\nu+2\sqrt3 D)\le2M_\nu+6D$.

At a common state $Y$, the difference of the Gaussian stage means is
$(R_t-\bar R_t)w$ in $\mathsf O_t$ and $(E_t-\bar E_t)(Y-y_*)$ in $\mathsf U_t$.
Both norms are at most $13\beta_h\xi^{-1/2}|Y-y_*|$ by \eqref{eq:limitstage}.
To compare the full
updates, replace each finite Gaussian stage in turn by its limiting stage,
using the same $G$ in the stage being replaced and identical innovations in
the common suffix. The suffix is $\e^{2h}$-Lipschitz for fixed innovations.
The resulting triangle inequality is
\begin{align}
 \W_2(\nu P,\nu\bar P)
 &\le 2\e^{2h}\left[13\beta_h\xi^{-1/2}(2M_\nu+6D)
                    +\sqrt{96}\,\delta_h h^{-3/2}D\right]\notag\\
 &\le 550\beta_h(M_\nu+h^{-3/2}D)\xi^{-1/2}. \label{eq:limitonestep}
\end{align}
In the second inequality, the coefficients of $M_\nu$ and $h^{-3/2}D$, after factoring out
$\beta_h\xi^{-1/2}$, are bounded by $52\e^{2h}<53$ and
$2\e^{2h}(78h^{3/2}+27\sqrt{96})<531$, respectively, since $h\le10^{-3}$.

For each $\mu\in\mathcal P_2$ and fixed $n$, telescoping with a finite-kernel
suffix and applying \eqref{eq:contract} in W gives
\[
 \W_2(\mu P^n,\mu\bar P^n)
 \le28\sum_{\ell=0}^{n-1}
 \W_2((\mu\bar P^\ell)P,(\mu\bar P^\ell)\bar P)\longrightarrow0
 \qquad(\xi\to\infty).
\]
Each summand tends to zero by \eqref{eq:limitonestep}, since the limiting stages
preserve finite second moments. For $\mu,\nu\in\mathcal P_2$, the triangle inequality
and \eqref{eq:contract} give
\begin{align*}
 \W_2(\mu\bar P^n,\nu\bar P^n)
 &\le \W_2(\mu\bar P^n,\mu P^n)+\W_2(\nu P^n,\nu\bar P^n)\\
 &\qquad+28\e^{-nh/(8\kappa)}\W_2(\mu,\nu).
\end{align*}
Letting $\xi\to\infty$ yields the contraction bound for $\bar P^n$. For sufficiently large $n$,
$28\e^{-nh/(8\kappa)}<1$, so the fixed-point argument after
\eqref{eq:gridcontract} gives an invariant law in $\mathcal P_2$.
The limiting transition from $(x,v,z)$ is the product of
$\bar P_h((x,v),\cdot)$ and $\mathcal N(0,I_d/L)$, since the final Gaussian stage refreshes
$z$ independently and no slow update uses $z$. The invariant law is therefore
$\Pi_h$. For every bounded Lipschitz $f$, the contraction gives
$\bar P^n f(y)\to\int_{\R^{3d}} f\,\mathrm{d}\Pi_h$ for every $y$.
Integrating over any invariant probability for $\bar P$ and applying the
dominated convergence theorem proves uniqueness, also for the marginal kernel
$\bar P_h$.

Taking $\xi\to\infty$ at fixed $n$ in \eqref{eq:bias} with $\mu=\pi$ and the first-order
prefactor in W gives $\W_2(\pi\bar P^n,\pi)\le2.1\cdot10^4\kappa Dh$. Letting $n\to\infty$ and using the
bound for $\W_2(\pi,\delta_{y_*})$ in the proof of Corollary~\ref{th:cost} yields
\[
 M_{\Pi_h}=\W_2(\Pi_h,\delta_{y_*})
 \le\W_2(\Pi_h,\pi)+\W_2(\pi,\delta_{y_*})\le M_h .
\]
For $d_1=\W_2(\Pi_h P,\Pi_h\bar P)=\W_2(\Pi_h P,\Pi_h)$,
Lemma~\ref{th:transfer} and \eqref{eq:contract} in W give
\[
 \sup_{n\ge0}\W_2(\Pi_hP^n,\Pi_h)
 \le\frac{28\,d_1}{1-\e^{-h/(8\kappa)}}\le 28(8+10^{-3})\frac{\kappa}{h}\,d_1 .
\]
For the second inequality we used $(1-\e^{-x})^{-1}\le1+1/x$ for $x>0$ and
$h/\kappa\le10^{-3}$. Substituting \eqref{eq:limitonestep} with $\nu=\Pi_h$ gives the bound
in \eqref{eq:limitbound} for all $n$, since $28(8+10^{-3})\cdot550<1.25\cdot10^5$.
Taking $n\to\infty$ proves \eqref{eq:limitbound}. Its prefactor is bounded for
$h\in[\eta,h_*]$ at fixed $L,\kappa$, and a $1$-Lipschitz projection preserves
the bound.
\end{proof}

\begin{remark}[Small-step comparison with the limiting invariant law]\label{rem:limit-small-h}
The bound \eqref{eq:limitbound} controls the white-noise limit at a fixed admissible step
$\tilde h>0$. In the complementary small-step regime, passing to $\tilde\xi\to\infty$ at
fixed $n$ in \eqref{eq:bias} with $\tilde\mu=\tilde\pi$ and then letting $n\to\infty$ gives
$\W_2(p_\#\tilde\Pi_{\tilde h},p_\#\tilde\pi)\le C_b\tilde\kappa\tilde B_j\tilde h^j$
for every exponent $j$ and projection $p$ admissible in W, with $C_b$ as in
Theorem~\ref{th:bias}. Combining this with the invariant
bound of Theorem~\ref{th:bias} via the triangle inequality yields
\[
 \W_2(p_\#\tilde\pi_{\tilde h,\tilde\xi},p_\#\tilde\Pi_{\tilde h})
 \le \W_2(p_\#\tilde\pi_{\tilde h,\tilde\xi},p_\#\tilde\pi)
     +\W_2(p_\#\tilde\pi,p_\#\tilde\Pi_{\tilde h})
 \le 2C_b\tilde\kappa\tilde B_j\tilde h^j .
\]
\end{remark}

\section{Sharp Stability and Bias Analysis for Gaussian Targets}\label{sec:gaussian}
Throughout this section we work in the normalized coordinates and parameters
$(L,\kappa,h,\gamma,\xi)$ of \eqref{eq:sde}.

\subsection{Exact stability tests}
Theorem~\ref{th:param} gives sufficient step restrictions for the full class of
potentials. For a quadratic potential $U(x)=x^\top H_0x/2$, the linear update gives
an exact stability test. In an eigenmode of $H_0/L$ with eigenvalue $\lambda$, the target
covariance is $\Sigma=L^{-1}\diag(\lambda^{-1},1,1)$ and the numerical step is a linear
Gaussian recursion. Its drift matrix determines stability and asymptotic contraction.
The innovation covariance is also needed to determine stationary bias.

\begin{proposition}\label{th:gaussian}
Fix an observation phase and form its drift matrix $J$ by composing the stages in
chronological order with $Q=\lambda$.
\begin{enumerate}
\renewcommand{\labelenumi}{(\roman{enumi})}
\item \emph{Gaussian recursion.}
Let $\mathcal I$ be the stochastic stage indices in a period, and let $D_i$
be the product of the matrices strictly after stage $i$. The update is
\[
 Y'=JY+\zeta,\qquad \zeta\sim \mathcal N(0,C),\qquad
 C=\sum_{i\in\mathcal I}D_i C_iD_i^\top .
\]
The stage covariance $C_i$ is given by \eqref{eq:ou} (embedded with zero position row and column),
by \eqref{eq:covU}, or by $\sigma^2h e_z e_z^\top$ for EM.

\item \emph{Stability and contraction.}
Define
\begin{equation}
 b=-\tr J,\quad c=\frac12[(\tr J)^2-\tr(J^2)],\quad d_0=-\det J,\qquad
 p(z)=z^3+bz^2+cz+d_0 .\label{eq:poly}
\end{equation}
Strict stability, $\rho(J)<1$, is equivalent to
\begin{equation}
 |d_0|<1,\quad |c-d_0 b|<1-d_0^2,\quad
 1+b+c+d_0>0,\qquad 1-b+c-d_0>0 .\label{eq:jury}
\end{equation}
The exact asymptotic $\W_2$ contraction factor per step is $\max_{p(z)=0}|z|$. For a multidimensional quadratic
one takes the maximum over the actual modes.

\item \emph{Stationary covariance.}
If $\rho(J)<1$, the stationary covariance in the chosen phase is
\begin{equation}
 \operatorname{vec}\Sigma_h=(I_9-J\otimes J)^{-1}\operatorname{vec}C .
 \label{eq:gausscov}
\end{equation}
Here $\operatorname{vec}$ stacks columns. For the stationary covariance at the
original grid times, use $J$ and $C$ from the original grid phase.
\end{enumerate}
\end{proposition}

\begin{proof}
Let $\zeta_i\sim \mathcal N(0,C_i)$ be the independent stage innovations from
\eqref{eq:ou} and \eqref{eq:covU}, or the single EM innovation. Composing the
affine stages gives
\[
 Y'=JY+\sum_{i\in\mathcal I}D_i\zeta_i,\qquad
 \E\left[\left(\sum_{i\in\mathcal I}D_i\zeta_i\right)
         \left(\sum_{j\in\mathcal I}D_j\zeta_j\right)^\top\right]
 =\sum_{i\in\mathcal I}D_i C_iD_i^\top .
\]
The $z^2$ and $z$ coefficients of $\det(zI_3-J)$ are $-\tr J$ and
$\sum_{1\le i<j\le3}(J_{ii}J_{jj}-J_{ij}J_{ji})
=\frac12[(\tr J)^2-\tr(J^2)]$, respectively. Its constant coefficient is
$-\det J$, which gives \eqref{eq:poly}.

For a real monic polynomial $f$ of degree $k$, write $d_f=f(0)$ and
$f^*(z)=z^kf(1/z)$. Strict stability requires $|d_f|<1$ by the product of the
root moduli. If $|d_f|<1$, then on $|z|=1$,
\[
 |f^*(z)|=|f(z)|,\qquad
 |f(z)-d_f f^*(z)|\ge(1-|d_f|)|f(z)|.
\]
Hence $f$ and $(f-d_f f^*)/z$ have the same boundary zeros. If there are none,
Rouch\'e's theorem applied to $f$ and $f-d_f f^*$ shows that the latter has the
same number of roots inside the unit disk as $f$. Removing its root at zero
proves that $f$ is strictly stable exactly when $(f-d_f f^*)/z$ is strictly stable.
In particular, for $p$ from \eqref{eq:poly},
\[
 q(z)=\frac{p(z)-d_0p^*(z)}{z}
 =(1-d_0^2)z^2+(b-d_0c)z+(c-d_0b).
\]
For $q(z)=Az^2+Bz+D$ with $A>0$, apply the reduction to $q/A$.
When $|D|<A$, the reduced polynomial is proportional to
$(A+D)z+B$, so its root has modulus less than one exactly when $A+D>|B|$.
The last inequality is equivalent to $q(1)>0$ and $q(-1)>0$.
Using $q(1)=(1-d_0)p(1)$ and $q(-1)=-(1+d_0)p(-1)$ gives the sign
conditions at $z=\pm1$ in \eqref{eq:jury}, and $|D|<A$ gives its second condition.

After $n$ steps write
$Y_n=J^nY_0+\sum_{k=0}^{n-1}J^k\zeta_{n-k}$, where the $\zeta_j$ are
independent copies of the full innovation. Driving two chains with the same
innovations gives $\W_2(\mu P_h^n,\nu P_h^n)\le\|J^n\|\W_2(\mu,\nu)$.
For initial states $y,\tilde y$, any coupling $(Y_n,\tilde Y_n)$ of the two
output laws satisfies, by Jensen's inequality,
\[
 \E|Y_n-\tilde Y_n|^2\ge|\E Y_n-\E\tilde Y_n|^2
 =|J^n(y-\tilde y)|^2 .
\]
The synchronous coupling attains this bound. Taking the supremum over $y\ne\tilde y$
and applying Gelfand's formula gives
\[
 \operatorname{Lip}_{\W_2}(P_h^n)=\|J^n\|,\qquad
 \lim_{n\to\infty}\operatorname{Lip}_{\W_2}(P_h^n)^{1/n}=\rho(J).
\]
For several curvature modes, the drift matrix is orthogonally block diagonal
and its spectral radius is the maximum over the modal matrices.

If $\rho(J)<1$, the innovation sum converges in law to the centered Gaussian with
covariance
\[
 \Sigma_h=\sum_{k=0}^{\infty}J^k C(J^\top)^k,\qquad
 J\Sigma_h J^\top+C=\Sigma_h .
\]
The second identity gives invariance. Since $J^ny\to0$ for every $y$, each
transition law $\delta_yP_h^n$ converges weakly to this Gaussian. Integrating
against an invariant probability on bounded continuous tests and using the
dominated convergence theorem gives uniqueness. Finally,
\[
 (I_9-J\otimes J)\operatorname{vec}\Sigma_h=\operatorname{vec}C,
 \qquad \rho(J\otimes J)=\rho(J)^2<1,
\]
which proves \eqref{eq:gausscov}.
\end{proof}

For the one-force periods, \eqref{eq:poly} can be evaluated using the rank-one representation
\begin{equation}\label{eq:rankupdate}
 J=J_0-h\lambda u\ell^\top,\qquad J_0=\begin{pmatrix}1&d^\top\\0&R\end{pmatrix}.
\end{equation}
Their characteristic polynomial is
\begin{equation}
 (z-1)\det(zI_2-R)+h\lambda\,\ell^\top\operatorname{adj}(zI_3-J_0)u .\label{eq:rankpoly}
\end{equation}
More explicitly, write $\ell^\top=(1,l^\top)$, $u=(u_x,u_w^\top)^\top$, $P=zI_2-R$, and let $d^\top$ denote the
upper-right block of $J_0$. The rank-one term divided by $h\lambda$ is
\[
 u_x\det P+[d^\top+(z-1)l^\top]\operatorname{adj}(P)u_w .
\]
With $R=R_h$ and $d_h$ from \eqref{eq:free}, the rows and columns are
\[
\begin{array}{@{}lccc@{}}
 \toprule
 \text{Period} & d^\top & l^\top & u^\top\\
 \midrule
 \text{BAOAB (cut)} & he_1^\top &(h/2)e_1^\top &(h/2,(Re_1)^\top)\\
 \text{OBABO (cut)} & he_1^\top &he_1^\top &(0,(e_1+Re_1)^\top/2)\\
 \text{BUB (cut)} & d_h^\top &0 &(E_he_v)^\top\\
 \text{UBU (cut)} & d_h^\top &d_h^\top &(0,e_1^\top)\\
 \bottomrule
\end{array}
\]
Indeed $\ell^\top$ transports the initial state to the force position with all forces deleted, while $u$
transports a unit impulse forward from its evaluation site. The determinant identity \eqref{eq:rankpoly} follows
by multilinearity in the columns, also for singular $P$. Cyclic products have the same polynomial by
$\det(I-AB)=\det(I-BA)$. Innovation covariances and stationary covariances use the original observation phase.
With $B_t=I-t\lambda e_v e_x^\top$ and $C_t$ from \eqref{eq:covU}, the innovation covariances are
\begin{align*}
 C^{\rm BUB} &= B_{h/2} C_h B_{h/2}^\top,\\
 C^{\rm UBU} &= C_{h/2}+E_{h/2}B_h C_{h/2}B_h^\top E_{h/2}^\top .
\end{align*}
Together with \eqref{eq:gausscov}, these formulas give the exact stationary
covariance at every strictly stable step.

For EM the rank-one representation uses $R=I+hK$, $d^\top=he_1^\top$, $u=e_v$ and $\ell=e_x$.
For each of the four exact splittings, $\det J=\delta=\e^{-\xi h}$ is independent of $\lambda$,
so \eqref{eq:jury} yields an explicit affine curvature cutoff at any prescribed $h>0$. Write $b=b_0+\lambda b_1$ and $c=c_0+\lambda c_1$ from
\eqref{eq:rankpoly}. At $\lambda=0$ one has $b_0=-1-\tr R$ and $c_0=\tr R+\delta$. The test at $z=1$ is
$\lambda(b_1+c_1)>0$. The other three tests are $A_i+\lambda B_i>0$, where
\[
 (A_i,B_i)\in\left\{
 \left(2\det(I+R),c_1-b_1\right),\
 \left((1-\delta)(1+\delta\pm\tr R),\ \pm(c_1+\delta b_1)\right)
 \right\}.
\]
Both signs are taken with their respective partners. All $A_i>0$ since $\rho(R)<1$. Consequently the admissible
positive curvatures form the empty set if $b_1+c_1\le0$, and otherwise the interval
\[
 0<\lambda<\min_{i:\, B_i<0} A_i/|B_i|,
 \qquad \min\varnothing=+\infty .
\]
Since \eqref{eq:rankpoly} is affine in $\lambda$, the characteristic polynomials
at $\lambda=0$ and $\lambda=1$ determine this cutoff.

\subsection{Verlet stability and stationary bias}
On a harmonic oscillator, the drift matrices of BAOAB and OBABO have the same
characteristic polynomial and hence the same stability interval. The two schemes have
different stationary position variances at the original observation times.
\begin{theorem}\label{th:verlet}
For all $\gamma,\xi>0$, BAOAB and OBABO are strictly stable exactly when $0<h^2\lambda<4$. With
$u=1-h^2\lambda/2$, $R=R_h$, $\delta=\det R$, their common characteristic polynomial is
\[
 z^3-[u(1+R_{11})+R_{22}]z^2+
 [R_{11}+u(R_{22}+\delta)]z-\delta .
\]
For $0<h^2\lambda<4$, write $k=1-h^2\lambda/4$. The respective invariant covariances are
\begin{equation}
 L\Sigma_h^{\rm BAOAB}=\diag(\lambda^{-1},k,1),\qquad
 L\Sigma_h^{\rm OBABO}=\diag((\lambda k)^{-1},1,1).
 \label{eq:verletcov}
\end{equation}
\end{theorem}

\begin{proof}
In a single mode, the drift and kick on $(x,v)$ have matrices
$A_t^{(2)}=\begin{psmallmatrix}1&t\\0&1\end{psmallmatrix}$ and
$B_t^{(2)}=\begin{psmallmatrix}1&0\\-t\lambda&1\end{psmallmatrix}$.
Cutting the period at the full thermostat gives the Hamiltonian factors
$A_{h/2}^{(2)}B_h^{(2)}A_{h/2}^{(2)}$ for BAOAB and
$B_{h/2}^{(2)}A_h^{(2)}B_{h/2}^{(2)}$ for OBABO. Multiplying these matrices gives
\begin{equation}\label{eq:verletfactor}
 V=\begin{pmatrix}u&b\\-c&u\end{pmatrix},\qquad
 (b,c)=
 \begin{cases}
 (hk,h\lambda) & \text{for BAOAB},\\
 (h,h\lambda k) & \text{for OBABO},
 \end{cases}
 \qquad bc=1-u^2 .
\end{equation}
Let $\widetilde V=\diag(V,1)$. The cut-period matrix is
\[
 J_{\rm cut}=\diag(1,R)\widetilde V
 =\begin{pmatrix}
 u&b&0\\ -cR_{11}&uR_{11}&R_{12}\\ -cR_{21}&uR_{21}&R_{22}
 \end{pmatrix}.
\]
The determinant is invariant under the cyclic permutation from the original
grid phase. Expansion along the first row and $bc=1-u^2$ in \eqref{eq:verletfactor} give
\begin{align}
 p(z)&=(z-u)\left[z^2-z(uR_{11}+R_{22})+u\delta\right]
       +bc(zR_{11}-\delta)\notag\\
 &=z^3-[u(1+R_{11})+R_{22}]z^2+
 [R_{11}+u(R_{22}+\delta)]z-\delta . \label{eq:verletpoly}
\end{align}

For $0<h^2\lambda<4$, let $M=\diag(c/b,1,1)$. Equation \eqref{eq:verletfactor}
gives $\widetilde V^\top M\widetilde V=M$. Thus, writing
$|y|_M^2=y^*My$ for complex $y$ and $\hat w=(\widetilde V y)_w$,
\[
 |y|_M^2-|J_{\rm cut}y|_M^2=\hat w^*(I_2-R^\top R)\hat w\ge0 .
\]
The inequality is strict for $\hat w\ne0$ because $\|R_h\|<1$.
If $J_{\rm cut}y=\mu y$ with $|\mu|=1$, the equality forces $\hat w=0$ and
$(J_{\rm cut}y)_w=R\hat w=0$, so $y=(x,0,0)^\top$. Then
$0=(\widetilde V y)_v=-cx$ and hence $y=0$. This excludes eigenvalues of modulus
one, so $\rho(J_{\rm cut})<1$.
At $h^2\lambda=4$, equation \eqref{eq:verletpoly} yields
$p(z)=(z+1)\det(zI_2-R\diag(-1,1))$, with the two remaining roots
of modulus at most $\|R\|<1$. For $h^2\lambda>4$,
\[
 p(-1)=-(1+u)\det(I_2+R)>0,\qquad \lim_{z\to-\infty}p(z)=-\infty .
\]
Here $u<-1$, and $\det(I_2+sR)$ stays positive from $s=0$ to $s=1$
because $\|R\|<1$. Therefore $p$ has a real root less than $-1$ in this case.

To verify \eqref{eq:verletcov}, multiply covariances by $L$ and work at the
original grid times. For OBABO and $k>0$, \eqref{eq:ou} shows that each
thermostat half-step preserves $\diag(b/c,1,1)$, since its $(v,z)$ block is
$I_2$ and independent of $x$. The middle Hamiltonian stage preserves this
covariance because $V\diag(b/c,1)V^\top=\diag(b/c,1)$ by \eqref{eq:verletfactor},
and $b/c=1/(\lambda k)$.
For BAOAB the opening kick and drift transform the $(x,v)$ block as follows,
where $S\mapsto MS M^\top$ for each stage matrix $M$:
\[
 \diag(\lambda^{-1},k)
 \xrightarrow{B_{h/2}^{(2)}}
 \begin{pmatrix}\lambda^{-1}&-h/2\\-h/2&1\end{pmatrix}
 \xrightarrow{A_{h/2}^{(2)}}\diag(k/\lambda,1).
\]
The full thermostat preserves the resulting product covariance
$\diag(k/\lambda,1,1)$ by \eqref{eq:ou}. The closing drift and kick give
\[
 \diag(k/\lambda,1)\xrightarrow{A_{h/2}^{(2)}}
 \begin{pmatrix}\lambda^{-1}&h/2\\h/2&1\end{pmatrix}
 \xrightarrow{B_{h/2}^{(2)}}\diag(\lambda^{-1},k).
\]
Proposition~\ref{th:gaussian} gives uniqueness for $k>0$. The BAOAB
covariance calculation also holds at $k=0$ and gives an invariant Gaussian
supported on $v=0$.
\end{proof}

For positive definite covariances $C,D$, define
\[
 P=D^{-1/2}(D^{1/2}CD^{1/2})^{1/2}D^{-1/2}.
\]
If $X\sim \mathcal N(0,D)$, then $PX$ has covariance $C$. For any coupling $(X,Y)$,
\[
 2\E[X^\top Y]\le \E[X^\top PX+Y^\top P^{-1}Y],
\]
since $|P^{1/2}X-P^{-1/2}Y|^2\ge0$. Equality holds for $Y=PX$, giving
\[
 \W_2^2\!\left(\mathcal N(0,C),\mathcal N(0,D)\right)
 =\tr((P-I)D(P-I))
 =\tr\!\left(C+D-2(D^{1/2}CD^{1/2})^{1/2}\right).
\] Applied mode by mode to \eqref{eq:verletcov}, this gives squared full-state biases
\begin{equation}
 L^{-1}\sum_{i=1}^d(1-\sqrt{k_i})^2,\qquad
 L^{-1}\sum_{i=1}^d\lambda_i^{-1}(k_i^{-1/2}-1)^2,\qquad k_i=1-h^2\lambda_i/4 .
 \label{eq:exactbias}
\end{equation}
The first position bias is zero, the second equals the full bias. For $\lambda_i=1$ the respective full biases
are both asymptotic to $D h^2/8$ by differentiation at $h=0$. These coefficients are independent of both
thermostat parameters. The harmonic configurational exactness of gle-BAOAB was proved in \cite[Theorem 3.4]{LS}.
For OBABO with $L=\lambda=1$, \cite[Remark 3.5]{LS} reports the position variance
$1-h^2/4$. The invariant quadratic form of velocity Verlet gives the reciprocal in
\eqref{eq:verletcov}.

For BUB and UBU, keep $\gamma,\xi$ fixed first. The leading covariance error is of order
$h^2$, and its $(x,z)$ entry is proportional to $\gamma$. When $\gamma$ grows and the
step is comparable to the memory time, this covariance entry gives a lower bound on the
full-state error.
\begin{theorem}\label{th:obstruction}
The following statements hold for BUB and UBU.
\begin{enumerate}
\renewcommand{\labelenumi}{(\roman{enumi})}
\item \emph{Fixed-parameter covariance expansion.}
For fixed $\gamma,\xi,\lambda>0$, the single-mode covariance in \eqref{eq:gausscov}
satisfies
\begin{equation}
 \begin{gathered}
  L(\Sigma_h-\Sigma)=h^2D_2+\OO(h^3),\\
  D_2^{B}=\begin{pmatrix}1/12&0&-\gamma/12\\0&-\lambda/6&0\\-\gamma/12&0&0\end{pmatrix},\qquad
  D_2^{U}=\begin{pmatrix}-1/6&0&\gamma/24\\0&\lambda/12&0\\\gamma/24&0&0\end{pmatrix},
 \end{gathered}
 \label{eq:covexp}
\end{equation}
where $D_2$ is $D_2^{B}$ for BUB and $D_2^{U}$ for UBU.

\item \emph{Sharp full-state order in the short-memory limit.}
Let $U$ be any fixed positive definite quadratic potential on $\R^d$, with
$mI\preceq\nabla^2 U\preceq LI$. In the unscaled parameters and coordinates of \eqref{eq:sde},
fix $a=\gamma^2/\xi\ge4$, write $\pi_{h,\xi}$ for the stationary law of the scheme, and let
$h\downarrow0$ with $h\xi\to b\in(0,\infty)$. For each scheme there exist
$0<c<C<\infty$ such that, along this limit,
\[
 c h^{3/2}\le\W_2(\pi_{h,\xi},\pi)\le C h^{3/2}
\]
for all sufficiently small $h$. The constants may depend on $U,L,a,b$.

\item \emph{Sharp second-order bounds.}
The second-order bounds in Theorem~\ref{th:bias} are sharp for the
projections onto $(x,v)$ and $x$ and, at fixed thermostat parameters, for the full state.
\end{enumerate}
\end{theorem}
\begin{proof}
Lemma~\ref{lem:cov-expansion} in Appendix~\ref{app:sharp} proves the fixed-parameter
covariance expansion \eqref{eq:covexp}.
For (ii), at fixed $a\ge4$ the steps eventually lie in W; applying \eqref{eq:bias} via
\eqref{eq:errorunits} and inverting $\Phi_a(x,v,z)=(x,4v/a,4z/a)$ gives the upper bound.
Lemma~\ref{lem:joint-lower} in Appendix~\ref{app:sharp} computes a nonzero limiting
$(x,z)$ covariance error \eqref{eq:boundarycoef} in every curvature mode, and orthogonal
projection onto any one mode gives the full-state lower bound.
For (iii), the absolute difference in the fixed-parameter position standard
deviations for either method is $h^2|(D_2)_{11}|\sqrt{\lambda/L}/2+\OO(h^3)$ by \eqref{eq:covexp}.
This gives a lower bound for all projections retaining the position, including any fixed
member of W. For the full bias let $(a_1,a_2,a_3)=(\lambda^{-1},1,1)$. In a single mode,
\begin{equation}
 \lim_{h\downarrow0}\frac{L}{h^4}\W_2^2(\pi_h,\pi)
 =\frac12\sum_{i=1}^3\sum_{j=1}^3\frac{(D_2)_{ij}^2}{a_i+a_j}.
 \label{eq:fullbures}
\end{equation}
For $A_0=L\Sigma$, let $P$ be the optimal Gaussian transport above from $A_0$ to
$L\Sigma_h$. Then $P\to I$ as $h\downarrow0$, and
\[
 PA_0P=L\Sigma_h,\qquad L\W_2^2(\pi_h,\pi)=\tr((P-I)A_0(P-I)).
\]
The linearization of the congruence at $I$ is the invertible map
$G\mapsto GA_0+A_0G$ on symmetric matrices. The inverse function theorem gives
\[
 P=I+h^2G+\OO(h^3),\qquad G_{ij}=\frac{(D_2)_{ij}}{a_i+a_j}.
\]
Symmetrizing the sum for $\tr(GA_0G)$ proves \eqref{eq:fullbures}.
\end{proof}

\begin{remark}[Mechanism of the $h^{3/2}$ full-state obstruction]\label{rem:obstruction}
In BUB and UBU, the force kick couples directly into the free-flow kernel $k_z(t)$ in
\eqref{eq:kernels} (Appendix~\ref{app:quad}), whose fast component $\theta\e^{-st}/(1-\theta^2)$
decays on the memory scale $1/s\asymp 1/\xi$. When $h\xi\to b\in(0,\infty)$, the trapezoidal or
midpoint quadrature of this fast mode leaves an $(x,z)$ covariance error of order
$\theta h\asymp h^{3/2}$ in \eqref{eq:boundarycoef} (Appendix~\ref{app:sharp}), producing the
sharp $h^{3/2}$ full-state order. In the $(x,v)$ marginal, feedback from $z$ into $(x,v)$
carries a second factor of $\theta$ (Lemma~\ref{lem:fast-filter}), restoring order
$\theta^2 h\asymp h^2$. In BAOAB and OBABO, the Hamiltonian Verlet step is decoupled from the
exact thermostat $\mathsf O_t$, which preserves $\mathcal N(0,L^{-1}I_{2d})$ independently of
$x$, so the full-state error stays $\OO(h^2)$ uniformly in $\xi$.
\end{remark}

\subsection{Spectral convergence rates}
We return to the rate in Table~\ref{tab:contraction}. For a fixed thermostat, the slow
harmonic mode bounds the rate achievable on the full class of targets.
\begin{proposition}\label{th:rate}
The continuous roots satisfy
\begin{equation}\label{eq:driftpoly}
 p_\lambda(s_0)=s_0^3+\xi s_0^2+(\gamma^2+\lambda)s_0+\xi\lambda=0 .
\end{equation}
For fixed positive thermostat parameters, the root near zero is
$-(\xi/\gamma^2)\lambda+\OO(\lambda^2)$. For every scheme in the upper block of Table~\ref{tab:contraction}, any fixed
$\gamma,\xi>0$ and sufficiently small fixed $h>0$, the corresponding discrete root near one
has the expansion as $\lambda\downarrow0$
\[
 1-h\left(\frac{\xi}{\gamma^2}+\OO(h)\right)\lambda+\OO_h(\lambda^2).
\]
On a quadratic target with normalized curvatures $\lambda_k\in[1/\kappa,1]$ ($1\le k\le d$)
and continuous roots $s_{k,1},s_{k,2},s_{k,3}$ in mode $\lambda_k$, EM is strictly stable precisely when
\[
 0<h<\min_{1\le k\le d}\,\min_{1\le j\le 3}\frac{-2\,\mathrm{Re}\;s_{k,j}}{|s_{k,j}|^2},
\]
which in particular requires $h<6/\xi$. For any fixed
$a=\gamma^2/\xi>0$ and $\kappa$, the maximal stable EM step is asymptotic to $2/\xi$
as $\xi\to\infty$.
\end{proposition}

\begin{proof}
By \eqref{eq:free} and the definition of $F_\lambda$,
\[
 \det(sI_3-F_\lambda)
 =\det\begin{pmatrix}s&-1&0\\\lambda&s&-\gamma\\0&\gamma&s+\xi\end{pmatrix}
 =s\left[s(s+\xi)+\gamma^2\right]+\lambda(s+\xi)=p_\lambda(s).
\]
The root $s_*(0)=0$ is simple since $\partial_s p_0(0)=\gamma^2$.
Differentiating $p_\lambda(s_*(\lambda))=0$ at $\lambda=0$ gives
$\gamma^2 s_*'(0)+\xi=0$, and hence
$s_*(\lambda)=-(\xi/\gamma^2)\lambda+\OO(\lambda^2)$.
For any eigenpair $F_\lambda y=sy$ with $y=(x,v,z)^\top\ne0$ and $\lambda>0$,
the matrix identity
\[
 F_\lambda^\top\diag(\lambda,1,1)+\diag(\lambda,1,1)F_\lambda
 =-2\xi e_z e_z^\top
\]
gives $2\mathrm{Re}\,s\,(\lambda|x|^2+|v|^2+|z|^2)=-2\xi|z|^2$.
Equality forces $z=0$, then $\gamma v=0$ from the third eigenvector
equation, and $\lambda x=0$ from the second. Hence $\mathrm{Re}\,s<0$.

In \eqref{eq:rankupdate} the eigenvalue $1$ of $J_0$ is simple, since
$\rho(R)<1$ for the splittings, and also for EM at sufficiently small $h$
since the roots of $s^2+\xi s+\gamma^2$ have negative real parts.
The right eigenvector is $e_x$ and the normalized left row is
$l_0^\top=(1,b^\top)$ with $b^\top=d^\top(I_2-R)^{-1}$ by \eqref{eq:shear}.
Write $J_\lambda v(\lambda)=z_*(\lambda)v(\lambda)$ for the smooth eigenpair
near $(1,e_x)$, normalized by $l_0^\top v(\lambda)=1$. Differentiating
this identity and using \eqref{eq:rankupdate} gives
\[
 z_*'(0)=l_0^\top\left.J_\lambda'\right|_{\lambda=0} e_x
        =-h(1,b^\top)u ,
\]
because $\ell^\top e_x=1$. The rows and columns following \eqref{eq:rankpoly}
and their EM counterparts have
$R=I_2+hK+\OO(h^2)$, $d^\top=he_1^\top+\OO(h^2)$ and
$u=e_v+\OO(h)$ at fixed $\gamma,\xi$. Thus
\[
 (1,b^\top)u=-e_1^\top K^{-1}e_1+\OO(h)=\frac{\xi}{\gamma^2}+\OO(h),
\]
where the last equality uses $K$ from \eqref{eq:free}. Taylor expansion at
$\lambda=0$ gives the discrete root in the statement. The other two roots
stay inside the disk near $\lambda=0$, so at fixed parameters this root
determines the gap of order $\kappa^{-1}$ at $\lambda=1/\kappa$.

For EM the eigenvalues are $1+hs_{k,j}$ and for $h>0$,
\[
 |1+hs_{k,j}|^2-1
 =h\left(2\mathrm{Re}\,s_{k,j}+h|s_{k,j}|^2\right).
\]
Taking the minimum of the resulting step thresholds gives the exact stability
condition. Since $\sum_{j=1}^3\mathrm{Re}\,s_{k,j}=-\xi$ for every mode,
some root has $\mathrm{Re}\,s_{k,j}\le-\xi/3$. For this root,
$-2\mathrm{Re}\,s_{k,j}/|s_{k,j}|^2\le 2/(-\mathrm{Re}\,s_{k,j})\le6/\xi$.

To obtain the asymptotic step threshold at fixed $a=\gamma^2/\xi$, set
$\varepsilon=1/\xi$ and use \eqref{eq:driftpoly} to write
\[
 \xi^{-3}p_\lambda(\xi z)=z^3+z^2+a\varepsilon z
                         +\lambda\varepsilon^2(z+1).
\]
At $\varepsilon=0$, the root $z=-1$ is simple, with derivative of the polynomial
in $z$ equal to one. Its continuation has derivative $a$ with respect to
$\varepsilon$ at zero. By the implicit function theorem on the compact
interval $\lambda\in[1/\kappa,1]$, the corresponding real root of
$p_\lambda$ is $s_{\mathrm f}=-\xi+a+\OO(\xi^{-1})$, uniformly in $\lambda$.
The other two roots $s_1,s_2$ satisfy
\[
 s_1+s_2=-\xi-s_{\mathrm f}=-a+\OO(\xi^{-1}),\qquad
 s_1s_2=-\frac{\xi\lambda}{s_{\mathrm f}}=\lambda+\OO(\xi^{-1}).
\]
In particular they have uniformly bounded moduli. If they are a conjugate
pair, their real parts tend uniformly to $-a/2$. If they are real, their
product is at least $1/(2\kappa)$ for large $\xi$, and their negative sum
has bounded modulus, so both are bounded away from zero.
Their EM step thresholds therefore have a uniform positive lower bound.
The fast root has threshold $2/|s_{\mathrm f}|\sim2/\xi$ uniformly in the
curvature interval and hence determines the maximal stable step.
\end{proof}

Brigati, L\"orler and Wang~\cite{BLW} showed that generalized Langevin dynamics is a
second-order lift of overdamped Langevin dynamics and illustrated square-root
acceleration in a continuous-time Gaussian example. At fixed thermostat parameters,
Proposition~\ref{th:rate} restricts the spectral gap on quadratic targets to order
$\kappa^{-1}$. The following proposition fixes the memory decay rate $\xi$ and takes
$\gamma\asymp\kappa^{-1/4}$. It gives a decay exponent proportional to $\kappa^{-1/2}$
per unit of normalized time for the diffusion and the BAOAB and OBABO splittings,
uniformly over the normalized curvature interval.
\begin{proposition}\label{th:acc}
Fix compact intervals $I_\xi,I_g\subset(0,\infty)$ and take $\xi\in I_\xi$ and
$\gamma^2\kappa^{1/2}\in I_g$. There exist $c,h_0>0$, depending only on $I_\xi,I_g$,
such that every mode $\lambda\in[\kappa^{-1},1]$ satisfies
\[
 \max_{s_j\in\operatorname{spec}(F_\lambda)}\mathrm{Re}\;s_j\le-c\kappa^{-1/2},\qquad
 \rho(J_\lambda)\le\e^{-ch\kappa^{-1/2}}\qquad (0<h\le h_0)
\]
for BAOAB and OBABO in the discrete estimate.
\end{proposition}

\begin{proof}
Let $\varepsilon=\kappa^{-1/2}$, $u=\gamma^2$, $g_-=\min I_g$, and $g_+=\max I_g$, so
$g_-\varepsilon\le u\le g_+\varepsilon$ and $\varepsilon^2\le\lambda\le1$.
For either splitting the drift and kick matrices and $R_h$ in \eqref{eq:free}
give $J_\lambda=I_3+hF_\lambda+\OO(h^2)$ by multiplication to first order in $h$.
Set
\begin{equation}\label{eq:cayleypoly}
 q_h(y)=\frac{\det\!\left(y(I_3+J_\lambda)/2-(J_\lambda-I_3)/h\right)}
               {\det((I_3+J_\lambda)/2)}
       =y^3+By^2+Cy+D .
\end{equation}
At $h=0$ extend $q_h$ by $p_\lambda$ in \eqref{eq:driftpoly}.
The denominator tends to one uniformly on
$\xi\in I_\xi$, $0\le\lambda\le1$, $0\le u\le g_+$.
Writing $S=\diag(1,1,-1)$, conjugation gives
$J_\lambda(h,-\gamma,\xi)=S J_\lambda(h,\gamma,\xi) S$ because it changes
the sign of the coupling in $K$ and leaves the drift and kick unchanged.
Thus the analytic entries in the determinant in \eqref{eq:cayleypoly} yield
coefficients analytic in $\gamma^2$ near zero and smooth in
$(h,\lambda,u,\xi)$ on this parameter set for small $h$.
At $h=0$, the coefficients are $(B,C,D)=(\xi,\lambda+u,\xi\lambda)$.

For $h>0$ the roots of \eqref{eq:cayleypoly} are
$y=\frac2h(z-1)/(z+1)$ with $z\in\operatorname{spec}(J_\lambda)$.
The neutral position mode at $\lambda=0$ gives $D(h,0,u,\xi)=0$.
If $u=0$, the Verlet matrix on $(x,v)$ has determinant one, so its reciprocal
eigenvalues transform into a pair $y_1,-y_1$. Thus $q_h(y)$ factors as
$(y+B)(y^2-y_1^2)$ and $(BC-D)(h,\lambda,0,\xi)=0$. If also $\lambda=0$,
the two Verlet eigenvalues are both one and hence $C(h,0,0,\xi)=0$.
All three identities hold at $h=0$ by \eqref{eq:driftpoly}. In particular,
\begin{align*}
 D(h,\lambda,u,\xi)&=\int_0^\lambda\partial_\lambda D(h,r,u,\xi)\,\mathrm{d}r,\\
 C(h,\lambda,u,\xi)&=\int_0^\lambda\partial_\lambda C(h,r,u,\xi)\,\mathrm{d}r
                  +\int_0^u\partial_u C(h,0,s,\xi)\,\mathrm{d}s,\\
 (BC-D)(h,\lambda,u,\xi)&=\int_0^u\partial_u(BC-D)(h,\lambda,s,\xi)\,\mathrm{d}s .
\end{align*}
At $h=0$, the four derivatives in these integrals are $\xi,1,1,\xi$,
respectively. By continuity on the compact parameter set, there exist
$c_1,C_1>0$ depending only on $I_\xi,I_g$ such that for all sufficiently small
$h\ge0$,
\begin{align}
 c_1\le B\le C_1,\qquad
 c_1(\lambda+u)\le C\le C_1(\lambda+u),\qquad
 c_1\lambda\le D\le C_1\lambda,\qquad
 c_1u\le BC-D\le C_1u . \label{eq:cayleycoeff}
\end{align}

For $\eta=\delta\varepsilon$, write
$q_h(w-\eta)=w^3+B_\eta w^2+C_\eta w+D_\eta$. Expanding gives
\begin{align*}
 B_\eta&=B-3\eta,\qquad C_\eta=C-2B\eta+3\eta^2,\\
 D_\eta&=D-C\eta+B\eta^2-\eta^3,\\
 B_\eta C_\eta-D_\eta&=BC-D-2\eta(B^2+C)+8B\eta^2-8\eta^3.
\end{align*}
Equations \eqref{eq:cayleycoeff} and $\varepsilon^2\le\lambda\le1$ give the lower bounds
\begin{align*}
 B_\eta &\ge c_1-3\delta,\\
 C_\eta &\ge (c_1g_- - 2C_1\delta)\varepsilon,\\
 D_\eta &\ge [c_1-C_1(1+g_+)\delta-\delta^3]\lambda,\\
 B_\eta C_\eta-D_\eta
 &\ge [c_1g_- -2\delta(C_1^2+C_1(1+g_+))-8\delta^3]\varepsilon .
\end{align*}
Here $\varepsilon(\lambda+u)\le(1+g_+)\lambda$ and $\varepsilon^3\le\lambda$.
Choose $\delta>0$ depending only on $I_\xi,I_g$ so that all four lower bounds
are positive. The positive coefficients exclude real roots $w\ge0$.
If two roots are $w=\alpha\pm\mathrm{i}\beta$ with $\beta\ne0$ and the third
is $-\ell<0$, comparison of coefficients gives
$B_\eta C_\eta-D_\eta=-2\alpha[(\ell-\alpha)^2+\beta^2]$.
Its positivity implies $\alpha<0$. In both cases every root of
\eqref{eq:cayleypoly} satisfies $\mathrm{Re}\,y<-\delta\varepsilon$.

For $h=0$, this is the required bound on the continuous roots.
The coefficients in \eqref{eq:cayleycoeff} are uniformly bounded for small $h$,
and the root equation gives $|y|\le1+\max\{|B|,|C|,|D|\}$. Decreasing $h_0$
if necessary ensures $|1-hy/2|\le2$. For $h>0$, the inverse transformation
$z=(1+hy/2)/(1-hy/2)$ therefore gives
\[
 |z|^2=1+\frac{2h\,\mathrm{Re}\,y}{|1-hy/2|^2}
 \le1-\frac12\delta h\varepsilon\le\e^{-\delta h\varepsilon/2}.
\]
Taking $c=\delta/4$ proves both spectral bounds.
\end{proof}

\section{Numerical Experiments}\label{sec:numerical}
The Gaussian experiment tests the short-memory bias orders of BUB and UBU
for the full state and the $(X,V)$ marginal. The Bayesian
logistic regression experiments compare predictive performance at small gradient budgets
using parameters selected by validation. The selected third-order configurations have
normalized effective friction $a$ between approximately $0.25$ and $1.00$. The sufficient
parameter range in Theorems~\ref{th:param} and~\ref{th:bias} starts at $a=4$.

\subsection{Stationary bias in the short-memory regime}
\begin{figure}[!htb]
 \centering
 \includegraphics[width=\linewidth]{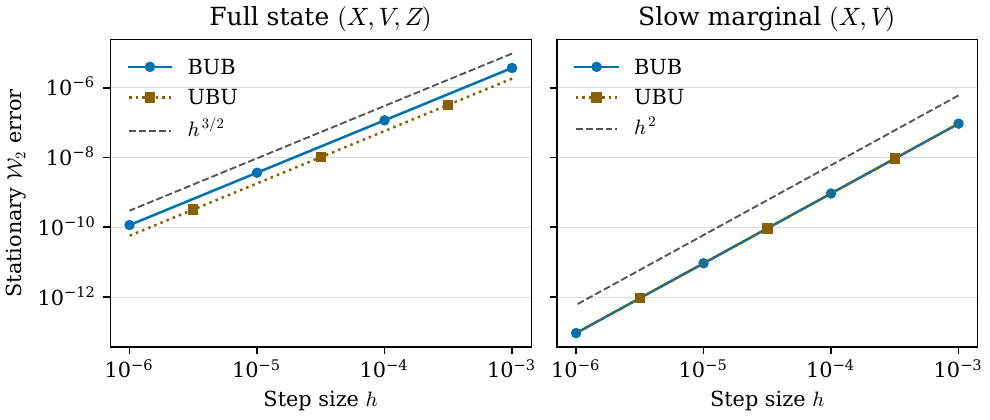}
 \caption{Stationary Wasserstein error for BUB and UBU on a one-dimensional
 standard Gaussian, with $\gamma^2/\xi=4$ and $h\xi=1$. The dashed lines are
 reference slopes. The two marginal error curves nearly coincide at this scale.}
 \label{fig:gaussian-short-memory-bias}
\end{figure}

We use the one-dimensional standard Gaussian target, so $U(x)=x^2/2$ and
$m=L=\lambda=1$. We take $\xi=1/h$ and $\gamma=2\sqrt{\xi}$, which fix the
effective friction at $4$ and the product $h\xi$ at $1$. The steps
$h=10^{-j/2}$ for $j\in\{6,\ldots,12\}$ lie in regime W of \eqref{eq:regimes}.
For BUB and UBU, we compute the original-grid stationary covariance $\Sigma_h$
from \eqref{eq:gausscov} and the covariance of the $(X,V)$ marginal from its
leading $2\times2$ block. The exact covariance in either case is the identity.
For an $r\times r$ numerical covariance $C$ with eigenvalues $\sigma_i(C)$,
the Gaussian transport formula gives
\[
 \W_2\left(\mathcal N(0,C),\mathcal N(0,I_r)\right)
 =\left[\sum_{i=1}^r\left(\sqrt{\sigma_i(C)}-1\right)^2\right]^{1/2}.
\]
In Figure~\ref{fig:gaussian-short-memory-bias} the full-state errors follow
the $h^{3/2}$ slope of Theorem~\ref{th:obstruction}, and the $(X,V)$ marginal
errors follow the $h^2$ slope of Theorem~\ref{th:bias}.

\FloatBarrier

\subsection{Bayesian logistic regression: setup and parameter selection}\label{sec:logistic}
The first experiment uses a two-parameter logistic model so that we can compute
posterior predictive probabilities by quadrature. We draw 800 independent covariates
$t_i\sim\operatorname{Unif}[-2,2]$, set $a_i=(1,t_i)^\top$, and draw independent
labels conditional on the covariates according to
\[
 \mathbb{P}(y_i=1\mid t_i)=S(-0.8+2.2t_i),\qquad S(t)=\frac{1}{1+\exp(-t)} .
\]
We use the first 200 observations for training and the
remaining 600 for testing. The next two experiments use 31 coefficients, first with
simulated Gaussian predictors and then with the Wisconsin Diagnostic Breast Cancer data.
Across all three experiments the prior on the regression coefficient $x\in\R^d$ is
$\mathcal N(0,10I_d)$. The model specifies
\[
 \mathbb{P}(y_i=1\mid a_i,x)=S(a_i^\top x).
\]
The negative log posterior, up to a constant, is
\begin{align*}
 U(x)&=\frac{|x|^2}{20}
       +\sum_{i=1}^{n_{\rm tr}}\left[\log(1+\exp(a_i^\top x))-y_i a_i^\top x\right],\\
 \nabla U(x)&=\frac{x}{10}+\sum_{i=1}^{n_{\rm tr}}a_i\left[S(a_i^\top x)-y_i\right].
\end{align*}
Let $A$ be the training matrix with rows $a_i^\top$. Since $0<S'(t)\le1/4$,
\[
 0.1I_d\preceq\nabla^2U(x)\preceq 0.1I_d+\frac14 A^\top A .
\]

We use physical time and write $X_k$ for the position of the baseline under discussion.
The overdamped baseline uses the unadjusted Langevin algorithm~\cite[Section~1.4.1]{RobertsTweedie}.
With independent $G_k\sim\mathcal N(0,I_d)$, its update is
\[
 X_{k+1}=X_k-\eta\nabla U(X_k)+\sqrt{2\eta}\,G_k .
\]
The underdamped baseline uses the Langevin discretization of Cheng et
al.~\cite[Eq.~(3) and Section~2.1]{CCBJ}. We take unit inverse mass in physical
coordinates and select the friction $\gamma$ and step $\Delta$ by validation.
During each step the force is held at $g_k=\nabla U(X_k)$. With coefficients
\[
 r_s=\exp(-\gamma s),\qquad
 a_s=\frac{1-r_s}{\gamma},\qquad b_s=\frac{s-a_s}{\gamma},
\]
the update is
\begin{align*}
 X_{k+1}&=X_k+a_\Delta V_k-b_\Delta g_k+\zeta_k^x,\\
 V_{k+1}&=r_\Delta V_k-a_\Delta g_k+\zeta_k^v .
\end{align*}
At each step we draw $(\zeta_k^x,\zeta_k^v)$ independently of the current state
from a centered Gaussian law with covariance
\[
 2\gamma\left(\int_0^\Delta
 \begin{pmatrix}a_s^2&a_s r_s\\a_s r_s&r_s^2\end{pmatrix}
 \,\mathrm{d}s\right)\otimes I_d .
\]
The term $-b_\Delta g_k$ brings the training gradient into the first position update.
We also run the four third-order splittings in Table~\ref{tab:contraction},
each with its own step, physical
coupling and memory decay. In all three experiments we draw
$X_0\sim \mathcal N(0,0.01I_d)$. For the inertial methods we independently draw
$V_0\sim \mathcal N(0,I_d)$ and, for the third-order methods, $Z_0\sim \mathcal N(0,I_d)$,
the equilibrium velocity and auxiliary marginals in physical units.

\paragraph{Parameter selection.}
We reserve a stratified fifth of each training set for validation. For the real data we fit
the standardization on the fitting subset and recompute it when using the full training set.
Let $L_A=0.1+\|A\|^2/4$ for the fitting matrix. For each method we begin with
one candidate specified in advance for the dataset and 36 grid points.
For overdamped Euler the 36 values of $\eta L_A$ are logarithmically spaced
from $1/16$ to $8$. For each inertial method we cross
six values of $\Delta\sqrt{L_A}$ with six thermostat choices. We then test 24 local
variations around the best initial candidate for each method. As a local stability check,
we evaluate the harmonic spectral radius at the
prior curvature $0.1$ and at every eigenvalue of the Hessian at the posterior mode.
We retain candidates with radius below one in both the fitting and full training problems,
using the corresponding $L_A$ to convert scaled parameters back to physical units.

On the fitting subset, we run each eligible candidate with 16 replicates from the
initial laws specified above. All budgets count full training gradients per chain.
At budget $b$ each method can output $X_b$. For BAOAB, OBABO and BUB we read
the position before the closing velocity updates and resume those updates when
the next position is requested, as in Corollary~\ref{th:cost}.
We score the positions at budgets $b=1,\ldots,20$ with equal weight.
On the two-parameter benchmark we minimize the mean predictive probability RMSE
against quadrature under the fitting posterior, evaluated at the validation covariates.
On the other two datasets we maximize the mean validation classification accuracy.
We then fix the selected parameters, refit on the full training set and use 96 fresh
replicates for evaluation on a common test set. Within each replicate,
the methods share the same initial position and the same draws
for every velocity or auxiliary variable they use. They also share standardized
Gaussian innovations, independent of the initial state, which each method scales
to its own step and thermostat. Using $L_A$ for the full training matrix, the normalized
effective friction is
\[
 a=\frac{\gamma_{\rm phys}^2}{\xi_{\rm phys}\sqrt{L_A}},
\]
where $\gamma_{\rm phys}$ and $\xi_{\rm phys}$ are the physical coupling and memory
decay rate.

\subsection{Two-parameter posterior predictive benchmark}\label{sec:logistic-bench}
Given the training data $\mathcal D_{\rm tr}$ and a test vector $a$, write
$p(a)=\mathbb{P}(y^*=1\mid a,\mathcal D_{\rm tr})$ for the posterior predictive
probability of a positive label. This probability and its ensemble estimate at budget $b$ are
\[
 p(a)=\frac{\int_{\R^2}S(a^\top x)\exp[-U(x)]\,\mathrm{d}x}
             {\int_{\R^2}\exp[-U(x)]\,\mathrm{d}x},\qquad
 \widehat p_{m,b}(a)=\frac1{96}\sum_{i=1}^{96}S(a^\top X_b^{(i,m)}).
\]
We evaluate $p$ by tensor-product Gauss--Hermite quadrature centered at the
posterior mode with covariance given by the inverse Hessian there. Using 40 or
64 nodes per dimension changes every test probability by less than $10^{-12}$.
We compare methods by the root-mean-square error over all 600 test covariates,
\[
 E_m(b)=\left[\frac1{600}\sum_{j=1}^{600}
       \left(\widehat p_{m,b}(a_j^*)-p(a_j^*)\right)^2\right]^{1/2}.
\]
The validation calculation uses the corresponding expression with 16 chains,
40 validation covariates and the posterior based on the 160 fitting cases.
Table~\ref{tab:benchmark} lists the selected parameters and the resulting test errors.
It selects $\eta=0.0370$ for overdamped Euler and
$(\Delta,\gamma)=(0.696,16.4)$ for the underdamped baseline.

\begin{table}[!htb]
\centering\mathversion{tablecm}
\caption{Selected physical parameters and posterior predictive probability RMSE $E_m(b)$
on the 600 test covariates of the two-parameter benchmark. The step is $\eta$ for
overdamped Euler and $\Delta$ otherwise. The thermostat column lists the friction
for the underdamped baseline and the coupling and memory decay rate for the
third-order splittings. All methods start at $E_m(0)=0.416$.}
\label{tab:benchmark}
\tablebodyfont
\begin{tabular*}{\papertablewidth}{@{\extracolsep{\fill}}lD{.}{.}{1.4}c*{5}{D{.}{.}{1.5}}@{}}
\toprule
\textbf{Method} & \multicolumn{1}{c}{\textbf{Step}} & \textbf{Thermostat}
 & \multicolumn{1}{c}{$E_m(1)$} & \multicolumn{1}{c}{$E_m(2)$} & \multicolumn{1}{c}{$E_m(3)$}
 & \multicolumn{1}{c}{$E_m(4)$} & \multicolumn{1}{c@{}}{$E_m(20)$}\\
\midrule
Overdamped  & 0.0370 & ---          & 0.0756 & 0.0303  & 0.0125  & 0.0128  & 0.00559\\
Underdamped & 0.696  & $16.4$       & 0.0762 & 0.0327  & 0.00287 & 0.00396 & 0.00433\\
\addlinespace
BAOAB       & 0.293  & $(8.20,16.4)$ & 0.0835 & 0.00918 & 0.0156  & 0.00451 & 0.00422\\
OBABO       & 0.293  & $(16.4,32.8)$ & 0.0783 & 0.0249  & 0.00827 & 0.00515 & 0.00277\\
BUB         & 0.293  & $(8.20,16.4)$ & 0.0801 & 0.00973 & 0.0106  & 0.00110 & 0.00178\\
UBU         & 0.293  & $(16.4,32.8)$ & 0.0837 & 0.0404  & 0.0172  & 0.0133  & 0.00299\\
\bottomrule
\end{tabular*}
\end{table}

At a budget of two gradient evaluations per chain, BAOAB and BUB have lower
test RMSE than both tuned baselines in Table~\ref{tab:benchmark}. To compare
budgets for reaching a prescribed accuracy, we report the first of three
consecutive budgets meeting the tolerance. Every method has $E_m(1)>0.05$,
and all six tuned methods first sustain $E_m(b)\le0.05$ at $b=2$,
with the three qualifying outputs at budgets 2, 3 and 4.
We repeat the benchmark on 24 additional independent ensembles of 96 chains,
holding the data and tuned parameters fixed and pairing the runs across methods
as above. The median first qualifying budget is 2 for each method. At budget 2,
BAOAB and BUB each have lower RMSE than both baselines in all 24 paired ensembles.
The median RMSEs are $0.0116$ for BAOAB, $0.0113$ for BUB, $0.0287$ for
overdamped Euler and $0.0316$ for the underdamped baseline. At budget 20, BUB
has lower RMSE than the underdamped baseline in 12 of the 24 ensembles.

Classification accuracy has a ceiling on this particular test set.
For a single coefficient draw, the decision rule is
$\mathbf1\{x_1+x_2t\ge0\}$. Sorting the 600 distinct test covariates and
enumerating all 601 cut positions in both directions gives a maximum of 524
correct labels ($87.33\%$). The same upper bound holds for the average accuracy
of any ensemble of these classifiers. The fitting-mode classifier labels 38 of
40 validation cases correctly, which would give a target of $92.75\%$ under
the classification rule below. That target exceeds the test-set ceiling at every
budget. The posterior predictive classifier $\mathbf1\{p(a)\ge1/2\}$ correctly
labels 514 of the 600 cases ($85.67\%$).

\subsection{Thirty-one-dimensional classification benchmarks}\label{sec:logistic-highdim}
For test observations $(a_j^*,y_j^*)$ in the two 31-dimensional datasets, we average the
classification accuracy of the 96 individual draws at budget $b$,
\[
 \widehat A_m(b)=\frac{1}{96 n_{\rm te}}
 \sum_{i=1}^{96}\sum_{j=1}^{n_{\rm te}}
 \mathbf1\!\left\{\mathbf1\{(a_j^*)^\top X_b^{(i,m)}\ge0\}=y_j^*\right\}.
\]
Let $A_{\rm MAP}$ denote the validation accuracy at the fitting posterior mode.
The target and the first qualifying budget are
\begin{align*}
 A_* &= 0.5+0.95(A_{\rm MAP}-0.5),\\
 T_m &= \min\left\{b\in\{0,\ldots,18\} \,\middle|\,
          \min_{j\in\{0,1,2\}}\widehat A_m(b+j)\ge A_*\right\},
 \qquad \min\varnothing=+\infty .
\end{align*}
Figures~\ref{fig:logistic-synthetic} and~\ref{fig:logistic-real} show the first
five gradient evaluations and the initial state. In panels (a) and (b) the shading
extends one sample standard deviation either side of the mean across replicates.
In (c) it spans the lowest and highest limits of these bands across the four
splittings. The black dashed curve in (b) and (c) is the overdamped mean.
The dotted line marks $A_*$. An open circle in (a) or (b) marks the first of
three consecutive qualifying budgets within the plotted range. To quantify
uncertainty in $T_m$, we resample the 96 replicate indices jointly across methods
2,000 times, holding the data split and the tuned parameters fixed.

\subsubsection{Synthetic data}\label{sec:logistic-synthetic}
We draw 5,000 independent feature vectors $a_i\sim \mathcal N(0,10I_{31})$. Independently,
we draw a single coefficient vector $x_{\rm true}\sim \mathcal N(0,10I_{31})$ and use it for
all observations. Conditional on these draws the labels are independent
Bernoulli variables with probabilities $S(a_i^\top x_{\rm true})$. The first 4,000
observations form the training set and the remaining 1,000 form the test set.
The selected baseline parameters, rounded to three significant figures, are
\[
 \eta=0.00247,\qquad (\Delta,\gamma)=(0.0525,76.9).
\]

\begin{figure}[!htb]
 \centering
 \includegraphics[width=\linewidth]{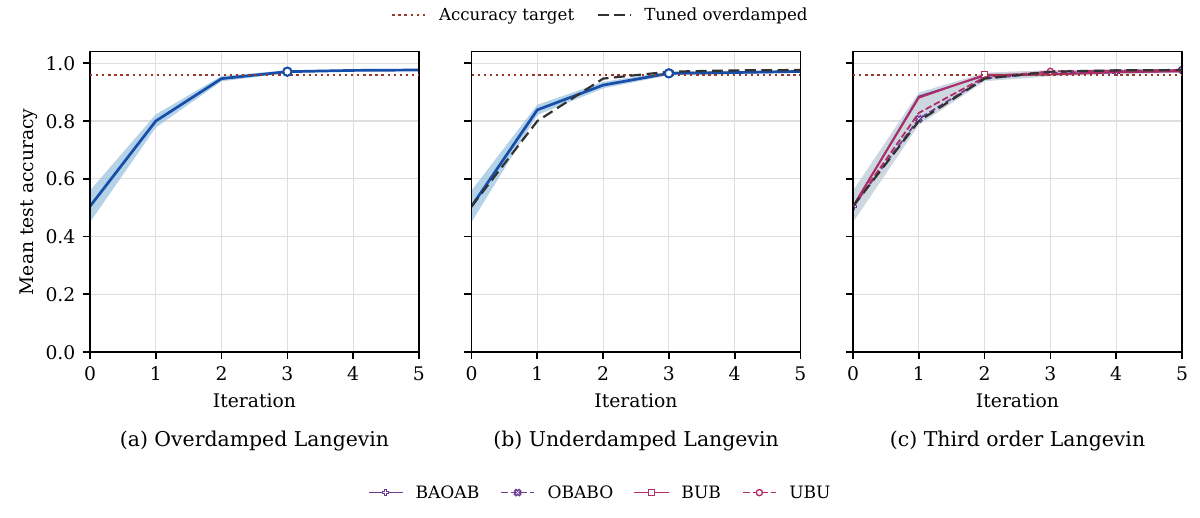}
 \caption{Mean test accuracy over the first five gradients per chain for the 31-dimensional synthetic
 logistic regression on 1,000 test observations.}
 \label{fig:logistic-synthetic}
\end{figure}

In Figure~\ref{fig:logistic-synthetic}, BUB first sustains the $95.96\%$ target
at two full gradients per chain. The other five methods first sustain it at three.
The central $95\%$ bootstrap interval for the first qualifying budget is $[2,3]$
for BUB and $[3,3]$ for overdamped Euler. BUB crosses earlier in $82.65\%$ of
the paired resamples. At 20 gradients the underdamped baseline has mean test
accuracy $97.44\%$.

\subsubsection{Wisconsin Diagnostic Breast Cancer data}\label{sec:logistic-real}
The Wisconsin Diagnostic Breast Cancer dataset contains 569 observations and 30 numeric
predictors \cite{WDBC}. The same dataset has been used to evaluate decentralized Langevin
methods for Bayesian logistic regression~\cite{GGHZ,GIWZ,IZ}. We code malignant cases as 1
and benign cases as 0. A split stratified by diagnosis gives 455 training and 114 test cases.
We standardize each predictor using its training mean and standard deviation and include
an intercept, giving 31 coefficients. To three significant figures, the selected baseline parameters are
\[
 \eta=0.0212,\qquad (\Delta,\gamma)=(0.147,9.71).
\]

\begin{figure}[!htb]
 \centering
 \includegraphics[width=\linewidth]{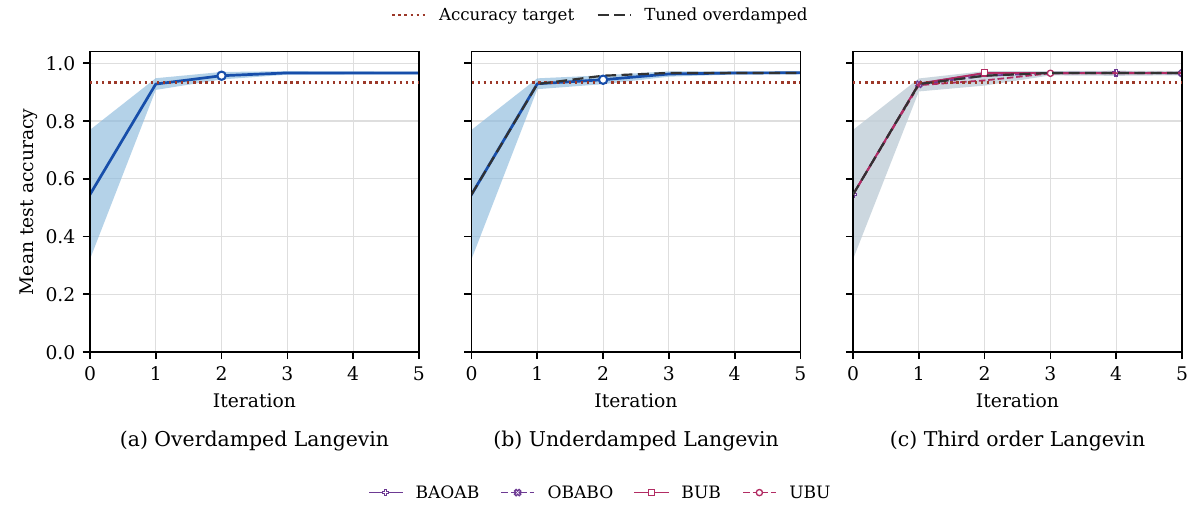}
 \caption{Mean test accuracy over the first five gradients per chain on the 114 held-out Wisconsin cases.}
 \label{fig:logistic-real}
\end{figure}

On the 114 held-out cases in Figure~\ref{fig:logistic-real}, the mean accuracy of
the tuned underdamped method is $54.54\%$ initially, $92.91\%$ after one step and
$94.31\%$ after two. All six methods first sustain the $93.32\%$ target at iterate 2.
Each method therefore reaches the target at two full gradients per chain.
At 20 evaluations the mean test accuracies are $96.69\%$ for overdamped Euler
and $96.67\%$ for the underdamped baseline.

\section{Conclusion}\label{sec:conclusion}
Our error bounds for smooth, strongly convex potentials describe both the time needed
to forget the starting state and the sampling bias that persists in long runs. With
sufficiently large effective friction held fixed, the four symmetric splittings can
use a common step size throughout the short-memory regime. Explicit Euler--Maruyama
must take smaller steps as the memory time decreases, even on Gaussian targets.
In the limit of vanishing memory, each splitting samples the same position and
velocity distribution as its underdamped counterpart at the chosen step size.

Under additional smoothness, all four splittings give the same accuracy guarantee
for position and velocity at equilibrium throughout the short-memory regime. For
BAOAB and OBABO this guarantee extends to the full state. For BUB and UBU, Gaussian
examples show that the full-state error can decrease more slowly as the step size
and memory time shrink together.

In the Bayesian logistic regression benchmark, BAOAB and BUB consistently estimated
predictive probabilities more accurately than the tuned baselines at an early
gradient budget. All methods nevertheless needed the same median number of gradient
evaluations to reach the prescribed predictive accuracy. On the synthetic classification
data, BUB reached the accuracy target first. On the Wisconsin breast cancer data,
all methods reached it at the same cost.

\begin{samepage}
\section*{Declarations}
The authors used AI tools to help develop proofs, polish language and write code for the numerical
experiments. The authors assume responsibility for all content.
\par\end{samepage}

\appendix
\section{Matrix Inequalities at Zero and Unit Curvature}\label{app:metrics}
Throughout Appendices~\ref{app:metrics}--\ref{app:quad}, we work in the canonical coordinates
and parameters \eqref{eq:thermoscale}--\eqref{eq:errorunits} (where $\gamma^2=4\xi$ and $\xi\ge4$)
and omit tildes from $(\tilde L,\tilde\kappa,\tilde h,\tilde\gamma,\tilde\xi,\tilde D,\tilde A,\tilde A_{\rm sep},\tilde A_F)$
to lighten notation. We first construct the uniform splitting metric for $\xi\ge420$, then treat
$4\le\xi\le420$ and EM at $\xi\ge420$ together with the spectral upper bound, and finally deduce
Euclidean contraction at the original grid times.

The next lemma constructs a uniformly well-conditioned quadratic metric for the four symmetric
splittings in the short-memory regime $\xi\ge420$ (regime W).
\begin{lemma}[Short-memory splitting metric]\label{lem:metrics-short}
Suppose $\xi\ge420$ and $\gamma=2\sqrt\xi$. For any of the four symmetric splittings in
\eqref{eq:cuts} and any $0<h\le10^{-3}$, there exists a positive definite matrix $S_h$ with
$\operatorname{cond}(S_h)\le729$ such that
\[
 J_0^\top S_h J_0\preceq S_h,\qquad J_1^\top S_h J_1\preceq(1-h/4)S_h .
\]
\end{lemma}
\begin{proof}
Work in the diagonalized thermostat coordinates $w=T(u,f)^\top$ from \eqref{eq:diag}. Here
$\theta\le1/10$, $4\le r=4(1+\theta^2)\le4.04$, and $s\ge\xi/2$. Indeed $\xi=4(1+\theta^2)^2/\theta^2$
decreases on $0<\theta<1$ and equals $408.04$ at $\theta=1/10$. The free velocity factors are
$E=\e^{-rh}$ and $G=\e^{-sh}$. Physical drift reads $u-\theta f$, and a unit kick has velocity
column $p=(1,\theta)^\top/(1-\theta^2)$. Write the zero-curvature displacement row as $(d_u,d_f)$
in these variables and set
\begin{equation}
 b_u=d_u/(1-E),\quad b_f=d_f/(1-G),\qquad
 (\widehat x,U_1,U_2)=(x+b_u u+b_f f,\ u/r,\ f/r).
 \label{eq:unifnorm}
\end{equation}
Let $C_h$ be the matrix mapping $(x,v,z)^\top$ to $(\widehat x,U_1,U_2)^\top$
by \eqref{eq:diag} and \eqref{eq:unifnorm}. Then $S_h=C_h^\top C_h$.

To bound $b_u$ and $b_f$, note that the exact free displacement row is $b_0^\top(I-R)$, where
$b_0=-K^{-\top}e_1$. Both this row and the discrete zero-curvature row $d^\top$ are $h$ times
averages of $e_1^\top\e^{tK}$ over $0\le t\le h$: a drift stage samples $e_1^\top\e^{tK}$ at the
accumulated thermostat time, and a free stage integrates it over its duration. In the diagonalized
coordinates $(u,f)$, the exact averages of $\e^{-rt}$ and $\e^{-st}$ are $(1-E)/(rh)$ and
$(1-G)/(sh)$, while for any $\alpha>0$,
\[
 \frac{h\e^{-\alpha h}}{1-\e^{-\alpha h}}\le\frac1\alpha\le\frac{h}{1-\e^{-\alpha h}} .
\]
The upper and lower bounds differ by $h$, so comparing the discrete averages $(d_u,d_f)$ against
the continuous averages on both sides of $h\xi=1$ gives
\begin{equation}
 |b_u-1/r|\le h,\qquad |b_f|\le\theta(1/s+h).\label{eq:unifb}
\end{equation}
By $\|T^{\pm1}\|\le10/9$, \eqref{eq:unifb}, and $r\le5$, we have
$\|C_h\|\le3$ and $\|C_h^{-1}\|\le9$, and hence $\operatorname{cond}S_h\le729$.
Let $D_j=C_hJ_jC_h^{-1}$ for $j=0,1$. The free step preserves $\widehat x$ and
multiplies $U_1,U_2$ by $E,G$, respectively. Thus $D_0=\diag(1,E,G)$ and
\[
 S_h-J_0^\top S_hJ_0=C_h^\top(I_3-D_0^\top D_0)C_h\succeq0 .
\]

The following entrywise bounds retain the factor $h$ in the curvature perturbation uniformly as $G$
tends to zero. In raw $(x,u,f)$ coordinates the force evaluation row is $(1,l_u,l_f)$ with
$|l_u|\le h$ and $|l_f|\le\theta h$ because the position increment before the force integrates or
samples $u\e^{-rt}-\theta f\e^{-st}$. Both half-kicks in the cut OBABO period of \eqref{eq:cuts}
use the same row. The response column per unit kick has entries $(k_x,k_u,k_f)$, where
\[
 |k_x|\le 2h,\qquad
 k_u=p_1\int_{[0,h]} \e^{-rt}\,\omega(\mathrm{d}t),\qquad
 k_f=p_2\int_{[0,h]} \e^{-st}\,\omega(\mathrm{d}t).
\]
Here $\omega$ assigns each kick its fraction of the total force step, at the duration of
thermostat evolution remaining after that kick. The $x$ bound follows by integrating or drifting
the subsequent physical velocity, of magnitude at most $|p_1|+\theta|p_2|$. In particular,
\[
 |k_x|\le1.03h,\qquad |k_u-1|\le4.2h+1.02\theta^2,\qquad |k_f|\le1.02\theta .
\]

In the coordinates of \eqref{eq:unifnorm}, write $D_1=D_0-h k l^\top$.
With $k_*=(1,1,0)^\top/r$ and $l_*=(1,-1,0)^\top$, the column $k$ and row $l^\top$ are given by
\[
 k=(k_x+b_uk_u+b_fk_f,k_u/r,k_f/r)^\top,\qquad
 l=(1,r(l_u-b_u),r(l_f-b_f))^\top .
\]
Since $1/s=\theta^2/r$, the errors in the three entries of $k$ are bounded by
$3.3h+0.27\theta^2$, $1.05h+0.255\theta^2$, and $0.255\theta$, respectively. For example, the
first bound follows from $|k_x|+h|k_u|+|k_u-1|/r+\theta(1/s+h)|k_f|$. Consequently
\[
 |k-k_*|\le4.5h+0.53\theta^2+0.255\theta,\qquad
 |k|\le0.4,\qquad |l-l_*|\le9h+\theta^3 .
\]
The resulting rank-one difference satisfies
\[
 \|kl^\top-k_*l_*^\top\|
 \le\sqrt2\,|k-k_*|+0.4|l-l_*|\le0.055 .
\]
Replacing $E$ by $1-rh$ costs at most $8.2h^2$. Consequently,
\begin{align}
 \|D_1-N\|&\le 0.064h,&
 N&=\diag(I_2+hD,G),&
 D&=\begin{pmatrix}-1/r&1/r\\-1/r&-r+1/r\end{pmatrix}.
 \label{eq:uniformgap}
\end{align}
The slow deficit is at least $(2/r-36h)hI_2$ since $\|D\|\le6$ and $-D-D^\top=\diag(2/r,2r-2/r)$.
The fast deficit satisfies $1-\e^{-2sh}\ge1-\e^{-8h}\ge7h$. Thus $\|N\|\le1$ and
\[
 \|D_1^\top D_1-N^\top N\|\le3\|D_1-N\|.
\]
Equation \eqref{eq:uniformgap} then yields $I_3-D_1^\top D_1\succeq(h/4)I_3$, and hence
\[
 S_h-J_1^\top S_hJ_1=C_h^\top(I_3-D_1^\top D_1)C_h\succeq(h/4)S_h . \qedhere
\]
\end{proof}

We now construct the corresponding metrics for regime F ($4\le\xi\le420$) and for EM at
$\xi\ge420$, and establish the matching upper bound on the spectral gap used in
Theorem~\ref{th:param}.
\begin{lemma}[Variable thermostat parameters and spectral upper bound]\label{lem:metrics-var}
Suppose $\xi\ge4$ and $\gamma=2\sqrt\xi$.
\begin{enumerate}
\renewcommand{\labelenumi}{(\roman{enumi})}
\item For $4\le\xi\le420$, $0<h\le10^{-3}$, and EM or any of the four splittings in
\eqref{eq:cuts}, there exists $S_h\succ0$ with $I/1680\preceq S_h\preceq3I$ such that
\[
 J_0^\top S_h J_0\preceq S_h,\qquad J_1^\top S_h J_1\preceq(1-h/5)S_h .
\]
\item For $\xi\ge420$ and EM with $0<h\le1/(4\xi)$, there exists $S_h\succ0$ such that
\[
 J_0^\top S_h J_0\preceq S_h,\qquad J_1^\top S_h J_1\preceq(1-h/4)S_h .
\]
\item In both ranges above and under the hypotheses of Lemma~\ref{lem:metrics-short}, every
curvature $\lambda\in(0,1]$ satisfies $1-\rho(J_\lambda)^2\le C h\lambda$, with $C=7520$
under (i) and $C=2$ under (ii) or Lemma~\ref{lem:metrics-short}.
\end{enumerate}
\end{lemma}
\begin{proof}
Here $K$ and $F_\lambda$ denote the matrices in \eqref{eq:free} and Section~\ref{sec:coupling}
with $\gamma=2\sqrt\xi$. First let $4\le\xi\le420$ and $0<h\le10^{-3}$. Let
\[
 b_0=-K^{-\top}e_1=(1/4,1/\gamma)^\top,\qquad
 T_0=\begin{pmatrix}1/\xi+1/8&1/(2\gamma)\\1/(2\gamma)&1/\xi\end{pmatrix}.
\]
The determinant of $T_0$ is $\xi^{-2}+(16\xi)^{-1}$, and multiplication gives
\begin{equation}\label{eq:finite-thermostat}
 -K^\top T_0-T_0K=I_2,\qquad
 K^\top T_0K=\begin{pmatrix}4&\gamma/2\\\gamma/2&4+\xi/2\end{pmatrix}.
\end{equation}
Use $b^\top=d^\top(I-R)^{-1}$ as in \eqref{eq:shear} and let
$S_h$ be the matrix of $|x+b^\top w|^2+w^\top T_0w$. For the splittings
$R=R_h=\e^{hK}$ and $h^{-1}d^\top$ is an average of $e_1^\top R_t$ over $0\le t\le h$,
as in the proof of Lemma~\ref{lem:metrics-short}. Let
$U_h=h^{-1}\int_0^h R_t\,\mathrm{d}t$. Then $I-R=-hKU_h$ and
$b_0^\top(I-R)=h e_1^\top U_h$. The bounds $\|K\|\le462$, $\|K^{-1}\|\le1/2$ and
$\|R_t\|\le1$ give $\|U_h-I_2\|\le231h$. To control the shear, use
\[
 \|(e_1^\top R_t-e_1^\top R_u)K^{-1}\|
 \le\left|\int_u^t\|e_1^\top R_v\|\,\mathrm{d}v\right|\le |t-u| .
\]
Averaging first in $u$ uniformly on $[0,h]$ gives an upper bound of $h/2$ for every $t$.
Averaging in $t$ using $d^\top$ then gives
\begin{equation}\label{eq:finite-shear-estimates}
 |b-b_0|\le\frac{h}{2(1-231h)}\le0.66h,\qquad
 \|(I-R)^{-1}\|\le\frac{1}{2h(1-231h)}\le\frac1h .
\end{equation}
For EM, $R=I+hK$ and $b=b_0$, so \eqref{eq:finite-shear-estimates} also holds.
In either case $|b|\le\sqrt2/4+0.66h<\sqrt2-1$.
Since $\lambda_{\min}(T_0)\ge\det(T_0)/\tr(T_0)=1/(2\xi)$ and $\|T_0\|\le5/8$,
the shear and its inverse have norms at most $1+|b|$, giving $I/1680\preceq S_h\preceq3I$.

In the sheared coordinates, let $\widehat S=\diag(1,T_0)$ and
$\widehat J_0=\diag(1,R)$. For the splittings, \eqref{eq:finite-thermostat} gives
\[
 T_0-R^\top T_0R=\int_0^h R_t^\top R_t\,\mathrm{d}t
 \succeq h\left(\int_0^1\e^{-2\xi h u}\,\mathrm{d}u\right)I_2,
\]
where $R_t^\top R_t\succeq\e^{-2\xi t}I_2$ follows from
$K+K^\top=\diag(0,-2\xi)\succeq-2\xi I_2$. For EM,
$T_0-R^\top T_0R=hI_2-h^2K^\top T_0K\succeq h[1-h(8+\xi/2)]I_2$, using the
trace of the positive matrix in \eqref{eq:finite-thermostat}. Both bounds imply
\begin{equation}\label{eq:finite-zero-deficit}
 T_0-R^\top T_0R\succeq h\tau I_2,\qquad
 \tau=\begin{cases}0.984,&4\le\xi\le16,\\0.67,&16<\xi\le420 .\end{cases}
\end{equation}
Indeed $\int_0^1\e^{-2\xi h u}\,\mathrm{d}u\ge1-\xi h$ in the first interval and
is at least $(1-\e^{-0.84})/0.84$ in the second. This proves the zero-curvature inequality.

For unit curvature, let $(k_x,k_w)$ denote the displacement and velocity response to a unit
kick in the original coordinates, averaged over the kick sites with weights proportional to
their durations. Let $(1,l^\top)$ be the force evaluation row. The periods in \eqref{eq:cuts}
give $|l|\le h$, $|k_x|\le h$, and $k_w$ a weighted average of $R_t e_1$ over $0\le t\le h$,
since the position changes by a free displacement before evaluation and after each kick.
In the sheared coordinates the unit-curvature matrix and its perturbation are
\begin{equation}\label{eq:finite-rank-one}
 \widehat J_1=\widehat J_0-hp\ell^\top,\qquad
 p=(k_x+b^\top k_w,k_w)^\top,\qquad \ell=(1,l-b)^\top .
\end{equation}
For EM the same representation holds with $k_x=0$, $k_w=e_1$ and $l=0$.
Let $q=\widehat J_0^\top\widehat S p$, $q_0=(1/4,T_0e_1)^\top$ and
$\ell_0=(1,-b_0)^\top$. By \eqref{eq:finite-shear-estimates},
$|\ell-\ell_0|\le1.66h$ and $|\ell|\le1.064$. The identities
$b_0^\top K=-e_1^\top$ and $\|Ke_1\|=\gamma$ give
\[
 |b_0^\top(k_w-e_1)|\le h,\qquad |k_w-e_1|\le\gamma h,\qquad |k_w|\le1 .
\]
It follows that $|p_x-1/4|\le2.66h$ and $p^\top\widehat S p\le0.7$.
For the splittings,
\[
 |R^\top T_0 k_w-T_0e_1|
 \le h\bigl(\gamma\|T_0\|+|K^\top T_0e_1|\bigr)
 \le (7.13+1.12)h .
\]
Here $\gamma\|T_0\|\le\gamma\tr(T_0)\le 2+\sqrt{420}/4$ and
$K^\top T_0e_1=(-1/2,\gamma/\xi)^\top$. For EM this difference is
$hK^\top T_0e_1$, so $|q-q_0|\le11h$ in both cases. Using $|q_0|\le0.47$, the
deficit obtained by expanding \eqref{eq:finite-rank-one} satisfies
\begin{align*}
 h^{-1}(\widehat S-\widehat J_1^\top\widehat S\widehat J_1)
 &= \diag(0,h^{-1}(T_0-R^\top T_0R))
     +q\ell^\top+\ell q^\top-h(p^\top\widehat S p)\ell\ell^\top\\
 &\succeq \diag(0,\tau I_2)+q_0\ell_0^\top+\ell_0 q_0^\top-26hI_3 .
\end{align*}
The leading matrix has upper entry $1/2$, off-diagonal column
$T_0e_1-b_0/4=(1/\xi+1/16,1/(4\gamma))^\top$, and lower block
$\tau I_2-T_0e_1 b_0^\top-b_0e_1^\top T_0$. For $4\le\xi\le16$ the column norm
is at most $0.32$ and the lower block is at least $0.704 I_2$ by
$2|T_0e_1||b_0|\le0.28$. For $16<\xi\le420$ the corresponding bounds are
$0.13$ and $0.558 I_2$, using $|b_0|\le0.28$ and $|T_0e_1|\le0.20$.
In each case the leading matrix is at least $0.24 I_3$ by the Schur complement,
since $(0.5-0.24)(0.704-0.24)>0.32^2$ and
$(0.5-0.24)(0.558-0.24)>0.13^2$. Therefore the deficit is at least
$(0.24-26h)hI_3\succeq(h/5)\widehat S$, which proves (i).

To bound the gap from above for $4\le\xi\le420$, the estimates on $p$ and $\ell$
in \eqref{eq:finite-rank-one} give
$\|\widehat J_\lambda-\widehat J_0\|\le2h\lambda$ by affine interpolation.
For $0<\lambda\le1/8$ the circle $|z-1|=4h\lambda$ lies within $|z-1|\le h/2$.
By \eqref{eq:finite-shear-estimates}, $\|(zI-R)^{-1}\|\le2/h$ there, and hence
\[
 \|(zI-\widehat J_0)^{-1}(\widehat J_\lambda-\widehat J_0)\|\le\frac12 .
\]
The matrices $\widehat J_0+t(\widehat J_\lambda-\widehat J_0)$, $0\le t\le1$,
have no eigenvalues on the circle. At $t=0$ it encloses the simple eigenvalue $1$,
so $J_\lambda$ has an eigenvalue within $4h\lambda$ of $1$. For $1/8\le\lambda\le1$,
in the original coordinates $\|J_0-I_3\|\le h(1+\|K\|)$ by $|d|\le h$ and
$\|R-I_2\|\le h\|K\|$. The rank-one force perturbation has norm at most
$h\lambda(1+h^2)$ there by $|k_w|\le1$, $|k_x|\le h$ and $|l|\le h$.
Thus $\|J_\lambda-I_3\|\le470h$, which together with the small-curvature bound gives
$1-\rho(J_\lambda)^2\le7520h\lambda$.

Now let $\xi\ge420$. For EM use $0<h\le1/(4\xi)<10^{-3}$. In the coordinates of
\eqref{eq:unifnorm}, its zero-curvature step is $\diag(1,1-rh,1-sh)$, with
$b_u=1/r$ and $b_f=-\theta/s$. Its unit-curvature perturbation is $-h u\ell^\top$, where
\[
 u=\left(\frac{1+\theta^2}{r},\,\frac{1}{r(1-\theta^2)},\,
           \frac{\theta}{r(1-\theta^2)}\right)^\top,\qquad
 \ell=(1,-1,\theta^3)^\top .
\]
Indeed $1/s=\theta^2/r$ and the raw velocity response per unit impulse is
$(1,\theta)^\top/(1-\theta^2)$. With $u_*=(1,1,0)^\top/r$ and $\ell_*=(1,-1,0)^\top$,
$r\ge4$ and $\theta\le1/10$ give $|u-u_*|\le0.026$, $|\ell-\ell_*|\le0.001$, and
$\|u\ell^\top-u_*\ell_*^\top\|<0.04$. Use $N=\diag(I_2+hD,1-sh)$ with $D$ from
\eqref{eq:uniformgap}. The slow deficit is at least $(2/r-36h)h I_2$
and $1-(1-sh)^2\ge sh\ge4h$ since $sh\le1/4$. Thus
\[
 I-J_1^\top J_1\succeq(2/r-36h-3\cdot0.04)hI\succeq(h/4)I ,
\]
proving (ii). Finally, for every method at $\xi\ge420$ (both EM and the splittings of
Lemma~\ref{lem:metrics-short}), $J_0$ is diagonal, its two velocity multipliers lie at
distance at least $1-\exp(-4h)>3h$ from $1$ (at least $4h$ for EM), and the perturbation
has norm less than $h\lambda$ by the column and row bounds above.
On $|z-1|=h\lambda$, $0<\lambda\le1$, the resolvent of $J_0$ has norm $1/(h\lambda)$.
The same eigenvalue count therefore gives $1-\rho(J_\lambda)^2\le2h\lambda$, proving (iii).
\end{proof}

Combining Lemmas~\ref{lem:metrics-short} and~\ref{lem:metrics-var} with curvature interpolation
and the grid conversion \eqref{eq:gridcontract} yields the Euclidean contraction bound used
throughout Sections~\ref{sec:bias} and~\ref{sec:limit}.
\begin{lemma}[Euclidean contraction at the original grid times]\label{lem:contract-euclid}
Under the hypotheses of Theorem~\ref{th:bias} in the canonical coordinates \eqref{eq:errorunits},
for every $n\ge0$,
\begin{equation}\label{eq:contract}
 \begin{aligned}
 |Y_n-\tilde Y_n|&\le C_{\mathrm g}\,\e^{-nh/(\alpha_{\mathrm g}\kappa)}|Y_0-\tilde Y_0|,\\
 \W_2(\mu P_h^n,\nu P_h^n)&\le C_{\mathrm g}\,\e^{-nh/(\alpha_{\mathrm g}\kappa)}\W_2(\mu,\nu),
 \end{aligned}
\end{equation}
where the constants are
\begin{equation}\label{eq:sharp-grid-contract}
 (C_{\mathrm g},\alpha_{\mathrm g})=
 \begin{cases}(72,10),&\text{in F},\\(28,8),&\text{in W}.\end{cases}
\end{equation}
\end{lemma}
\begin{proof}
In F, Lemma~\ref{lem:metrics-var}(i) gives $I/1680\preceq S_h\preceq 3I$ (so
$\operatorname{cond}(S_h)\le5040$) and a unit-curvature deficit of at least $h S_h/5$.
In W, Lemma~\ref{lem:metrics-short} gives $\operatorname{cond}(S_h)\le729$ and a unit-curvature
deficit of at least $h S_h/4$ for each splitting. Applying Lemma~\ref{th:end} with lower
curvature $1/\kappa$ and converting to the original grid via \eqref{eq:gridcontract} gives
\eqref{eq:contract}, since $\sqrt{5040}\exp(2h+h/(10\kappa))<72$ in F and
$\sqrt{729}\exp(2h+h/(8\kappa))<28$ in W.
\end{proof}

\section{Invariant Hamiltonian Comparisons and Fixed-Parameter Defects}\label{app:local}
We work in the canonical coordinates \eqref{eq:errorunits} (omitting tildes as in
Appendix~\ref{app:metrics}) and compare one numerical step started at equilibrium with a
step that preserves the Gibbs law $\pi$. For BAOAB and OBABO the reference step combines
Hamiltonian evolution and the exact thermostat, so the resulting Verlet errors involve
the force and its time derivatives along a stationary path.

The first lemma collects the stationary moment and force-derivative bounds that account
for the prefactors $D, A, A_{\rm sep}$, and $A_F$ in \eqref{eq:momscale}--\eqref{eq:refined}.
\begin{lemma}[Stationary moments and force derivatives]\label{lem:gibbs-moments}
Under Assumption~\ref{ass:potential}, let $(X,V,Z)\sim\pi$ in canonical coordinates. Then
$\E_\pi[(X-x_*)\cdot\nabla U(X)]=d$ and
\begin{equation}
 \rms{g(X)}\le D,\qquad \rms V=\rms Z=D,\qquad
 \E|V|^4=d(d+2)/L^2 .\label{eq:mom}
\end{equation}
Along a stationary Hamiltonian or diffusion path, $\rms{g'}\le D$. If $\nabla^2 U$ is
$M_3$-Lipschitz, then
\[
 \rms{\dot H V}\le A-D,\qquad \rms{\dot H Z}\le A-D,
\]
and hence $\rms{g''}\le A$ along a stationary Hamiltonian path and $\rms{g''}\le A+\gamma D$
along a stationary diffusion path. In these bounds, $A$ may be replaced by $A_{\rm sep}$ when
$U$ is separable in an orthonormal basis, or by $A_F$ when $U\in C^3(\R^d)$ satisfies
\eqref{eq:refined}.
\end{lemma}
\begin{proof}
For $R>0$ let $B_R=\{x\in\R^d:|x-x_*|<R\}$ and let $n$ be the outward unit normal on
$\partial B_R=\{x\in\R^d:|x-x_*|=R\}$. The divergence theorem gives
\[
 \int_{B_R}\partial_i(\partial_iU\,\e^{-U})\,\mathrm{d}x
 =\int_{\partial B_R}\partial_i U\,n_i\,\e^{-U}\,\mathrm{d}S .
\]
On $\partial B_R$, $|\partial_iU|\le LR$ and $U\ge U(x_*)+mR^2/2$. Hence
\[
 \left|\int_{\partial B_R}\partial_i U\,n_i\,\e^{-U}\,\mathrm{d}S\right|
 \le L|\mathbb S^{d-1}|R^d\exp\!\left(-U(x_*)-\frac12 mR^2\right)
 \longrightarrow 0 \qquad (R\to\infty).
\]
Summing over $i=1,\ldots,d$ gives $\E|\nabla U|^2=\E\Delta U\le Ld$, which implies
$\rms{g(X)}\le D$. Taking $x_i-x_{*,i}$ in place of $\partial_iU$ proves
$\E_\pi[(X-x_*)\cdot\nabla U(X)]=d$, the identity used in the proof of Corollary~\ref{th:cost}.
The remaining moments in \eqref{eq:mom} follow from the independence of the Gaussian
coordinates $V,Z\sim\mathcal N(0,I_d/L)$.

Along a stationary Hamiltonian or diffusion path, $g'=HV$ and $\|H\|\le1$, so $\rms{g'}\le D$.
Under the Lipschitz Hessian assumption, $g''=\dot H V-Hg$ in the Hamiltonian case and
$g''=\dot H V-Hg+\gamma HZ$ in the diffusion case. Along each position path $H(X_t)$ is
absolutely continuous, with $\|\dot H\|\le (M_3/L)|V|$ almost everywhere. Under stationarity
$X_t$ has a density, so Rademacher's theorem and Fubini's theorem give differentiability at
$X_t$ for almost every time along almost every path. Independence of $V$ and $Z$ at a fixed
time and \eqref{eq:mom} give
\[
 \rms{\dot H V}\le\frac{M_3}{L}\left(\E|V|^4\right)^{1/2}=A-D,\qquad
 \rms{\dot H Z}\le\frac{M_3}{L}\left(\E|V|^2\,\E|Z|^2\right)^{1/2}\le A-D .
\]
For separable $U$, squaring coordinatewise and using
\[
 \sum_{i=1}^d \E V_i^4=\frac{3d}{L^2},\qquad
 \sum_{i=1}^d \E V_i^2Z_i^2=\frac{d}{L^2}
\]
gives $A_{\rm sep}$ in place of $A$. Under \eqref{eq:refined}, conditioning on $X$ for
$\mathcal T=\nabla^3U(X)$ and applying the Gaussian fourth-moment identity yields
\begin{align*}
 L^2\E[|\mathcal T[V,V]|^2\mid X] &= 2\|\mathcal T\|_{\rm HS}^2+|\nabla\Delta U(X)|^2,\\
 L^2\E[|\mathcal T[V,Z]|^2\mid X] &= \|\mathcal T\|_{\rm HS}^2.
\end{align*}
Since $\dot H V=\mathcal T[V,V]/L$ and $\dot H Z=\mathcal T[V,Z]/L$, this gives $A_F$ throughout.
\end{proof}

We next combine Lemma~\ref{lem:gibbs-moments} with Lemma~\ref{th:transfer} and
Lemma~\ref{lem:contract-euclid} to bound $\W_2(\pi P_h^n,\pi)$ in every case of
Theorem~\ref{th:bias} other than BUB and UBU in regime W.
\begin{lemma}[Equilibrium-defect bounds for Verlet, EM, and fixed-parameter free-flow schemes]\label{lem:local-bias}
In canonical coordinates \eqref{eq:errorunits} under Assumption~\ref{ass:potential}, for
every $n\ge0$,
\[
 \W_2(\pi P_h^n,\pi)\le 2\cdot10^6\kappa B_j h^j
\]
holds in each of the following cases:
\begin{enumerate}
\renewcommand{\labelenumi}{(\roman{enumi})}
\item BAOAB and OBABO in both F and W, with $j=1$ ($B_1=D$), and with $j=2$ ($B_2=A$) when
$\nabla^2 U$ is $M_3$-Lipschitz;
\item EM in F, with $j=1$ ($B_1=D$);
\item BUB and UBU in F, with $j=1$ ($B_1=D$), and with $j=2$ ($B_2=A$) when $\nabla^2 U$ is
$M_3$-Lipschitz.
\end{enumerate}
In (i), the prefactor $3\cdot10^3$ suffices. In the $j=2$ bounds, $A$ may be replaced by
$A_{\rm sep}$ for separable potentials or by $A_F$ under \eqref{eq:refined}.
\end{lemma}
\begin{proof}
\emph{Part (i): Verlet and its boundary phases.}
Let $X_t,V_t$ follow stationary Hamiltonian dynamics and $f_t=g(X_t)$. Comparing the velocity
Verlet update with the exact position gives
\begin{align*}
 x' &=x+hv-\frac12 h^2 f_0, & v'&=v-\frac h2(f_0+g(x')),\\
 X_h&=x+hv-\int_0^h(h-t)f_t\,\mathrm{d}t .
\end{align*}
Therefore
\[
 \rms{x'-X_h}\le Dh^3/6,\qquad
 \rms{v'-V_h}\le \frac h2\rms{x'-X_h}
 +\rms{\int_0^h f_t\,\mathrm{d}t-\frac h2(f_0+f_h)} .
\]
Integrating $\rms{f'}\le D$ from Lemma~\ref{lem:gibbs-moments} bounds the last rms by $Dh^2$.
Under the Lipschitz Hessian assumption, Lemma~\ref{lem:gibbs-moments} and the trapezoidal
remainder give
\[
 \rms{\int_0^h f_t\,\mathrm{d}t-\frac h2(f_0+f_h)}
 \le \frac12\int_0^h t(h-t)\rms{f''_t}\,\mathrm{d}t
 \le \frac{Ah^3}{12}.
\]
Position Verlet uses
\[
 \tilde x=x+\frac h2v,\qquad v'=v-hg(\tilde x),\qquad x'=x+\frac h2(v+v').
\]
Here $\rms{\tilde x-X_{h/2}}\le Dh^2/8$. Midpoint quadrature on $f$ has error at most $Dh^2$
or $Ah^3/24$ by integration about the midpoint. For the position,
\[
 \rms{x'-X_h}
 \le\int_0^h(h-t)\rms{f_t-g(\tilde x)}\,\mathrm{d}t
 \le \frac{h^2}{2}(hD+Dh^2/8).
\]
Thus either Verlet comparison costs at most $3Dh^2$, or $3Ah^3$ under a Lipschitz Hessian.
The deterministic one-sided products $A_t B_t$ and $B_t A_t$ approximate $\mathsf H_t$ on
stationary data within $3Dt^2$ by replacing the integrals by single velocity and force
evaluations at the corresponding stages, using $\rms{V_t-V_0}\le Dt$, $\rms{X_t-X_0}\le Dt$,
and $\|H\|\le1$.

For OBABO compare directly to $O_{1/2}H O_{1/2}$, which preserves $\pi$. For BAOAB the
stationary reference is $H_{1/2} O H_{1/2}$. Over $n$ steps its interior half-Hamiltonians
merge. The numerical interior is precisely position Verlet between successive OU steps, and
the outside pieces are $B_{1/2}A_{1/2}$ and $A_{1/2}B_{1/2}$. Comparing each merged
Hamiltonian period from its invariant starting law gives a defect of at most $3Ah^3$ or
$3Dh^2$. The two exterior comparisons each cost at most $3Dh^2$ before propagation. Every
suffix after a comparison contains $j$ complete cut periods and pieces of at most two
other periods. The complete periods contract in $S_h$ by the factor
$\e^{-jh/(\alpha_{\mathrm g}\kappa)}$ by the endpoint deficits used in Lemma~\ref{lem:contract-euclid}.
The remaining pieces and the norm conversion in \eqref{eq:gridcontract} cost a factor of at most
$\e^{4h}\sqrt{\operatorname{cond}(S_h)}\le C_{\mathrm g}$ in either regime. Thus the sum of
the Verlet defects and the two possible boundary terms is bounded by
\begin{align*}
 \W_2(\pi P_h^n,\pi)&\le 3C_{\mathrm g}\left[
 \frac{B_j h^{j+1}}{1-\e^{-h/(\alpha_{\mathrm g}\kappa)}}+2Dh^2\right]\\
 &\le 3C_{\mathrm g}(\alpha_{\mathrm g}+3)\kappa B_jh^j
 \le 3\cdot10^3\kappa B_j h^j .
\end{align*}
The second inequality uses $(1-\e^{-u})^{-1}\le 1+1/u$ for $u>0$ and $Dh^2\le\kappa B_jh^j$
for $j=1,2$.

\emph{Part (ii): Additive-noise Euler.}
For EM in F, write $b(y)=My-e_vg(x)$ in canonical coordinates. The local residual in the exact update after
subtracting $hb(Y_0)+\sigma e_z\Delta B$ is the sum of
\begin{align*}
 Z_h &=M e_z\sigma\int_0^h (B_t-B_0)\,\mathrm{d}t,\\
 R_h'&=\int_0^h\left[M\int_0^t b(Y_u)\,\mathrm{d}u-e_v(g(X_t)-g(X_0))\right]\,\mathrm{d}t .
\end{align*}
Use the EM metric $S_h$ from Lemma~\ref{lem:metrics-var}(i) and write $\|Z\|_{L^2(S_h)}$
for the rms norm induced by $S_h$. In the sheared coordinates $(x+b_0^\top w,w)$,
$M$ acts as $\diag(0,K)$ and the metric is $\diag(1,T_0)$. By \eqref{eq:finite-thermostat},
$|M e_z|_{S_h}^2=4+\xi/2\le214$ and $\|T_0^{1/2}K\|_{\rm HS}^2=8+\xi/2\le218$.
It\^o's integration by parts formula gives $\int_0^h(B_t-B_0)\,\mathrm{d}t=\int_0^h(h-t)\,\mathrm{d}B_t$.
Thus It\^o's isometry and $\sigma\sqrt d\le29D$ give
\[
 \|Z_h\|_{L^2(S_h)}\le 29D\sqrt{214/3}\,h^{3/2}\le250Dh^{3/2} .
\]
For the drift residual, $w_t=(V_t,Z_t)$ under $\pi$ is Gaussian with covariance
$L^{-1}I_{2d}$. The velocity component of $Mb(Y_t)$ in the sheared coordinates is
$K^2w_t-Ke_1g(X_t)$ and its first component vanishes. By \eqref{eq:finite-thermostat}
and Lemma~\ref{lem:gibbs-moments},
\[
 \|Mb(Y_t)\|_{L^2(S_h)}\le D\left(\|K\|\sqrt{218}+2\right)\le6830D .
\]
Also $|e_v|_{S_h}^2=1/16+1/\xi+1/8\le1$, so $\rms{g(X_t)-g(X_0)}\le Dt$ gives
$\|R'_h\|_{L^2(S_h)}\le3420Dh^2$ by Minkowski's integral inequality. The synchronous EM
drift difference contracts in $S_h$ by $q=\sqrt{1-h/(5\kappa)}$, and is measurable at
the beginning of the step. Since the fresh $Z_h$ is conditionally centered, Lemma~\ref{th:transfer}
and $I/1680\preceq S_h$ give, for equal initial states, the Euclidean rms error bound
\[
 \sqrt{1680}\,D\left(\frac{250h^{3/2}}{\sqrt{1-q^2}}+\frac{3420h^2}{1-q}\right)
 \le 1.5\cdot10^6\kappa Dh .
\]

\emph{Part (iii): The fixed-parameter free-flow comparison.}
Let $k(t)=E_t e_v$. On $0\le t\le h$, $|k(t)|\le1+h$ by $\|R_t\|\le1$ and $|k_x(t)|\le t$.
Since $\|Ke_1\|=\gamma\le41$ and $K$ commutes with $R_t$, the velocity and displacement
derivatives give
\[
 |k'(t)|\le 1+\gamma\le42,\qquad
 |k''(t)|\le (1+\|K\|)\gamma\le18983 .
\]
Variation of constants with common Brownian increments cancels the free Gaussian convolution
when both paths are written as free paths plus transported forces.

For BUB the force quadrature in one step is the trapezoidal rule on $k(h-t)g(X_t)$, with the
last force evaluated at the final numerical position. For UBU it is midpoint quadrature with
a free half-step predictor. Since $|k_x(t)|\le t$, omitting the force over the first half-step
in UBU costs at most $Dh^2/8$ in position. For the final BUB force evaluation, the omitted
integral costs at most $Dh^2/2$, and the opening half-kick contributes at most $Dh^2/2$. Thus
the perturbation of the quadrature value costs at most $3Dh^3$. Along the stationary path,
Lemma~\ref{lem:gibbs-moments} gives $\rms{g'}\le D$ and $\rms{g''}\le A+\gamma D$. Thus the
integrand has first derivative of rms at most $44D$ and second derivative of rms at most
$18983D+84D+(1+h)(A+41D)\le 20000A$ under the Lipschitz Hessian assumption. The first- and
second-derivative quadrature kernels in the proof of Lemma~\ref{lem:quad-block} have
$L^1$ norms at most $h^2/2$ and $h^3/12$, respectively. Including the force-site perturbation
$3Dh^3$, the local defects are bounded by $23Dh^2$ and $1700Ah^3$ under the two regularity
assumptions. Lemma~\ref{th:transfer} with $\nblock=1$ and \eqref{eq:contract} in F
multiply these bounds by at most $72\cdot11\kappa/h$. In particular,
$72\cdot11\cdot1700<2\cdot10^6$.
\end{proof}

\section{Composite Force Quadrature with a Short Memory}\label{app:quad}
Throughout this appendix we continue in the canonical coordinates \eqref{eq:errorunits}
(omitting tildes as in Appendix~\ref{app:metrics}) in regime W ($\xi\ge420$, $\gamma=2\sqrt\xi$,
$0<h\le10^{-3}$). For a force-free splitting, the exact and numerical paths can use the same
Brownian increments in every free stage, so their discrepancy is a quadrature error in the
force. We estimate this error over a block of length $T=nh\le2$, keeping the fast exponential
in the kernel until after integration. Let $Y_t^0$ be the force-free path with the same
equilibrium initial state and Brownian motion as the exact solution $Y_t$. Variation of
constants gives
\begin{equation}
 Y_T=Y_T^0-\int_0^T k(T-t)F(t)\,\mathrm{d}t,\qquad F(t)=g(X_t),\qquad k(t)=E_t e_v .\label{eq:duhamel}
\end{equation}
Here $T$ in a time subscript denotes elapsed time. For BUB, transporting every kick to the
observation time by the intervening linear free flows yields \eqref{eq:duhamel} at $T=nh$ with
the integral replaced by composite trapezoidal quadrature and $F(t_i)$ replaced by $g(x_i)$ at
the numerical force sites (interior half-kicks merge). UBU yields composite midpoint
quadrature, with the numerical $x_i$ at times $(i+1/2)h$. Both identities use the same Brownian
path for every free Gaussian displacement.

The next lemma shows that integrating the fast acceleration term $\gamma H(X_t)Z_t$ against
any bounded deterministic weight cancels the factor $\gamma$ uniformly in $\xi$.
\begin{lemma}[Cancellation for the fast acceleration]\label{lem:fast-cancel}
Under Assumption~\ref{ass:potential} with an $M_3$-Lipschitz Hessian, let $w$ be a bounded
measurable deterministic scalar weight on $[0,T]$ with $T\le2$. Along the stationary diffusion
in regime W,
\begin{equation}
 \left\|\int_0^T w(t)\gamma H(X_t)Z_t\,\mathrm{d}t\right\|_{L^2}
 \le\|w\|_\infty\left[\frac{\gamma}{\xi}(D+2(A-D))+12D\right]
 \le15 A\|w\|_\infty .\label{eq:fastestimate}
\end{equation}
Here $A$ may be replaced by $A_{\rm sep}$ for separable potentials or by $A_F$ under
\eqref{eq:refined}.
\end{lemma}
\begin{proof}
Define
\[
 b(t)=-\int_t^T\e^{-\xi(u-t)}w(u)\,\mathrm{d}u .
\]
Then $b'-\xi b=w$, $b(T)=0$, and $\|b\|_\infty\le\|w\|_\infty/\xi$. Since $b(t)H(X_t)$ is
continuous and of finite variation, applying It\^o's product rule to $b(t)H(X_t)Z_t$ in
\eqref{eq:sde} gives
\begin{align}
 \int_0^T w(t)\gamma H(X_t)Z_t\,\mathrm{d}t
 ={}&-\gamma b(0)H(X_0)Z_0
 -\gamma\int_0^T b(t)\dot H(X_t) Z_t\,\mathrm{d}t \notag\\
 &+\gamma^2\int_0^T b(t)H(X_t)V_t\,\mathrm{d}t
 -\gamma\sigma\int_0^T b(t)H(X_t)\,\mathrm{d}B_t . \label{eq:fastmean}
\end{align}
By Lemma~\ref{lem:gibbs-moments} (\eqref{eq:mom}), the velocity integral has rms at most
$8D\|w\|_\infty$, since $T\le2$ and $\gamma^2/\xi=4$. For the stochastic integral, It\^o's
isometry and $\|H\|_{\rm HS}\le\sqrt d$ give an rms of at most $4D\|w\|_\infty$, since
$(\gamma\sigma/\xi)\sqrt{2d}=4D$. Bounding the remaining two terms in \eqref{eq:fastmean}
using $\|b\|_\infty\le\|w\|_\infty/\xi$, $\|H\|\le1$, and Lemma~\ref{lem:gibbs-moments}
proves \eqref{eq:fastestimate}.
\end{proof}

We now apply Lemma~\ref{lem:fast-cancel} to the composite midpoint and trapezoidal force
quadratures in \eqref{eq:duhamel} and bound the coupled blockwise error between BUB/UBU and
the exact diffusion.
\begin{lemma}[Composite force quadrature and blockwise error bounds]\label{lem:quad-block}
In regime W, couple a numerical BUB or UBU trajectory and the exact diffusion \eqref{eq:sde}
from the same equilibrium initial state with common Brownian increments. For every $T=nh\le2$,
the grid difference $\delta Y=(\delta x,\delta v,\delta z)$ satisfies
\begin{equation}
 \rms{\delta Y}\le 80 D h \label{eq:basicblock}
\end{equation}
under Assumption~\ref{ass:potential}. If $\nabla^2 U$ is $M_3$-Lipschitz, then
\begin{align}
 \rms{(\delta x,\delta v)}+\theta\rms{\delta z}&\le 80 Ah^2,\qquad
 \rms{\delta Y}\le 80 Ah^{3/2},\label{eq:weightblock}\\
 \rms{\delta Y}&\le 80 A\left[h^2+\theta\min(h,sh^2)\right],\label{eq:fullblock}
\end{align}
where $r,s,\theta$ are given by \eqref{eq:diag} with $a=4$. Here $A$ may be replaced by
$A_{\rm sep}$ for separable potentials or by $A_F$ under \eqref{eq:refined}.
\end{lemma}
\begin{proof}
In terms of $E_j(t)=\e^{-jt}$ and $I_j(t)=(1-E_j(t))/j$, the three components of $k$ in
\eqref{eq:duhamel} are
\begin{equation}
 (k_x,k_v,k_z)=
 \frac{(I_r-\theta^2 I_s,\ E_r-\theta^2 E_s,\ -\theta(E_r-E_s))}{1-\theta^2}.
 \label{eq:kernels}
\end{equation}
Since $0\le I_r-\theta^2 I_s\le 1/r$ and $\|R_t\|\le1$, we have $|k_x(t)|\le0.26$
and $|k(t)|\le\sqrt{1+0.26^2}\le1.04$. Since $\theta^2s=r\le5$,
\begin{alignat*}{2}
 \int_0^2 |k_i'(t)|\,\mathrm{d}t &\le 4,  &\qquad i&\in\{x,v,z\},\\
 \int_0^2 |k_i''(t)|\,\mathrm{d}t &\le 12, & i&\in\{x,v\}.
\end{alignat*}
For $k_z$, isolating its fast summand $\theta E_s/(1-\theta^2)$ leaves a slow part satisfying
the same bounds.

For any component $a$ of this kernel, denote by $R[a]$ the integral of $a(T-t)F(t)$ minus the
composite quadrature with \emph{exact} forces on full cells. On $[l,l+h]$, insert
\[
 f(t)=f(l)+\int_l^t f'(u)\,\mathrm{d}u .
\]
The coefficient of $f'(u)$ is the quadrature error on $\mathbf1_{t\ge u}$. For the trapezoidal
rule the quadrature value is $h/2$ for $l<u<l+h$. For the midpoint rule it is $h$ on the first
half and zero on the second. In both cases the coefficient has modulus at most $h/2$.
With the first-order Taylor formula with integral remainder, the coefficient of $f''(u)$ is
the quadrature error on $(t-u)_+$. For $v=(u-l)/h$ it is $-h^2v(1-v)/2$ for the trapezoidal
rule and $h^2\min(v,1-v)^2/2$ for the midpoint rule. Its supremum is at most $h^2/8$ and its
$L^1$ norm on the cell is at most $h^3/12$. Concatenating the weights cell by cell yields
\begin{align}
 \rms{R[a]}&\le \frac h2D\left(\|a'\|_{1}+2\|a\|_\infty\right),\label{eq:firstquad}\\
 \rms{R[a]}&\le \frac{h^2}{8}\left[D\|a''\|_1+2D\|a'\|_1+17A\|a\|_\infty\right],
 \label{eq:secondquad}
\end{align}
where the norms are on $[0,T]$. Indeed, $F'=HV$ and $F''=\dot H V-Hg+\gamma HZ$. Multiplying
each of the three product-rule terms for $(aF)''$ by the cell weight, applying
Lemma~\ref{lem:fast-cancel} (\eqref{eq:fastestimate}) with the concatenated deterministic
weight times $a(T-t)$ to the last acceleration, and bounding the remaining terms by Minkowski's
integral inequality and Lemma~\ref{lem:gibbs-moments} proves \eqref{eq:firstquad}--\eqref{eq:secondquad}.

Equations \eqref{eq:firstquad}--\eqref{eq:secondquad} bound each slow quadrature defect by
$10Ah^2$, using the derivative bounds and supremum bound $3$ also for the slow part of $k_z$.
For $E_s$, its supremum is $1$, $\|E_s'\|_1\le1$, and $\|E_s''\|_1\le s$. Thus
$\rms{R[E_s]}\le A\min(3h/2,(s+19)h^2/8)$. Since $s\ge210$ and
$(1-\theta^2)^{-1}\le1.02$, the auxiliary defect satisfies
\begin{equation}
 \rms{R[k_z]}\le A\left[10h^2+2\theta\min(h,sh^2)\right].\label{eq:fastquadrature}
\end{equation}
The factors governing the auxiliary and projected estimates satisfy
\[
 \theta\min(h,sh^2)\le\sqrt r\,h^{3/2},\qquad
 \theta^2\min(h,sh^2)\le rh^2 .
\]
Without a Lipschitz Hessian, \eqref{eq:firstquad} bounds each component of the quadrature
defect by $5Dh$.

Next, let $b_i=\rms{x_i-X_{t_i}}$ at ordered force sites within a block starting with equal
states, with sites indexed from $0$. At a BUB force time $t_i=ih$, the kick at $t_i$
contributes zero to the position at that time because $k_x(0)=0$. At a midpoint site, apply
the quadrature estimate to the preceding complete cells with observation time $t_i$, then omit
the last half-cell; its omitted position integral costs at most $Dh^2/8$ since $|k_x(t)|\le t$.
Thus, with $D_*=11Ah^2$ under a Lipschitz Hessian or $D_*=6Dh$ under Assumption~\ref{ass:potential},
\[
 b_i\le D_*+0.26\sum_{j=0}^{i-1}w_j b_j,\qquad \sum_{j=0}^{i-1} w_j\le 2 ,
\]
where the $w_j$ are kick durations (the initial trapezoidal weight is $h/2$) and we used
$|k_x(t)|\le0.26$. Induction gives
\[
 b_i\le D_*\prod_{j=0}^{i-1}(1+0.26w_j)\le1.69D_* .
\]
At a grid time $T=nh\le2$, the vector error from the force values has rms at most
$2\cdot1.04\cdot1.69D_*\le3.52D_*$. Under Assumption~\ref{ass:potential}, adding the
quadrature defect gives $\rms{\delta Y}\le (3.52\cdot6+5\sqrt3)Dh$, proving \eqref{eq:basicblock}.
For the Lipschitz Hessian bound, the force-value term is at most $39Ah^2$. Adding the
quadrature terms yields
\begin{align*}
 \rms{(\delta x,\delta v)}+\theta\rms{\delta z}
 &\le A\left[\bigl((1+\theta)39+10\sqrt2+10\theta\bigr)h^2
                 +2\theta^2\min(h,sh^2)\right]\\
 &\le80Ah^2,\\
 \rms{\delta Y}&\le A\left[64h^2+2\theta\min(h,sh^2)\right]\le80Ah^{3/2},
\end{align*}
using $\theta^2s=r\le4.04$ and $h\le10^{-3}$. These bounds prove
\eqref{eq:weightblock} and \eqref{eq:fullblock}.
\end{proof}

The next lemma shows how the factor $\theta$ in the propagation of an auxiliary-variable
discrepancy gives the second-order marginal bound in Theorem~\ref{th:bias}.
\begin{lemma}[Auxiliary-variable filtering and slow-marginal propagation]\label{lem:fast-filter}
Under Assumption~\ref{ass:potential}, consider two synchronously coupled BUB or UBU trajectories
in regime W with arbitrary initial difference $(a,b,c)$. At grid times, their difference
$\Delta Y_t=(\Delta x_t,\Delta v_t,\Delta z_t)$
satisfies, pathwise,
\begin{equation}
 |(\Delta x_t,\Delta v_t)|\le14(|(a,b)|+\theta|c|)\quad(0\le t\le2),\qquad
 |\Delta Y_t|\le14(|(a,b)|+\theta|c|)\quad(1\le t\le2).
 \label{eq:fastfilter}
\end{equation}
If, in addition, $\nabla^2 U$ is $M_3$-Lipschitz, then for every $n\ge0$ and $p(x,v,z)=(x,v)$,
\begin{equation}\label{eq:projectedblockbias}
 \W_2(p_\#(\pi P_h^n),p_\#\pi)
 \le 3\cdot10^5\kappa Ah^2 ,
\end{equation}
where $A$ can be replaced by $A_{\rm sep}$ or $A_F$ under the corresponding assumptions
of Lemma~\ref{lem:quad-block}.
\end{lemma}
\begin{proof}
If $a=b=0$, the diagonalization \eqref{eq:diag} gives the unforced differences
\[
 |\Delta x^0_t|\le 1.02\theta|c|/r\le0.26\theta|c|,\qquad
 |\Delta v^0_t|\le 1.02\theta|c|,\qquad
 |\Delta z^0_t|\le1.02(\e^{-st}+\theta^2)|c| .
\]
The displacement bound uses $(R_t)_{12}=\theta(\e^{-rt}-\e^{-st})/(1-\theta^2)$ and
$\int_0^t\e^{-ru}\,\mathrm{d}u\le1/r$. Let $B_0=\sup_{0\le t\le2}|\Delta x^0_t|$.
By \eqref{eq:thermoscale}, the force difference at each kick site has norm at most the
position difference. The recurrence from the proof of Lemma~\ref{lem:quad-block}, with
$D_*$ replaced by $B_0$, gives $|\Delta x_{t_i}|\le1.69 B_0$ at every force site $t_i\le2$.
Since $|k(t)|\le1.04$ and kick durations sum to at most $2$, the final vector contribution
from the kick differences is at most $3.52 B_0$. For an auxiliary-only initial difference,
this is at most $0.92\theta|c|$. For $1\le t\le2$, $\e^{-st}\le1/\sqrt s\le\theta$ and
the unforced full-state difference has norm at most $2.5\theta|c|$ by the three component bounds.
For $0\le t\le2$ the unforced slow difference has norm at most $1.28\theta|c|$.
For an initial difference $(a,b,0)$, $\|E_t\|\le1+t\le3$ on $[0,2]$ by \eqref{eq:free},
so the unforced full-state difference has norm at most $3|(a,b)|$ and $B_0\le3|(a,b)|$.
Adding the kick contribution $3.52 B_0$ gives a full-state bound $14|(a,b)|$ on $[0,2]$.
Inserting the intermediate initial state differing only in its auxiliary coordinate gives
\eqref{eq:fastfilter}.

Now take $\nblock=\lceil1/h\rceil$ and $n=N\nblock+r$ ($0\le r<\nblock$) in
Lemma~\ref{th:transfer}, and set $E=80Ah^2$. The final $r$-step defect costs at most $E$
after projection by Lemma~\ref{lem:quad-block} (\eqref{eq:weightblock}). For a full-block
defect with $i\nblock+r$ subsequent steps, \eqref{eq:fastfilter} bounds the projected cost
by $14E$ when $i=0$. When $i\ge1$, the first $\nblock$ subsequent steps yield the same bound
$14E$ on the full state, and \eqref{eq:contract} in W bounds its remaining contribution by
$28\cdot14E\exp(-[(i-1)\nblock+r]h/(8\kappa))$. Since $\nblock h\ge1$ and $\kappa\ge1$,
the sum of the exponential factors over $1\le i\le N-1$ is at most $9\kappa$. Thus
\begin{align*}
 \W_2(p_\#(\pi P_h^n),p_\#\pi)
 &\le E\left[1+14(1+28\cdot9\kappa)\right]\\
 &\le 3\cdot10^5\kappa Ah^2 .
\end{align*}
This proves \eqref{eq:projectedblockbias}.
\end{proof}

\section{Covariance Expansion and the Auxiliary Lower Bound}\label{app:sharp}
Throughout this appendix we work in the normalized coordinates and parameters
$(L,\kappa,h,\gamma,\xi)$ of \eqref{eq:sde}, evaluating the stationary covariance of BUB
and UBU on a single curvature mode $\lambda>0$ in two limits: first at fixed $(\gamma,\xi)$
as $h\downarrow0$, and then along the short-memory limit $h\downarrow0$ with $h\xi\to b\in(0,\infty)$
at fixed effective friction $a=\gamma^2/\xi\ge4$.

The first lemma establishes the fixed-parameter second-order covariance expansion \eqref{eq:covexp}
used in Theorem~\ref{th:obstruction}(i) and~(iii).
\begin{lemma}[Fixed-parameter covariance expansion]\label{lem:cov-expansion}
For fixed $\gamma,\xi,\lambda>0$, the single-mode stationary covariance $\Sigma_h$ of BUB or
UBU in \eqref{eq:gausscov} satisfies \eqref{eq:covexp}:
$L(\Sigma_h-\Sigma)=h^2D_2+\OO(h^3)$ as $h\downarrow0$.
\end{lemma}
\begin{proof}
Multiply covariances by $L$, and let $D_0=\diag(\lambda^{-1},1,1)$, $B=-\lambda e_v e_x^\top$,
$N=2\xi e_ze_z^\top$, and $F=M+B$. To compute the defect of a period on $D_0$, the free and
force covariance equations have right-hand sides $MC+CM^\top+N$ and $BC+CB^\top$. For a stage
$(A,N_A)$ of duration $t$, expand
\begin{equation}
 C\mapsto C+tD+\frac12 t^2\mathcal T_A D+\frac16t^3\mathcal T_A^2 D+\OO(t^4),
 \qquad D=\mathcal T_A C+N_A,\qquad \mathcal T_A C=AC+CA^\top .
 \label{eq:covrec}
\end{equation}
In BUB and UBU, applying \eqref{eq:covrec} with durations $(h/2,h,h/2)$ gives zero coefficients
at orders one and two and a symmetric coefficient $D_3$ at order three. Its diagonal entries
are zero and its upper-triangular entries are
\[
 \begin{array}{@{}lccc@{}}
 \toprule
 \text{Method} & (x,v)&(x,z)&(v,z)\\
 \midrule
 \text{BUB}&\gamma^2/12+\lambda/4&-\gamma\xi/12&-\gamma\lambda/4\\
 \text{UBU}&-\gamma^2/24-\lambda/4&\gamma\xi/24&\gamma\lambda/8\\
 \bottomrule
 \end{array}
\]
These entries can also be obtained by multiplying affine operators
$(C,1)\mapsto(\mathcal T_A C+N_A,0)$ in the truncated exponential series. Substitution of
$D_2$ from \eqref{eq:covexp} verifies the Lyapunov equation
\[
 FD_2+D_2F^\top=-D_3 .
\]
Since $F$ is Hurwitz by Proposition~\ref{th:rate}, $\mathcal T_F$ has inverse
\[
 \mathcal T_F^{-1}D=-\int_0^\infty \e^{tF}D\e^{tF^\top}\,\mathrm{d}t .
\]
For fixed parameters, $(J-I)/h\to F$, so continuity of polynomial roots confines the spectrum
of $(J-I)/h$ to a bounded subset of $\{\mathrm{Re}\;z<-\eta\}$ for some $\eta>0$ and all
sufficiently small $h$. Thus every eigenvalue $1+hz$ of $J$ has modulus less than one. On
vectorized matrices, $(I-J\otimes J)/h$ tends to $-\mathcal T_F$, whose inverse is bounded
near zero. The residual at $D_0+h^2D_2$ is $\OO(h^4)$ by \eqref{eq:covrec}, proving
$L(\Sigma_h-\Sigma)-h^2D_2=\OO(h^3)$.
\end{proof}

The second lemma computes the leading $(x,z)$ covariance defect along the joint limit
$h\downarrow0$, $h\xi\to b\in(0,\infty)$, yielding the sharp $h^{3/2}$ lower bound in
Theorem~\ref{th:obstruction}(ii).
\begin{lemma}[Short-memory auxiliary covariance limit]\label{lem:joint-lower}
Fix $a=\gamma^2/\xi\ge4$ and a curvature mode $\lambda>0$, and let $h\downarrow0$ with
$h\xi\to b\in(0,\infty)$. Let $\mathcal Q$ denote the unit-interval trapezoidal rule for BUB
and the midpoint rule for UBU, and define
$c_{\mathcal Q}(b)=\int_0^1\e^{-bu}\,\mathrm{d}u-\mathcal Q[\e^{-bu}]$. Then
\begin{equation}
 \lim_{h\downarrow0}\frac{L(\Sigma_h-\Sigma)_{xz}}{h^{3/2}}
 =\frac{\sqrt{a/b}}{1-\e^{-b}}\,c_{\mathcal Q}(b)\ne0 ,
 \label{eq:boundarycoef}
\end{equation}
and consequently $\W_2(\pi_{h,\xi},\pi)\ge ch^{3/2}$ for a constant $c>0$ depending only on
$L,\lambda,a,b$ and all sufficiently small $h$.
\end{lemma}
\begin{proof}
Along this limit, \eqref{eq:diag} gives
\[
 r\to a,\qquad hs\to b,\qquad \theta/\sqrt h\to\sqrt{a/b}.
\]
Work in the curvature mode $\lambda>0$ and multiply its coordinates by $\sqrt L$, so the
target covariance is $D_0=\diag(\lambda^{-1},1,1)$. Starting at $D_0$, the free final $xz$
covariance is $\int_0^h(R_t)_{21}\,\mathrm{d}t$, by stationarity of the free velocity pair.
The one-step covariance defect satisfies
\begin{equation}
 (J D_0 J^\top+LC-D_0)_{xz}=
 \int_0^h(R_t)_{21}\,\mathrm{d}t-h\,\mathcal Q[(R_{hu})_{21}]+\OO(h^2).
 \label{eq:boundarycov}
\end{equation}
Indeed, a kick of duration $w_i$ at time $t_i$ changes the final auxiliary variable by
$-\lambda w_i(R_{h-t_i})_{21}x_i$. Its effect on position is of order $h^2$ in rms because
$|k_x(t)|\le t$ and the force sites have bounded rms. The free final position $X_h^0$ and
each $x_i$ are within $\OO(h)$ of $x_0$ in rms, since the free velocity is stationary. Hence,
in centered coordinates,
\[
 \lambda\,\E[X_h^0 x_i]=\lambda\,\E[x_0^2]+\OO(h)=1+\OO(h).
\]
Both rules are invariant under reflection of the nodes about $1/2$, so summing the kicks gives
\eqref{eq:boundarycov}.

By \eqref{eq:diag}, $(R_t)_{21}=\theta(\e^{-st}-\e^{-rt})/(1-\theta^2)$. After division by
$h\theta$, the right-hand side of \eqref{eq:boundarycov} tends to $c_{\mathcal Q}(b)$, since
the slow exponential tends uniformly to one on the rescaled cell. Strict convexity of
$u\mapsto\e^{-bu}$ gives $c_{\mathcal Q}(b)<0$ for the trapezoidal rule and $c_{\mathcal Q}(b)>0$
for the midpoint rule.

Let $E_h=L\Sigma_h-D_0$. Applying the upper bound in \eqref{eq:bias} via \eqref{eq:errorunits}
and inverting $\Phi_a(x,v,z)=(x,4v/a,4z/a)$ to return to the coordinates of \eqref{eq:sde}
gives $\|E_h\|=\OO(h^{3/2})$ for fixed $L,a$. Indeed, taking an optimal coupling $(Y_h,Y)$ in
the scaled mode gives $\rms{Y_h-Y}=\OO(h^{3/2})$ and
\[
 \|E_h\|\le(\rms{Y_h}+\rms Y)\rms{Y_h-Y}.
\]
The $x$ and $z$ rows of $J$ tend to $e_x^\top$ and $\e^{-b}e_z^\top$ by \eqref{eq:diag} and
the kick formulas, so
\[
 (J E_h J^\top)_{xz}=\e^{-b}(E_h)_{xz}+o(h^{3/2}).
\]
The stationary covariance equation $J E_h J^\top - E_h = -(J D_0 J^\top + LC - D_0)$ and
\eqref{eq:boundarycov} then yield \eqref{eq:boundarycoef}. In the scaled mode,
$|(E_h)_{xz}|\le(\rms{x_h}+\rms z)\rms{Y_h-Y}$ with a bounded prefactor, and undoing the
constant spatial scaling $\sqrt L$ gives the $ch^{3/2}$ lower bound in the original coordinates.
Orthogonal projection onto this mode has Lipschitz constant one in any dimension.
\end{proof}

\bibliographystyle{alpha}
\bibliography{bibtex}
\end{document}